\documentclass[a4paper, 10pt, reqno, english, oneside]{amsart}  
\usepackage[T1]{fontenc}

\usepackage{lmodern}

\usepackage[
    a4paper,
    left=2.75cm,
    right=2.75cm,
    top=3.5cm,
    bottom=3.5cm
]{geometry}

\usepackage{color}
\usepackage[utf8]{inputenc}
\usepackage[dvipsnames]{xcolor}
\usepackage[colorlinks=true,urlcolor={YellowOrange},linkcolor={YellowOrange},citecolor={YellowOrange}]{hyperref}  
\usepackage{float}
\usepackage{amsfonts,amssymb,amsmath}
\usepackage{amsthm}    
\usepackage{url}
\usepackage{paralist}
\usepackage{tikz}
    \usetikzlibrary{decorations.markings,arrows,shapes.callouts}
\usepackage{rotating} 
\usepackage{verbatim}
\usepackage{tikz-cd}
\usepackage{mathtools}
\usepackage{dsfont}
\usepackage{amsrefs}
\usepackage{thmtools}
\usepackage{thm-restate}
\usepackage{graphicx}

\newtheorem{theorem}{Theorem}[section]

\newtheorem{lemma}[theorem]{Lemma} 
\newtheorem{conjecture}[theorem]{Conjecture}

\newtheorem{corollary}[theorem]{Corollary} 
\newtheorem{problem}[theorem]{Problem}
\theoremstyle{definition}
\newtheorem{definition}[theorem]{Definition}
\theoremstyle{remark}

\newcommand{\R}{\mathbb{R}}

\newcommand{\Z}{\mathbb{Z}}

\newcommand{\Sym}{\mathfrak{S}}

\newcommand{\catTop}{\text{Top}}
\newcommand{\longhookrightarrow}{\lhook\joinrel\longrightarrow}
\newcommand{\smalldiv}{\smash{\raisebox{0.29ex}{\scalebox{0.8}{/}}}}

\def\keywords{\xdef\@thefnmark{}\@footnotetext}

\DeclareMathOperator{\id}{\mathrm{id}}
\DeclareMathOperator{\pt}{\mathrm{pt}}
\DeclareMathOperator{\im}{\mathrm{im}}
\DeclareMathOperator{\sk}{\mathrm{sk}}

\DeclareMathOperator{\sign}{\mathrm{sgn}}

\DeclareMathOperator{\relint}{\mathrm{relint}}

\DeclareMathOperator{\dist}{\mathrm{dist}}
\DeclareMathOperator{\conv}{\mathrm{conv}}
\DeclareMathOperator{\codim}{\mathrm{codim}}
\DeclareMathOperator{\const}{\mathrm{const}}

\DeclareMathOperator{\linspan}{\mathrm{span}}

\DeclareMathOperator{\colim}{\mathrm{colim}}
\DeclareMathOperator{\hocolim}{\mathrm{hocolim}}
\DeclareMathOperator{\Aut}{\mathrm{Aut}}
\DeclareMathOperator{\SI}{\mathrm{SI}}
\DeclareMathOperator{\supp}{\mathrm{supp}}

\newcommand{\deletedJoin}[2]{(#1)^{* #2}_{\Delta}}
\newcommand{\deletedJoinNoBrackets}[2]{#1^{* #2}_{\Delta}}
\newcommand{\deletedProd}[2]{(#1)^{\times #2}_{\Delta}}
\newcommand{\deletedProdNoBrackets}[2]{#1^{\times #2}_{\Delta}}

\tikzcdset{row sep/my_size/.initial=-2mm}
\tikzcdset{row sep/my_size_small/.initial=-3mm}
\newcommand{\xDownarrow}[1]{
  {\left\Downarrow\vbox  to #1{}\right.\kern-\nulldelimiterspace}
}

\begin{document}

\title{The Admissible-Prescribable conjecture}

\dedicatory{Dedicated to Jes\'us De Loera on the occasion of his 60th birthday.}


\author[Blagojevi\'c]{Pavle V. M. Blagojevi\'c} 
\address{Institute of Mathematics, Freie Universit\"at Berlin, Germany\newline
\indent Matemati\v{c}ki Institut SANU, Knez Mihailova 36, 11001 Beograd, Serbia}
\email{blagojevic@math.fu-berlin.de}

\author[Frick]{Florian Frick} 
\address{Department of Mathematical Sciences, Carnegie Mellon University, Pittsburgh, PA, 15213, USA}
\email{frick@cmu.edu}

\author[Sadovek]{Nikola Sadovek} 
\address{Department of Mathematical Sciences, Carnegie Mellon University, Pittsburgh, PA, 15213, USA}
\email{nsadovek@andrew.cmu.edu}

\thanks{
The research by Pavle V. M. Blagojevi\'c leading to these results has received funding from the Serbian Ministry of Science, Technological development and Innovations. It was also supported by G\"unter Ziegler’s group at the Freie Universit\"at Berlin ``Arbeitsgruppe Diskrete Geometrie und Topologische Kombinatorik''.}


\begin{abstract}
    The Tverberg admissible-prescribable conjecture aims to characterize which Tverberg $r$-partitions necessarily appear in sufficiently large point sets in $\R^d$. In this paper, we show that the affine version of the conjecture follows from the work of Attila P\'or, while providing counterexamples to its topological version. These counterexamples settle the topological admissible-prescribable conjecture up to a codimension assumption and are independent of the prime-power condition on $r$, revealing a new type of affine--topological divide in Tverberg-type theory. This new condition is interpretable as a dimension threshold of an auxiliary space, defined as a homotopy colimit of a diagram of spaces.
    Our methods for obtaining counterexamples include applications of the theory of homotopy colimits to the existence of equivariant maps, as well as adaptations of the work of Mabillard--Wagner and Avvakumov--Mabillard--Skopenkov--Wagner on the sufficiency of deleted product criteria.
\end{abstract}

\maketitle



\section{Introduction}

The 1966 (affine) Tverberg theorem~\cite{tverberg1966} has driven major developments in combinatorial and discrete geometry while forging intriguing connections with equivariant topology.
It asserts that for all integers $r\geq 1$ and $d\geq 1$, and every \emph{affine map}
from an $(r-1)(d+1)$-dimensional simplex into a $d$-dimensional Euclidean space
\begin{equation*}
    f \colon \Delta_{(r-1)(d+1)} \longrightarrow \R^d
\end{equation*}
there exist $r$ pairwise disjoint faces $\sigma_1,\dots,\sigma_r$ of the $(r-1)(d+1)$-dimensional simplex $ \Delta_{(r-1)(d+1)}$
such that
\begin{equation*}
    f(\sigma_1)\cap \dots \cap f(\sigma_r)\neq \emptyset.
\end{equation*}
The collection of faces $\sigma_1,\dots,\sigma_r$ forms a  \emph{Tverberg partition} for~$f$.

The topological Tverberg theorem extends the affine result to arbitrary \emph{continuous maps}, as long as $r$ is a prime power.
It was proved for prime $r$ by B\'ar\'any, Shlosman, and Sz\H{u}cs~\cite{barany1981} and extended to prime powers by \"{O}zaydin~\cite{ozaydin1987equivariant}.
As already indicated, the prime power requirement on $r$ turned out to be essential.
Building on a higher-multiplicity version of the Whitney trick, due to Mabillard and Wagner~\cite{mabillard2014eliminating,mabillard2014SOCGeliminating}, together with earlier work of \"Ozaydin~\cite{ozaydin1987equivariant},
Blagojevi\'c, Frick and Ziegler~\cite{frick2015counter,blagojevic2019barycenters}
produced the first counterexamples for $r$ not a prime power.
Their result relied on the constraint method, observed independently by Gromov~\cite[p.\,445]{gromov2010singularities} and developed systematically by the same authors
in~\cite{blagojevic2014tverberg}.
 The range of counterexamples was later widened by Avvakumov, Mabillard, Skopenkov and Wagner~\cite{avvakumov2021eliminating}; see also Avvakumov, Karasev and Skopenkov~\cite{avvakumov2023stronger} for a strengthening that enlarges the domain simplex.
For broader context, we refer the reader to the surveys~\cite{barany2016tverberg,blagojevic2017beyond}.

Instead of just asking for intersecting disjoint faces, a natural next step in Tverberg theory is to demand some control over their dimensions. 
That leads us to the following concepts.

Let $r\geq 1$ and $d\geq 1$ be integers.
A tuple of nonnegative integers $(d_1,\dots,d_r)$, face dimensions, is said to be  \emph{affine\,\smalldiv\,continuous Tverberg prescribable} if there exists an integer $N \ge 0$ such that for any affine\,\smalldiv\,continuous map $f\colon \Delta_N \to \R^d$ there exist pairwise disjoint faces $\sigma_1,\dots,\sigma_r$ of the simplex $\Delta_N$ with $\dim(\sigma_i)\le d_i$, for all $1\leq i\leq r$, which form a Tverberg partition for $f$.

A tuple of face dimensions $(d_1,\dots,d_r)$ is called \emph{admissible} if
\begin{equation} \label{eq:admissible}
    d_1+\dots+d_r \ge (r-1)d \qquad \text{and} \qquad \left\lfloor \tfrac{d}{2} \right\rfloor \le d_1 \le \dots \le d_r \le d.
 \end{equation}
    
The problem of describing all affine\,\smalldiv\,continuous Tverberg prescribable tuples was first posed by Roland Bacher~\cite{bacher2011ap}, and admissible tuples gave natural constraints; indeed, the lower bound in \eqref{eq:admissible} arises from considering point sets on the moment curve, as noted by Ziegler~\cites{blagojevic2014tverberg, ziegler2011ap}, while the sum condition reflects the expected codimension count $\codim(f(\sigma_1))+\dots+\codim(f(\sigma_r)) \le d$ which corresponds to the occurrence of nonempty transversal $r$-fold intersections for generic PL maps $f$. 
Eventually, the following conjecture was formulated in \cite[Conj.~6.9]{blagojevic2014tverberg}:

\begin{conjecture}[Topological AP-conjecture] \label{conj:top-AP}
    Every admissible tuple is also topologically Tverberg prescribable. 
    That is, if $(d_1,\dots,d_r)$ satisfies inequalities~\eqref{eq:admissible}, then there exists a (large enough) integer $N \ge 0$ such that  for every continuous map $f\colon \Delta_N \to \R^d$ there exist pairwise disjoint faces $\sigma_1,\dots,\sigma_r$ of $\Delta_N$ for which
    \begin{equation*}
        f(\sigma_1)\cap\dots\cap f(\sigma_r)\neq \emptyset \qquad \text{and} \qquad \dim(\sigma_1)\le d_1, \dots, \dim(\sigma_r)\le d_r.
    \end{equation*}
\end{conjecture}

To date, substantial progress toward Conjecture~\ref{conj:top-AP} has been made in the so-called \emph{balanced} regime, where the dimensions $d_i$ differ by at most one. 
In this setting the conjecture is known to hold when $r$ is a prime power due to Joji\'c, Vre\'cica, and \v{Z}ivaljevi\'c \cite{jojic2017symmetric}, while for $r$ not a prime power counterexamples are known in the $r$-metastable range by the work of Mabillard and Wagner~\cite{mabillard2016eliminating, mabillard2016dagstuhl}. 

In this paper, we study the conjecture outside of the balanced regime, where we exhibit counterexamples without any divisibility assumptions on $r$ (see Theorem~\ref{thm:top-AP-known} and Theorem~\ref{thm:main-counterexample}). 
This suggests a new type of behavior in the Tverberg theory, given that the affine counterpart of the conjecture (see Conjecture~\ref{conj:affine-AP}) does hold (Theorem~\ref{thm:affine-AP}).

Before discussing all of the previous and current progress in more detail, we summarize the current status of the conjecture in the following Theorem~\ref{thm:top-AP-known}. 
For this, we need the notion of a \emph{balanced replacement} $(\widehat{d}_1,\dots,\widehat{d}_r)$ of a tuple $(d_1,\dots,d_r)$ of nondecreasing integers, which is defined by
\begin{equation*}
    \widehat{d}_i \coloneqq \min\{d_i, d_1+1\},
\end{equation*}
for $1\leq i\leq r$.
The balanced replacement of a balanced tuple is evidently the tuple itself.

\begin{theorem} 
\label{thm:top-AP-known}
    The topological AP-conjecture for an admissible tuple $(d_1,\dots,d_r)$
    \begin{compactenum}[\rm (i)]
    \item holds if the balanced replacement $(\widehat{d}_1,\dots,\widehat{d}_r)$ is admissible and $r$ is a power of a prime, and   	
    \item fails  if the balanced replacement $(\widehat{d}_1,\dots,\widehat{d}_r)$ is not admissible or  $r$ is not a power of a prime, assuming either of the following codimension assumptions:
    \begin{compactenum}
    \item[\rm (ii.a)] $2 \le  d_1,  \dots , d_r \le \tfrac{rd-3}{r+1}$, or 
    \item[\rm (ii.b)] $2 \le d_1, \dots , d_r \le d-2$ and $\sum_i d_i = (r-1)d$.
    \end{compactenum}
    \end{compactenum}
\end{theorem}


Note that from the admissible assumption~\eqref{eq:admissible} it follows that $\tfrac{rd-3}{r+1} \le d-3$. 
Thus, in the regime (ii.a) all dimensions $d_i$ are not greater than $d-3$; in particular the range for dimensions $d_i$ in (ii.b) is wider. 
We will therefore refer to counterexamples from (ii.a) as \emph{general} and those from (ii.b) as \emph{improved}.

Before continuing, let us offer an interpretation of the two conditions, $(\widehat{d}_1,\dots,\widehat{d}_r)$ being admissible and $r$ being a prime power, which govern the validity of the topological AP-conjecture up to the codimension assumptions (ii.a) and (ii.b). 
To that end, we state the following Borsuk--Ulam-type theorem, for which we will need an auxiliary space $\hocolim(G)$, defined in Section~\ref{sec:equiv-maps-hocolim} as a homotopy colimit of a certain diagram of spaces $G$.
The diagram $G$ is determined by the tuple $(d_1,\dots,d_r)$ and by the dimension $N$ of the simplex $\Delta_N$ on which the maps $f\colon \Delta_N \to \R^d$ of Conjecture~\ref{conj:top-AP} are defined.
If $\Delta_N$ has $r$ pairwise disjoint faces of dimension $d_1$, that is, if $N \ge r(d_1+1)-1$, then $\hocolim(G)$ is a cellular complex of dimension $\widehat{d}_1+\dots+\widehat{d}_r$, so the admissible assumption on the tuple $(\widehat{d}_1,\dots,\widehat{d}_r)$ from Theorem~\ref{thm:top-AP-known} is equivalent to $\dim(\hocolim(G)) \ge (r-1)d$.

\begin{theorem} \label{thm:hocolim-iff}
    Let $r \ge 2$, $d \ge 3$, and $0 \le d_1 \le \dots \le d_r \le d$ be integers, and let $G$ be the diagram of Definition~\ref{def:Q-and-G} associated with the tuple $(d_1,\dots,d_r)$ and the simplex $\Delta_N$, where $N \ge r(d+2)$.
    Then there does not exist an $\Sym_r$-equivariant map
    \begin{equation} \label{eq:hocolim-S(W)}
        \hocolim(G) \longrightarrow S(W_r^{\oplus d})
    \end{equation}
    if and only if $\dim(\hocolim(G)) \ge (r-1)d$ and $r$ is a prime power.
\end{theorem}

Here $\Sym_r$ is the symmetric group, $W_r = \{x \in \R^r \colon x_1+\dots+x_r=0\}$ is an $\Sym_r$-representation given by label permutation, and $S(W_r^{\oplus d})$ is the unit sphere. The above theorem offers a clear and interpretable obstruction to the validity of the topological AP-conjecture in terms of the dimension of the auxiliary space $\hocolim(G)$ and the divisibility property of $r$ in the following way.

The ``if'' part of Theorem~\ref{thm:hocolim-iff} can be extracted from the work of Joji\'c, Vre\'cica, and \v{Z}ivaljevi\'c~\cite{jojic2017symmetric} and our Section~\ref{sec:equiv-maps-hocolim}. It implies part (i) of Theorem~\ref{thm:top-AP-known}. Namely, in Section~\ref{sec:equiv-maps-hocolim} we use the theory of homotopy colimits to construct an $\Sym_r$-map from the appropriate configuration space for the AP-conjecture to $\hocolim(G)$. Joji\'c, Vre\'cica, and \v{Z}ivaljevi\'c~\cite{jojic2017symmetric}, although written in a different language, prove the nonexistence of an $\Sym_r$-map from the join analogue of this configuration space into $S(W_r^{\oplus (d+1)})$, which by Lemma~\ref{lem:join} excludes an $\Sym_r$-map from the configuration space itself into $S(W_r^{\oplus d})$; this, through the configuration space -- test map scheme, implies Theorem~\ref{thm:top-AP-known}(i). The bound $N \ge r(d+2)$ guarantees that $\dim(\hocolim(G)) = \widehat{d}_1+\dots+\widehat{d}_r$ and that the simplex $\Delta_N$ is large enough for the nonexistence result; the details are given after the proof of Theorem~\ref{thm:balanced}.

The ``only if'' part of Theorem~\ref{thm:hocolim-iff} implies part (ii) of Theorem~\ref{thm:top-AP-known}. This implication is the main content of the paper at hand. Namely, the existence of an $\Sym_r$-map~\eqref{eq:hocolim-S(W)} follows from the assumption $\dim(\hocolim(G)) < (r-1)d = \dim(S(W_r^{\oplus d}))+1$ by equivariant obstruction theory (Lemma~\ref{lem:GtoS}), or, in the case $r$ is not a prime power, from the strengthening of the theorem of \"Ozaydin~\cite{ozaydin1987equivariant} due to Avvakumov, Karasev and Skopenkov~\cite{avvakumov2023stronger}, as explained at the end of Section~\ref{sec:equiv-maps-hocolim}. In Section~\ref{sec:equiv-maps-hocolim} we use the theory of homotopy colimits to augment an $\Sym_r$-map \eqref{eq:hocolim-S(W)} into an $\Sym_r$-map from the appropriate configuration space into $S(W_r^{\oplus d})$. In the follow-up sections we use and adapt the works of Mabillard and Wagner~\cite{mabillard2014eliminating,mabillard2016eliminating} and their follow-up work with Avvakumov and Skopenkov~\cite{avvakumov2021eliminating} on the $r$-fold Whitney trick to produce counterexamples to the topological AP-conjecture from these equivariant maps.

\subsection{Previous results}

Now we discuss in detail the previous work on Conjecture~\ref{conj:top-AP}.
We first start with the equal-dimension case $d_1=\dots=d_r$ and under the assumption that $\sum_i d_i = (r-1)d$.
This, in particular, ensures that the generic intersection of faces of dimensions $d_1, \dots, d_r$ is $0$-dimensional. 
Further, the admissible condition~\eqref{eq:admissible} enforces that
\begin{equation*}
    d_1=\dots=d_r=m(r-1) \qquad\text{and}\qquad d=mr,
\end{equation*}
where $m = d-d_i \ge 1$ denotes the codimension in $\R^d$ of the image of a $d_i$-face under a generic PL map~$f$.
In this situation, the generalized van Kampen--Flores theorem of Sarkaria~\cite{sarkaria1991generalized} and Volovikov~\cite{volovikov1996topological} establishes Conjecture~\ref{conj:top-AP} for $r$ a prime and a power of a prime, respectively. 
This extended the results in the case $r=2$ by van Kampen~\cite{van1933komplexe} and Flores~\cite{flores1933n}.
It follows from the constraint method of Gromov~\cite{gromov2010singularities} and Blagojevi\'c, Frick and Ziegler~\cite{blagojevic2014tverberg} that these results are consequences of the topological Tverberg theorem itself.
For non-prime-power $r$, the equal-dimension case behaves differently, since Mabillard and Wagner~\cite{mabillard2014eliminating} proved that Conjecture~\ref{conj:top-AP} fails in codimension at least three, $m \ge 3$, thus obtaining the equal dimension case of Theorem~\ref{thm:top-AP-known}\,(ii.a). 
These results were later extended by Avvakumov, Mabillard, Skopenkov and Wagner~\cite{avvakumov2021eliminating} to codimension two, $m \ge 2$, thus proving the equal dimension case of Theorem~\ref{thm:top-AP-known}\,(ii.b).

The next substantial progress was made by Joji\'c, Vre\'cica and \v{Z}ivaljevi\'c~\cite{jojic2017symmetric} who proved all known positive cases of the conjecture, that is, assuming $r$ is a prime power and that the dimensions $d_i$ are balanced. In this setting, the admissible condition~\eqref{eq:admissible} is equivalent to
\begin{equation*}
    d_1 = \dots = d_t = k \qquad\text{and}\qquad  d_{t+1} = \dots = d_r = k+1 \qquad\text{and}\qquad k  \ge \lceil \tfrac{(r-1)(d-1) + t -1}{r} \rceil,
\end{equation*}
for some $1 \le t \le r$.
They established in~\cite{jojic2017symmetric} high connectivity of the relevant configuration space for the problem -- the symmetrized deleted joins (see Definition~\ref{def:sym-join-of-sk}) -- by proving its shellability. 
This connectivity result and the prime power assumption allowed for an application of Volovikov's theorem~\cite{volovikov1996topological} on the nonexistence of equivariant maps for elementary abelian $p$-groups, thus yielding Theorem~\ref{thm:top-AP-known}\,(i).

Prior to the present work, the unresolved parts of Conjecture~\ref{conj:top-AP} were in the regime of \emph{unbalanced} dimensions, that means $\max_{1 \le i < j \le r} |d_i - d_j| \ge 2$.

\subsection{Our results}

In this paper a unified framework is developed and used to prove the failure of the topological AP-conjecture in all remaining cases, under upper bound assumptions on the dimensions $d_i$. 
As noted before and recorded in Theorem~\ref{thm:main-counterexample}\,(ii) below, if the tuple $(d_1,\dots,d_r)$ is sufficiently unbalanced, the failure of the conjecture does not depend on divisibility properties of $r$.

\begin{theorem}[The Failure of the topological AP-conjecture] \label{thm:main-counterexample}
    Let $r \ge 2$ and $d \ge 5$ be integers, and let $(d_1,\dots,d_r)$ be an admissible tuple such that 
    \begin{compactenum}[\rm \ \ (a)]
            \item  either $\lfloor \frac{d}2 \rfloor \le  d_1 \le  \dots \le d_r \le \tfrac{rd-3}{r+1}$, 
            \item or $\lfloor \frac{d}2 \rfloor \le d_1 \le \dots \le d_r \le d-2$ and $\sum_i d_i = (r-1)d$.
    \end{compactenum} 
    Then the topological AP-conjecture fails if:
    \begin{compactenum}[\rm\ (i)]
        \item $r$ is not a power of a prime, or
        \item the balanced replacement of $(d_1,\dots,d_r)$ is not admissible.
    \end{compactenum}
\end{theorem}

Consequently, in codimension two and for $\sum_i d_i = (r-1)d$, the balanced prime-power case is the only true case of the topological AP-conjecture. 
In Section~\ref{sec:balanced-ap} we additionally give a new proof of this case using the constraint method. 
Conceptually, this suggests that in this range the topological AP-conjecture is either true for the same equivariant-topological reasons as the topological Tverberg theorem itself, or it fails completely.

Our proof of Theorem~\ref{thm:main-counterexample} consists of two main ingredients, which are the content of Theorem~\ref{thm:equiv-map} and Theorem~\ref{thm:sufficiency}.

For the first one we study a CW-complex constructed as follows:
If $K$ is a simplicial complex and $d_1,\dots,d_r\ge 0$ fixed integers then the  \emph{symmetrized deleted product} $\Pi_r^{d_1,\dots,d_r}(K)$ is defined as the cellular subcomplex of $K^{\times r}$ consisting of $r$-tuples of points that, up to permutation of labels, lie in the product of pairwise disjoint faces of $K$ of dimensions at most $d_1, \dots, d_r$. 
It is equipped with an action of the symmetric group $\Sym_r$ given by factor permutation. 
Using the theory of homotopy colimits and a diagrammatic decomposition of the symmetrized deleted product, we show the following:

\begin{theorem}[Existence of equivariant maps] \label{thm:equiv-map}
    Let $N \ge 0$, $r\geq 2$, $d \ge 2$, and $d_r \ge \dots \ge d_1 \ge 0$ be integers. 
    Assume that the balanced replacement $(\widehat{d}_1,\dots,\widehat{d}_r)$ of the tuple $(d_1,\dots,d_r)$ satisfies 
    \begin{equation*}
        \widehat{d}_1 + \dots + \widehat{d}_r < (r-1)d.
    \end{equation*}
    Then there exists an $\Sym_r$-equivariant map
    \[
        \Pi_r^{d_1,\dots,d_r}(\Delta_N) \longrightarrow S(W_r^{\oplus d}).
    \]
\end{theorem}

\noindent
Here $W_r = \{(x_1, \dots, x_r) \in \R^r \colon x_1+ \dots + x_r = 0\}$ is an $\Sym_r$-representation induced from label permutations and $S(W_r^{\oplus d})$ denotes its invariant unit sphere.

The second ingredient for the proof of Theorem~\ref{thm:main-counterexample} is the \emph{sufficiency of the deleted product criterion}:

\begin{theorem}[Sufficiency of the deleted product criterion] \label{thm:sufficiency}
    Let $r \ge 2$, $d \ge 5$, and $d_1, \dots, d_r$ be integers such that either
    \begin{compactenum}[\rm \ \ (a)]
            \item  $2 \le  d_1 \le  \dots \le d_r \le \tfrac{rd-3}{r+1}$, or
            \item $2 \le d_1 \le \dots \le d_r \le d-2$ and $\sum_i d_i = (r-1)d$.
    \end{compactenum}
    Then, for a simplicial complex $K$, there exists an $\Sym_r$-equivariant map
    \begin{equation*}
        \Pi_r^{d_1,\dots,d_r}(K)\longrightarrow S(W_r^{\oplus d})
    \end{equation*}
    if and only if there exists a continuous map
    \begin{equation*}
        f \colon K \longrightarrow \R^d
    \end{equation*}
    such that $f(\sigma_1)\cap\dots\cap f(\sigma_r)=\emptyset$ for every collection of pairwise disjoint faces $\sigma_1,\dots,\sigma_r$ of $K$ with  $\dim(\sigma_1) \le d_1, \dots, \dim(\sigma_r) \le d_r$.
\end{theorem}

Part (a) of the theorem is due to Mabillard and Wagner~\cites{mabillard2016eliminating, mabillard2016dagstuhl}, while the equal dimension regime $d_1 = \dots = d_r$ of part (b) was proved by Avvakumov, Mabillard, Skopenkov, and Wagner~\cite{avvakumov2021eliminating}. 
We adapt the arguments of the latter work to the setting of possibly nonequal dimensions in part~(b).
More specifically, we utilize versions of the $r$-fold finger move lemma~\cite[Cor.~44]{mabillard2014eliminating} and the surgery of intersection arguments~\cite[Lem.~2.2~and~pg.~516--517]{avvakumov2021eliminating}. 

The case $r=2$, $d$ even, and $d_1 = d_2 = \frac{d}2$ of Theorem~\ref{thm:sufficiency} is classical. Namely, for $d \ge 6$ the sufficiency of the deleted product criterion was proved by van Kampen~\cites{van1933komplexe, van1933berichtigung}, Shapiro~\cite{shapiro1957obstructions}, and Wu~\cite{wu1965theory}: here the vanishing of the van Kampen obstruction of a $(\frac{d}2)$-dimensional complex $K$ is equivalent to the existence of a map $f \colon K \to \R^{d}$ that avoids two-fold coincidence points coming from two disjoint faces. 
On the other hand, the $d=4$ case of the same statement does not hold, due to counterexamples by Freedman, Krushkal, and Teichner~\cite{freedman1994van} that were later strengthened by Avvakumov, Mabillard, Skopenkov, and Wagner~\cite{avvakumov2021eliminating}.


\subsection{Affine AP-conjecture} 

We also study the affine  AP-conjecture where now the map $f$ is additionally required to be affine. 

\begin{conjecture}[Affine AP-conjecture] \label{conj:affine-AP}
    Every admissible tuple is affinely Tverberg prescribable.
\end{conjecture}

In contrast with the topological situation, we show that the affine theory behaves fundamentally differently. 

\begin{theorem} \label{thm:affine-AP}
    The affine AP-conjecture holds.
\end{theorem}

We show that this result follows from the work of P\'or~\cite{por2018universality}, who proved a conjecture of Bukh, Loh, and Nivasch~\cite{bukh2017classifying} concerning Tverberg partitions of sufficiently large point sets. 
Theorem~\ref{thm:affine-AP} establishes another instance of the affine--continuous divide in Tverberg theory, which, in addition to resting on the divisibility condition of $r$, now also depends on the relation of the dimensions $d_i$.

At the end of the paper we furthermore exhibit an additional affine--continuous dichotomy for a Bourgin--Yang orbit collapsing theorem (see Section~\ref{sec:bourgin-yang}).

\subsection*{Organization of the paper}

In Section~\ref{sec:notation} we set some notation. In Section~\ref{sec:equiv-maps-hocolim} we prove Theorem~\ref{thm:equiv-map} on the existence of equivariant maps.
In Section~\ref{sec:codim-3} we obtain the general counterexamples to the topological AP-conjecture (Theorem~\ref{thm:main-counterexample}(a)) using the work of Mabillard and Wagner.
In Section~\ref{sec:finger-move} we adapt the $r$-fold finger move lemma of~\cite[Cor.~44]{mabillard2014eliminating} and in Section~\ref{sec:local-disjunction} we adapt the local disjunction arguments from~\cite[Lem.~2.2~and~pg.~516--517]{avvakumov2021eliminating}.
These results are used in Section~\ref{sec:counterex}, where Theorem~\ref{thm:sufficiency}(b) on the sufficiency of the deleted product criterion is proved, together with Theorem~\ref{thm:main-counterexample}(b) on the failure of the topological AP-conjecture in the unbalanced regime.
The balanced regime is treated in Section~\ref{sec:balanced-ap}, where an indirect proof of the prime power case is provided. Finally, we prove the affine AP-conjecture (Theorem~\ref{thm:affine-AP}) in Section~\ref{sec:affine-AP}, as well as several Bourgin--Yang orbit collapse results in Section~\ref{sec:bourgin-yang}.

This manuscript subsumes the preprint~\cite{frick2017affine} of the second author, where the counterexamples to the topological AP-conjecture for $d=3$ were announced.\footnote{In particular, \cite{frick2017affine} will not be published elsewhere.} 

\subsection*{AI use statement.} The research presented in this manuscript predates recent advances in the capabilities of AI tools. LLMs were not used for proof ideation or manuscript generation. We used AI tools to produce TikZ code for figures and for proofreading.

\subsection*{Acknowledgements} The second author would like to thank Boris Bukh, Albert Haase, Attila P\'or, and Uli Wagner for helpful discussions.

\section{Preliminaries}
\label{sec:notation}

In this section we properly define CW-complexes $\Pi_{N,r}^{d_1,\dots, d_r}$  which are our main objects of study and represent natural configuration spaces for the AP-conjecture, see Definition \ref{def:sym-prod-of-sk}. 
We also recall their ``deleted join analogues'' $\Sigma_{N+1,r}^{d_1+1,\dots, d_r+1}$, which were introduced by Joji\'c, Vre\'cica, and \v Zivaljevi\'c \cite{jojic2017symmetric}, see Definition \ref{def:sym-join-of-sk}. 
For more information on deleted joins and products, consult, for example, the book by Matou\v sek \cite{matouvsek2003using}.

In the following an abstract simplicial complex will be always identified with its geometrical realization. 
For a point $x$ of a simplicial complex we denote by $\supp(x)$ the inclusion-minimal face of the complex that contains $x$.

Let  $r \ge 2$ be a fixed integer and let $K$ be a simplicial complex. 
The \emph{$r$-fold deleted product} of $K$ is the CW-complex given by
\begin{equation*}
    K \times_{\Delta} \dots \times_{\Delta} K = \deletedProdNoBrackets{K}{r} \coloneqq \{(x_1, \dots, x_r) \in K^{\times r} \colon \supp(x_i) \cap \supp(x_j) = \emptyset~\text{for}~1\leq i<j\leq r\}.
\end{equation*}
 It has a structure of a CW complex, with cells given as products $\sigma_1 \times \dots \times \sigma_r$ where $\sigma_1,\dots,\sigma_r$ are pairwise disjoint faces of $K$, and  it  admits a free action of the symmetric group $\Sym_r$ by factor permutation.

For an integer $n \ge 0$ let $\sk_n(K)$ denote the $n$-skeleton of the simplicial complex $K$. 
Given integers $d_1, \dots, d_r \ge 0$ we form a CW-complex
\begin{equation*}
    \sk_{d_1}(K) \times_{\Delta} \dots \times_{\Delta} \sk_{d_r}(K) = \{(x_1, \dots, x_r) \in  \deletedProdNoBrackets{K}{r}
 \colon \supp(x_i) \in \sk_{d_i}(K)~\text{for all}~1\leq i\leq r\} \end{equation*}
which is in general not $\Sym_r$-invariant. 
The central object of study is its $\Sym_r$-closure.

\begin{definition}\label{def:sym-prod-of-sk}
    Let $r \ge 2$, $d_1, \dots, d_r \ge 0$ be integers and let $K$ be a simplicial complex. The  \emph{symmetrized deleted product} of $K$ is the following CW-complex     \begin{align*}
        \Pi_{r}^{d_1, \dots, d_r}(K) &\coloneqq \Sym_r \cdot (\sk_{d_1}(K) \times_{\Delta} \dots \times_{\Delta} \sk_{d_r}(K))\\
        &\,= \bigcup_{\sigma \in \Sym_r} (\sk_{d_{\sigma(1)}}(K) \times_{\Delta} \dots \times_{\Delta} \sk_{d_{\sigma(r)}}(K) )\subseteq \deletedProdNoBrackets{K}{r}.
    \end{align*}
    In the case where $K$ is the $N$-simplex $\Delta_N$, we  simply write $\Pi_{N, r}^{d_1, \dots, d_r} \coloneqq \Pi_{r}^{d_1, \dots, d_r}(\Delta_N)$.
\end{definition}

If $K$ contains $r$ pairwise disjoint faces $\sigma_1, \dots, \sigma_r$  of dimensions $\dim(\sigma_i) = d_i$, then $\Pi_{r}^{d_1, \dots, d_r}(K)$ is a $(d_1+\dots+d_r)$-dimensional CW-complex.

We now recall the join analogues of these objects. 
Namely, for an integer $r \ge 2$ and a simplicial complex $K$ the \emph{$r$-fold deleted join} of $K$ is the following simplicial complex
\begin{equation*}
    K*_{\Delta} \dots *_{\Delta} K = \deletedJoinNoBrackets{K}{r} \coloneqq \{\sigma_1 * \dots * \sigma_r \in K^{*r} \colon \sigma_i \cap \sigma_j = \emptyset~\text{for}~1\leq i <j\leq r\}.
\end{equation*}
Note that for this definition $\emptyset$ is assumed to be a face of $K$.
The deleted join $\deletedJoinNoBrackets{K}{r}$ has a structure of a simplicial complex, with simplices given by $\sigma_1 * \dots * \sigma_r$, where $\sigma_1, \dots , \sigma_r$ are pairwise disjoint faces of $K$, and additionally it admits an action of the symmetric group $\Sym_r$ by factor permutation.
For $r\geq 3$ the action is not free anymore.
A point in its geometric realization is denoted by $t_1 x_1 + \dots + t_r x_r$, where $x_i \in K$ are points with pairwise disjoint supports in $K$ and $t_i$ are convex coefficients.
The following join analogue of $\Pi_{r}^{d_1, \dots, d_r}(K)$ was introduced and studied by Joji\'c, Vre\'cica, and \v Zivaljevi\'c in {\cite{jojic2017symmetric}}; we point out the $+1$ index modification compared to Definition \ref{def:sym-prod-of-sk}.

\begin{definition}\label{def:sym-join-of-sk}
    Let $r \ge 2$, $d_1, \dots, d_r \ge 0$ be integers and let $K$ be a simplicial complex.
    The \emph{symmetric multiple chessboard complex} is the following simplicial complex
    \begin{align*}
        \Sigma_{r}^{d_1+1, \dots, d_r+1}(K) &\coloneqq \Sym_r \cdot (\sk_{d_1}(K) *_{\Delta} \dots *_{\Delta} \sk_{d_r}(K))\\
        &\,= \bigcup_{\sigma \in \Sym_r} (\sk_{d_{\sigma(1)}}(K) *_{\Delta} \dots *_{\Delta} \sk_{d_{\sigma(r)}}(K) ) \subseteq \deletedJoinNoBrackets{K}{r}.
    \end{align*}
    Again, in the case of the simplex $K = \Delta_N$ we write $\Sigma_{N+1, r}^{d_1+1, \dots, d_r+1} \coloneqq \Sigma_{r}^{d_1+1, \dots, d_r+1}(\Delta_N) $.
\end{definition}

The complexes $\Sigma_{N+1, r}^{d_1+1, \dots, d_r+1}$ can be alternatively described as follows. 
The vertex set corresponds to the $(N+1)r$ squares of a board with $N+1$ rows and $r$ columns, while the faces correspond to sets of such squares such that at most one square is in each row and (up to permutation of the $r$ columns) the $i$-th column contains at most $d_i+1$ squares, for each $1\leq i \leq r$.

Equivariant maps from the symmetrized deleted product induce equivariant maps from its join analogue in the standard way.

\begin{lemma} \label{lem:join}
    Let $r \ge 2$, $d \ge 1$, and $d_1, \dots, d_r \ge 0$ be integers and let $K$ be a simplicial complex.
    Every $\Sym_r$-equivariant map $g \colon \Pi_{r}^{d_1, \dots, d_r}(K) \to S(W_r^{\oplus d})$ gives rise to an $\Sym_r$-equivariant map
    \begin{equation*}
        \Sigma_{r}^{d_1+1, \dots, d_r+1}(K) \longrightarrow S(W_r^{\oplus (d+1)}).
    \end{equation*}
\end{lemma}
\begin{proof}
    For a point $t_1 x_1 + \dots + t_r x_r$ of $\Sigma_{r}^{d_1+1, \dots, d_r+1}(K)$ with all $t_i > 0$ the tuple $(x_1, \dots, x_r)$ lies in $\Pi_{r}^{d_1, \dots, d_r}(K)$, because the supports of the $x_i$ form a face $\sigma_1 * \dots * \sigma_r$ of $\Sigma_{r}^{d_1+1, \dots, d_r+1}(K)$ with all $\sigma_i$ nonempty.
    Define
    \begin{equation*}
        t_1 x_1 + \dots + t_r x_r \longmapsto \big((t_1 - \tfrac{1}{r}, \dots, t_r - \tfrac{1}{r}),~ t_1 \cdots t_r \cdot g(x_1, \dots, x_r)\big) \in W_r \oplus W_r^{\oplus d},
    \end{equation*}
    with second component $0$ if some $t_i$ vanishes.
    This map is continuous and $\Sym_r$-equivariant, and it has no zero: the first component vanishes only if all $t_i$ are equal to $\tfrac{1}{r}$, and then the second one does not.
    Normalizing gives the required map.
\end{proof}

\section{Equivariant maps via homotopy colimits}
\label{sec:equiv-maps-hocolim}

The goal of this section is to study the CW-complexes $\Pi_{N,r}^{d_1, \dots, d_r}$ (see Definition \ref{def:sym-prod-of-sk}) and exhibit the following result on the existence of equivariant maps from it into an appropriate sphere.

For a tuple $(d_1, \dots, d_r)$ with $d_1 \le \dots \le d_r$ let $(\widehat{d}_1, \dots, \widehat{d}_r)$ denote its  balanced replacement.
Note that if the tuple is already balanced, then it is equal to its balanced replacement.

\begin{theorem} \label{thm:equiv-map-exists}
    Let $r \ge 2$ and $d \ge 2$ be integers, and assume that the balanced replacement of a tuple $0 \le  d_1 \le \dots \le d_r \le d$ satisfies
    \begin{equation*}
    	\sum_{i=1}^r \widehat{d}_i = \sum_{i=1}^r \min\{d_i, d_1+1\} < (r-1)d.
    \end{equation*}
    Then, for an integer $N \ge 0$ there exists an $\Sym_r$-equivariant map
    \begin{equation*}
        \Pi_{N,r}^{d_1, \dots, d_r} \longrightarrow S(W_r^{\oplus d}).
    \end{equation*}
\end{theorem}

The rest of this section is dedicated to proving this theorem.
Let us first fix some more notation. 
Set $1 \le m \le r$ to be the number of distinct values that the dimensions $d_1,\dots,d_r$ take, that is $m:=|\{d_1,\dots,d_r\}|\leq r$.
Further, denote these values by $k_1 < \dots < k_m$:
\begin{equation*}
    \underbrace{d_1 = \dots = d_{n_1}}_{\eqqcolon k_1} < \underbrace{d_{n_1+1} = \dots = d_{n_1+n_2}}_{\eqqcolon k_2} < \dots < \underbrace{d_{n_1+\dots+n_{m-1}+1} = \dots = d_r}_{\eqqcolon k_m}.
\end{equation*}
In particular, for each $1\leq j\leq m$, we denote by $n_j$ the number of the $d_i$ that are equal to $k_j$, and so the tuple
\begin{equation*}
	(\min\{d_1, d_1+1\},\dots, \min\{d_r, d_1+1\})  = (\underbrace{d_1, \dots, d_1}_{n_1}, \underbrace{d_1+1, \dots, d_1+1}_{r-n_1})
\end{equation*}
is the balanced replacement of $(d_1, \dots, d_r)$. 
By assumption on its sum, we have that:
\begin{equation} \label{eq:unbalanced-assum}
    rk_1 + n_2 + \dots + n_m < (r-1)d. 
\end{equation}

In order to study the topology of the configuration space we begin by introducing a poset and a diagram over it whose colimit is $\Pi_{N,r}^{d_1, \dots, d_r}$.
To simplify notation set $[a]:=\{1,\dots,a\}$ for every integer $a\geq 1$.
Now, let $[m]^{[r]}$ be the set of all functions $[r] \to [m]$ considered as a poset with a relation
\begin{equation} \label{eq:poset-relation}
    \phi \preceq \psi ~ \iff ~ (\forall i\in [r])\
     \psi(i) \le \phi(i) .
    \end{equation}
Typically the poset $([m]^{[r]}, \preceq)$ is also considered as a small category with the hom-sets
\begin{equation*}
    \hom(\psi, \phi) = \begin{cases}
        \{\alpha^{\psi}_{\phi} \colon \psi \to \phi\}, & \,\psi \succeq \phi, \\
        \emptyset, & \,\text{otherwise}.
    \end{cases}
\end{equation*}
Here $\alpha^{\psi}_{\phi}$ denotes the unique morphism from $\psi$ to $\phi$ (``the relation $\psi \succeq \phi$ becomes the tip of the arrow $\alpha^{\psi}_{\phi} \colon \psi \to \phi$''), and in particular $\alpha^{\phi}_{\phi}$ is the identity on $\phi$.
Viewing $\Sym_r$ as a group of bijections $[r] \to [r]$, we define a left $\Sym_r$-action on the set $[m]^{[r]}$ by $\sigma \cdot \phi \coloneqq \phi \circ \sigma^{-1}$ for $\sigma \in \Sym_r$ and $\phi \in [m]^{[r]}$.
Since the action is order-preserving with respect to $\preceq$ it defines a poset action on $([m]^{[r]}, \preceq)$. Let
\begin{equation*}
    \phi_0 \colon [r] \longrightarrow [m], \qquad i \longmapsto j \Longleftrightarrow d_i = k_j ,
\end{equation*}
denote a distinguished element of $([m]^{[r]}, \preceq)$. In other words,
\begin{equation*}
    \phi_0(1) = \dots =\phi_0(n_1) =1, ~~ \phi_0(n_1+1) = \dots =\phi_0(n_1+n_2) =2, ~~ \dots,~~ \phi_0(r-n_m+1) = \dots =\phi_0(r) = m.
\end{equation*}
Next, we define a poset $P$ as the $\Sym_r$-closure of the upper cone of $\phi_0$.

\begin{figure}[htbp]
\centering
\begin{tikzpicture}[x=1.85cm,y=1.6cm,line width=0.6pt,
  every node/.style={inner sep=3pt,outer sep=2pt},
  member/.style={},other/.style={},qedge/.style={},pedge/.style={}]
  \tikzset{member/.style={text=blue!65!black,fill=blue!7,rounded corners=3pt},
    other/.style={text=black},qedge/.style={blue!65!black,line width=1pt},pedge/.style={black,line width=0.4pt}}
  \tikzset{maparrow/.style={
    postaction={decorate},
    decoration={markings,mark=at position 0.40 with
      {\arrow{Stealth[reversed,length=4.5pt,width=3.5pt]}}}
  }}
  \node[member] (p111) at (0,3) {$(1,1,1)$};
  \node[member] (p112) at (-1.5,2) {$(1,1,2)$};
  \node[member] (p211) at (0,2) {$(2,1,1)$};
  \node[member] (p121) at (1.5,2) {$(1,2,1)$};
  \node[other] (p113) at (-2.5,1) {$(1,1,3)$};
  \node[member] (p212) at (-1.5,1) {$(2,1,2)$};
  \node[other] (p311) at (-0.5,1) {$(3,1,1)$};
  \node[member] (p122) at (0.5,1) {$(1,2,2)$};
  \node[member] (p221) at (1.5,1) {$(2,2,1)$};
  \node[other] (p131) at (2.5,1) {$(1,3,1)$};
  \node[other] (p213) at (-2.5,0) {$(2,1,3)$};
  \node[other] (p123) at (-1.5,0) {$(1,2,3)$};
  \node[other] (p312) at (-0.5,0) {$(3,1,2)$};
  \node[other] (p321) at (0.5,0) {$(3,2,1)$};
  \node[other] (p132) at (1.5,0) {$(1,3,2)$};
  \node[other] (p231) at (2.5,0) {$(2,3,1)$};
  \draw[qedge] (p111)--(p112);
  \draw[qedge] (p111)--(p121);
  \draw[qedge] (p111)--(p211);
  \draw[pedge,maparrow] (p112)--(p113);
  \draw[qedge] (p112)--(p122);
  \draw[qedge] (p112)--(p212);
  \draw[pedge] (p113)--(p123);
  \draw[pedge] (p113)--(p213);
  \draw[qedge] (p121)--(p122);
  \draw[pedge,maparrow] (p121)--(p131);
  \draw[qedge] (p121)--(p221);
  \draw[pedge,maparrow] (p122)--(p123);
  \draw[pedge,maparrow] (p122)--(p132);
  \draw[pedge] (p131)--(p132);
  \draw[pedge] (p131)--(p231);
  \draw[qedge] (p211)--(p212);
  \draw[qedge] (p211)--(p221);
  \draw[pedge,maparrow] (p211)--(p311);
  \draw[pedge,maparrow] (p212)--(p213);
  \draw[pedge,maparrow] (p212)--(p312);
  \draw[pedge,maparrow] (p221)--(p231);
  \draw[pedge,maparrow] (p221)--(p321);
  \draw[pedge] (p311)--(p312);
  \draw[pedge] (p311)--(p321);
\end{tikzpicture}
\caption{Hasse diagram of the poset $P$ for parameters $r = m = 3$. Each element $\phi \colon [3] \to [3]$ of $P$ is represented as $(\phi(1), \phi(2), \phi(3))$. The morphisms of the small category $P$ are not indicated, but all point downward. The subposet $Q$ of functions taking values at most 2 is highlighted in color. The arrows on some of the edges illustrate the poset retraction $t \colon P \to Q$ from the proof of Theorem~\ref{thm:equiv-map-exists}.}
\label{fig:posets-P-and-Q}
\end{figure}
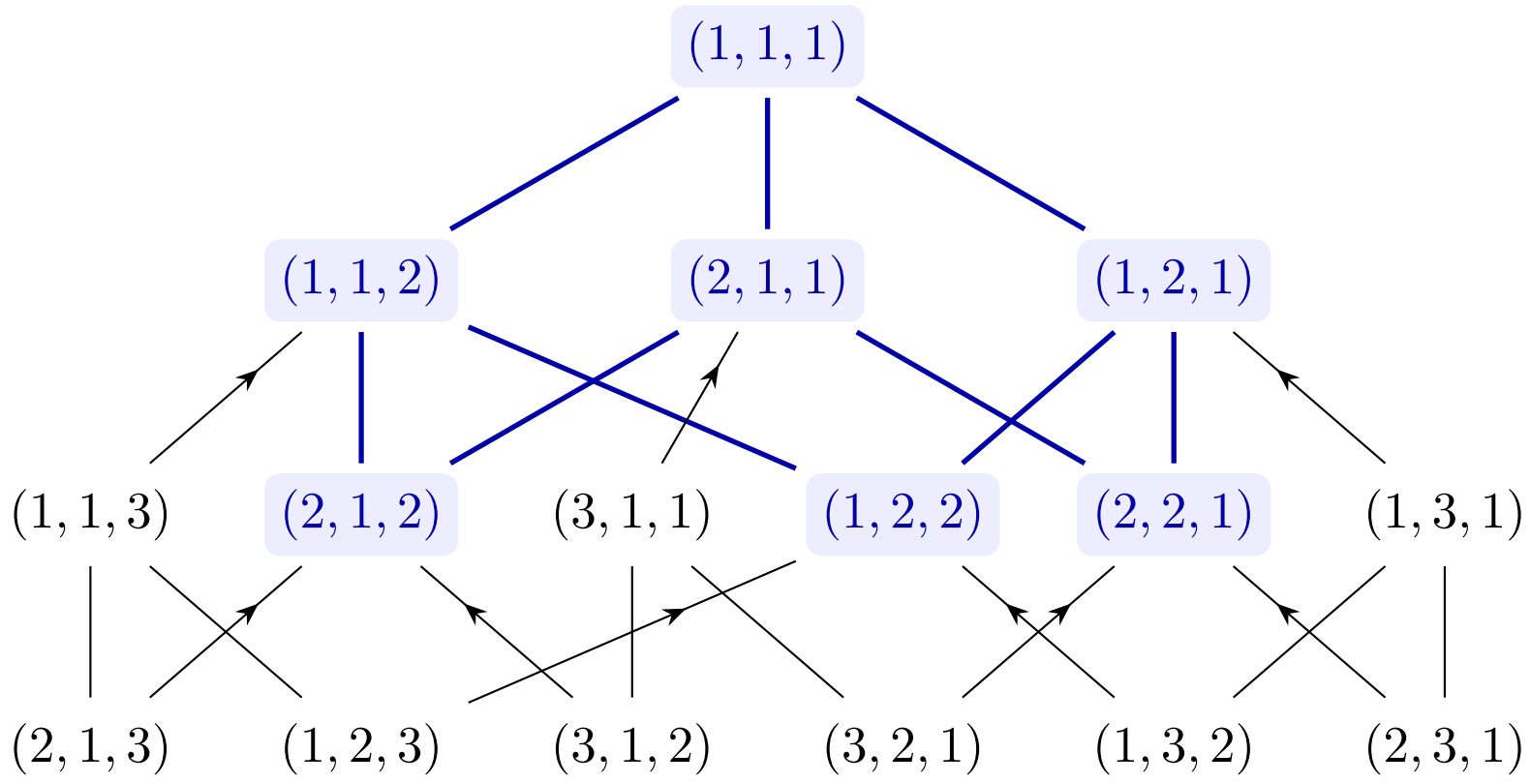

\begin{definition}
    Assume the notation from this section.
    \begin{compactenum}[\rm (i)]
        \item Let $(P, \preceq)$ be the induced subposet of $([m]^{[r]}, \preceq)$ on the set
              \[
                P \coloneqq \{\phi \in [m]^{[r]} \colon~ \sigma \cdot \phi_0 \preceq \phi,~\text{for some}~\sigma \in \Sym_r\}. 
              \]
              For illustration see Figure~\ref{fig:posets-P-and-Q}.
        \item Let $F \colon~ P \to \catTop$ denote a diagram of spaces defined on the set of objects as
              \begin{equation*}
                    F(\phi)  =  \sk_{k_{\phi(1)}}(\Delta_N) \times_{\Delta} \dots \times_{\Delta} \sk_{k_{\phi(r)}}(\Delta_N),               \end{equation*}
             for $\phi \in P$, and where all the morphisms get mapped to evident inclusions.
    \end{compactenum}
\end{definition}

Note that the poset $(P, \preceq)$ is $\Sym_r$-invariant, the maximum is the constant map $\hat{1} \colon [r] \to [m],~i \mapsto 1$, and the set of minimal elements is $\{\sigma \cdot \phi_0 \colon \sigma \in \Sym_r\}$. 
Let 
\begin{equation*}
    \min\{\phi_1, \dots, \phi_s\} \colon [r] \longrightarrow [m],\qquad i \longmapsto \min\{\phi_1(i), \dots, \phi_s(i)\}
\end{equation*}
denote the function which takes  pointwise minima of $\phi_1, \dots, \phi_s \colon [r] \to [m]$. 
Then, from the equality
\[
    F(\min\{\phi_1, \dots, \phi_s\}) = F(\phi_1) \cap \dots \cap F(\phi_s)
\]
we deduce that
\begin{equation*}
    \Pi_{N,r}^{d_1, \dots, d_r} = \bigcup_{\sigma \in \Sym_r} (\sk_{d_{\sigma(1)}}(\Delta_N) \times_{\Delta} \dots \times_{\Delta} \sk_{d_{\sigma(r)}}(\Delta_N) )=\colim F.
\end{equation*}
Now, in order to map $\colim F$ to a simpler space, we introduce the following ``smaller'' diagram.
\begin{definition} \label{def:Q-and-G}
    Assume the notation from this section.
    \begin{compactenum}[\rm (i)]
        \item Let $(Q, \preceq)$ be the induced subposet of $(P, \preceq)$ on the ground set
              \[
                    Q = \{\phi \in P \colon~ \im \phi \subseteq \{1, 2\}\}.
              \]
              For illustration see Figure~\ref{fig:posets-P-and-Q}.
        \item Let $G \colon~ Q \to \catTop$ be a diagram of             spaces defined on the set of objects $\phi\in Q$ by 
              \begin{equation*}
                G(\phi)  = \begin{cases}
                            \pt, & \phi  \neq  \hat{1},\\
                            F(\hat{1}) = (\sk_{k_1}(\Delta_N))^{\times r}_{\Delta}, & \phi = \hat{1},
                           \end{cases}
              \end{equation*}
              and such that all nonidentity morphisms are the constant maps.
    \end{compactenum}
\end{definition}

Poset $Q$ is $\Sym_r$-invariant, has the maximal element $\hat{1}$, while the minimal elements are of the form $\sigma \cdot \min\{\phi_0, 2\}$, for $\sigma \in \Sym_r$, where again
\begin{equation*}
    \min\{\phi_0, 2\} \colon [r] \longrightarrow [m],\qquad i \longmapsto \min\{\phi_0(i), 2\}.
\end{equation*}
Here, using $2$ to also denote the constant function $[r]\to [m]$, $i\mapsto 2$ should cause no confusion.
Further, since $\min\{\phi_0, 2\}$ maps $[n_1]$ to 1 and $[r]\setminus [n_1]$ to 2, where $0 < n_1 \le r$, it follows that the length of the longest chain in $Q$ is $r-n_1+1 = n_2+ \dots + n_m+1$. Therefore
\begin{equation} \label{eq:dim-Del(Q)}
    \dim (\Delta(Q)) = n_2+ \dots + n_m.
\end{equation}
Under the assumption~\eqref{eq:unbalanced-assum} $\hocolim G$ is low-dimensional so that the following key lemma holds.

\begin{lemma} \label{lem:GtoS}
   If $rk_1 + n_2 + \dots + n_m < (r-1)d$, then there exists an $\Sym_r$-equivariant map 
   \[
   \hocolim G \longrightarrow  S(W_r^{\oplus d}).
   \]
\end{lemma}
\begin{proof}
The homotopy colimit of $G$ has a model
    \begin{equation*}
        \hocolim G = \Big((G(\hat{1}) \times \Delta(Q_{\preceq \hat{1}})) \sqcup \bigsqcup_{\phi \in Q_{\prec \hat{1}}} (\pt \times \Delta(Q_{\preceq \phi}))\Big) {\Big /} \sim,
    \end{equation*}
    where $\sim$ is a relation generated by the rule $(x,y) \sim (\pt, y)$ for any $x \in G(\hat{1})$, $y \in \Delta(Q_{\preceq \phi})$, and $\phi \in Q_{\prec \hat{1}}$.
    See Bousfield and Kan~\cite{bousfield1972homotopy}, Munson and Voli\'c~\cite{MunsonVolic2015}, or Dugger~\cite{dugger2008primer} for background on homotopy colimits.
    Therefore, $\hocolim G$ is equivariantly homeomorphic to the quotient of the first summand of the disjoint union
    \begin{equation*}
        (G(\hat{1}) \times \Delta(Q_{\preceq \hat{1}}))/(x,y)\sim (x',y),
    \end{equation*}
    for $x,x' \in G(\hat{1})$ and $y \in \Delta(Q_{\prec \hat{1}})$ which may be identified with the join $G(\hat{1})* \Delta(Q_{\prec \hat{1}})$.
    The $\Sym_r$-action on $G(\hat{1})* \Delta(Q_{\prec \hat{1}})$, inherited from the diagram $G$, is the join action induced by the two factors and we let $A \subseteq G(\hat{1})* \Delta(Q_{\prec \hat{1}})$ denote the subspace where the action is nonfree.
    Further, it follows from the assumption of the lemma and \eqref{eq:dim-Del(Q)} that
    \begin{align*}
        \dim ( \deletedProd{\sk_{k_1}(\Delta_N)}{r} * \Delta(Q_{\prec \hat{1}})) &= \dim (\deletedProd{\sk_{k_1}(\Delta_N)}{r}) + \dim (\Delta(Q))\\
        &\le rk_1 + n_2 + \dots + n_m \\
        &< (r-1)d = \dim (W_r^{\oplus d}).
    \end{align*}
    Therefore, by relative equivariant obstruction theory (see \cite[Sec.~II.3]{tom1987transgroups}) an $\Sym_r$-map
    \begin{equation*}
        \deletedProd{\sk_{k_1}(\Delta_N)}{r} * \Delta(Q_{\prec \hat{1}}) \longrightarrow S(W_r^{\oplus d})
    \end{equation*}
    exists if and only if there is an $\Sym_r$-map $A \to S(W_r^{\oplus d})$. 
    Since $\Sym_r$ acts freely on the deleted product $\deletedProd{\sk_{k_1}(\Delta_N)}{r}$, we have $A \subseteq \Delta(Q_{\prec \hat{1}}) \subseteq \deletedProd{\sk_{k_1}(\Delta_N)}{r}* \Delta(Q_{\prec \hat{1}})$.
    
    We show that the latter exists. 
    First, denote by $g \colon \Delta(Q_{\prec \hat{1}}) \to \R^r$ an $\Sym_r$-map which is affine on each simplex and defined on the vertex set by $\phi \mapsto (\phi(1), \dots, \phi(r))$.
    Recall that the maximum $\hat{1} \in Q$ is the constant map $\hat{1} \colon [r] \to [m], i \mapsto 1$, so it is the only element of $Q$ that has $\im(\hat{1}) = \{1\}$. 
    On the other hand, as noted before the statement of this lemma, a minimal element $\min\{\phi_0, 2\} \in Q$ has $\im(\min\{\phi_0, 2\}) = \{1,2\}$, so all elements $\phi \in Q_{\prec \hat{1}}$ have $\im(\phi)=\{1,2\}$.
    Let $\phi_1 \prec \dots \prec \phi_s$ be a chain in $Q_{\prec \hat{1}}$.
    Its top element $\phi_s$ takes the value $2$ at some $i \in [r]$, hence so do all $\phi_j$, while its bottom element $\phi_1$ takes the value $1$ at some $i' \in [r]$, hence so do all $\phi_j$.
    Every point of the convex hull of $g(\phi_1), \dots, g(\phi_s)$ therefore has $i$-th coordinate $2$ and $i'$-th coordinate $1$, so this convex hull does not intersect the diagonal $D_r(\R) = \{(x_1, \dots, x_r) \in \R^r \colon x_1 = \dots = x_r\}$.
    Therefore, there is an $\Sym_r$-map
    \begin{equation} \label{eq:map-g-to-S}
        \Delta(Q_{\prec \hat{1}}) \xrightarrow{~g~} \R^r \setminus D_r(\R) \longrightarrow W_r \setminus \{0\} \longrightarrow S(W_r),
    \end{equation}
    where the middle arrow is the orthogonal projection
    \begin{equation*}
        \R^r \longrightarrow W_r,\qquad (x_1, \dots, x_r) \longmapsto (x_1, \dots, x_r)-\tfrac{1}{r}(x_1+\dots+x_r),
    \end{equation*} and the right-hand arrow is the normalization $v \mapsto v/\|v\|$. Restricting the map \eqref{eq:map-g-to-S} to $A \subseteq \Delta(Q_{\prec \hat{1}})$, yields an $\Sym_r$-map $A \to S(W_r)$, and so the claim holds since $S(W_r) \subseteq S(W_r^{\oplus d})$.
\end{proof}

Finally, we prove the existence of the equivariant map of the configuration space -- test map scheme.

\begin{proof}[Proof of Theorem~\ref{thm:equiv-map-exists}]
    As already observed, the domain $\Pi_{N,r}^{d_1, \dots, d_r}$ can be $\Sym_r$-equivariantly identified with $\colim F$. 
    Since for each $\phi \in P$ the inclusion of the subcomplex $\bigcup_{\psi \succ \phi} F(\psi)$ into $F(\phi)$ is a closed cofibration, the Equivariant Projection lemma  \cite[Lem.\,2.1]{SundaramWelker1997}  implies that the canonical projection $\hocolim F \to \colim F$ is an $\Sym_r$-equivariant homotopy equivalence. 
    Furthermore, it follows, by \cite[Prop.\,II.2.6]{tom1987transgroups}, that the canonical projection induces a bijection between the $\Sym_r$-homotopy classes of maps:
    \begin{equation*}
        [\colim F, S(W_r^{\oplus d})]_{\Sym_r} \xrightarrow{~\cong~} [\hocolim F, S(W_r^{\oplus d})]_{\Sym_r}.
    \end{equation*}
    Thus, it suffices to show that the set on the right hand side is nonempty.
    
    Let $t \colon P \to Q,~\phi \mapsto \min\{\phi, 2\}$ be a poset morphism; see Figure~\ref{fig:posets-P-and-Q} for illustration. On the one hand, $t$ induces a pullback diagram $t^*G = G \circ t \colon P \to Q \to \catTop$. 
    Then, the natural transformation $T \colon F \Rightarrow t^*G$, given by
    \begin{equation*}
        T(\phi) = \begin{cases}
                        \const, & \phi \prec \hat{1},\\
                        \id_{F(\hat{1})}, & \phi = \hat{1},
                  \end{cases}
    \end{equation*}
    induces an $\Sym_r$-map between homotopy colimits
    \begin{equation} \label{eq:Ftot*G}
        \hocolim T \colon \hocolim F \longrightarrow \hocolim t^*G.
    \end{equation}
    On the other hand, there is a canonical $\Sym_r$-map
    \begin{equation} \label{eq:t*GtoG}
        \hocolim t^*G \longrightarrow \hocolim G.
    \end{equation}
    Note that the map \eqref{eq:t*GtoG} is a homotopy equivalence by the Cofinality theorem \cite[Thm.~XI.9.2]{bousfield1972homotopy}, since for each $\psi \in Q$ the fiber $\Delta(\{\phi \in P\colon t(\phi) \preceq \psi\})$ is a cone with the apex $\psi \in P$ and therefore contractible.
    Finally, we obtain an $\Sym_r$-map $\hocolim F \to S(W_r^{\oplus d})$ by postcomposing \eqref{eq:Ftot*G} first with \eqref{eq:t*GtoG} and then with the $\Sym_r$-map $\hocolim G \to S(W_r^{\oplus d})$ from Lemma \ref{lem:GtoS}.
\end{proof}

We close this section with the case of Theorem~\ref{thm:hocolim-iff} in which $r$ is not a prime power.
Since $G(\hat{1})$ is a free $\Sym_r$-complex, it admits an $\Sym_r$-map to $S(W_r^{\oplus 2})$ by the result of Avvakumov, Karasev and Skopenkov~\cite{avvakumov2023stronger}.
The join of this map with the map~\eqref{eq:map-g-to-S} is an $\Sym_r$-map
\begin{equation*}
    \hocolim G = G(\hat{1}) * \Delta(Q_{\prec \hat{1}}) \longrightarrow S(W_r^{\oplus 2}) * S(W_r) = S(W_r^{\oplus 3}) \subseteq S(W_r^{\oplus d}),
\end{equation*}
where $d \ge 3$ is used for the last inclusion.
Note that the theorem of \"Ozaydin~\cite{ozaydin1987equivariant} does not apply directly, because $\hocolim G$ is not a free $\Sym_r$-space and its dimension may exceed $(r-1)d$.

\section{General counterexamples in the $r$-metastable range}
\label{sec:codim-3}

In this section we use the existence of the equivariant map from Theorem~\ref{thm:equiv-map-exists} and the result of Mabillard and Wagner~\cite{mabillard2016eliminating, mabillard2016dagstuhl} on the sufficiency of the deleted product criterion in the $r$-metastable range (see also Skopenkov~\cite{skopenkov2017eliminating}) to exhibit counterexamples to the topological AP-conjecture under the assumption that $\max\{d_1, \dots, d_r\} \le \tfrac{rd-3}{r+1}$. 
Namely, due to the admissible assumption $\sum_i d_i \ge (r-1)d$, it follows that $\tfrac{rd-3}{r+1} \le d-3$, so all $d_1,\dots,d_r$ necessarily have codimension at least three.

Before exhibiting counterexamples, we showcase how a sharpened lower bound on the dimension $d_i$ can be obtained by elementary methods. 
Namely, if any sufficiently large point set in~$\R^d$ contains a Tverberg partition with one face of dimension~$k$, then we have seen
that necessarily $k \ge \lfloor  \frac{d}2  \rfloor$ by placing points in cyclic position~\cite{ziegler2011ap}.

\begin{theorem} 
\label{thm:prescribable}
 Let $r \ge 2$, $d\geq 1$, and $d_1, \dots, d_r \ge 0$ be integers.
	If $(d_1, \dots, d_r)$ is continuous Tverberg prescribable for $r$ and $d$, then $d_i \ge \frac{r-1}{r}(d-1)$ for all~$i$.
\end{theorem}
\begin{proof}
    A point set in~$\R^d$ is in strong general
	position if the codimension of the intersection of affine hulls of any $r$ pairwise disjoint sets is the sum of codimensions  or~$d+1$, whichever is smaller, and a convex set in $\R^d$ has codimension $d+1$ if and only if it is empty. See Perles and Sigron~\cite{perles2014strong} for more details.
    
	Let $d_1 \le d_2 \le \dots \le d_r$ be continuous Tverberg prescribable for $r$ and~$d$. For some positive integer $N$ let 
	${g\colon \Delta_N \to \R^{d-1}}$ be an affine strong general position map, that is, a map such that the image of the vertex set is in strong general position. Then the map
    \begin{equation*}
        f\colon \Delta_N \longrightarrow \R^d,~ x \longmapsto (g(x), \dist(x, \sk_{d_1}(\Delta_N)))
    \end{equation*}
	that measures the distance to the 
	$d_1$-skeleton of~$\Delta_N$ in the last component (say for the standard Euclidean metric on the simplex) is continuous.
	Thus for sufficiently large $N$ we find pairwise disjoint faces $\sigma_1, \dots, \sigma_r$ of~$\Delta_N$ of dimensions
	$\dim\sigma_i \le d_i$ and such that ${f(\sigma_1) \cap \dots \cap f(\sigma_r)} \ne \emptyset$.
	Choose points $x_i \in \sigma_i$ with $f(x_1) = f(x_2) = \dots = f(x_r)$. Then 
	$g(x_1) = g(x_2) = \dots = g(x_r)$, $x_1 \in \sigma_1 \subseteq \sk_{d_1}(\Delta_N)$, and
    \begin{equation*}
        0 = \dist(x_1, \sk_{d_1}(\Delta_N)) = \dist(x_2, \sk_{d_1}(\Delta_N)) = \dots = \dist(x_r, \sk_{d_1}(\Delta_N)).
    \end{equation*}
	Thus the minimal supporting faces of the points $x_1, \dots, x_r$ determine $r$ pairwise disjoint faces 
	in $\sk_{d_1}(\Delta_N)$ that have a common point of intersection under~$g$. By strong general position we have 
	the bound $r(d-1-d_1) \le d-1$ and thus $d_1 \ge \frac{r-1}{r}(d-1)$.
\end{proof}

Now we return to the main result of the section.
As before, for a tuple $(d_1, \dots, d_r)$ with $d_1 \le \dots \le d_r$ let $(\widehat{d}_1, \dots, \widehat{d}_r)$ denote its  balanced replacement given by $\widehat{d}_i \coloneqq \min\{d_i, d_1+1\}$.

\begin{theorem} \label{thm:counterex-codim-3}
	Let $r, d \ge 2$, $N \ge 0$, and $2 \le  d_1 \le  \dots \le d_r \le \tfrac{rd-3}{r+1}$ be integers such that $(d_1, \dots, d_r)$ is admissible. 
	Assuming that the balanced replacement $(\widehat{d}_1, \dots, \widehat{d}_r)$ of $(d_1, \dots, d_r)$ is not admissible, that is,
    \begin{equation*}
    	\sum_{i=1}^r \widehat{d}_i = \sum_{i=1}^r \min\{d_i, d_1+1\} < (r-1)d,
    \end{equation*}
    there exists a continuous map $f \colon \Delta_{N} \to \R^d$ such that any pairwise disjoint faces $\sigma_1, \dots, \sigma_r$ of the simplex  $\Delta_{N}$ of dimensions $\dim(\sigma_1) \le d_1, \dots, \dim(\sigma_r) \le d_r$ satisfy $f(\sigma_1) \cap \dots \cap f(\sigma_r) = \emptyset$.
\end{theorem}

For the proof of the theorem we will use the following result of Mabillard and Wagner~\cite{mabillard2016eliminating, mabillard2016dagstuhl} who proved the sufficiency of the deleted product criterion in this setting (consult also Skopenkov~\cite{skopenkov2017eliminating}):

\begin{theorem}  \label{thm:mw-codim-3}
	Let $r\geq 2$, $d \ge 2$, and $2 \le d_1, \dots, d_r \le \tfrac{rd-3}{r+1}$ be integers. 
	Then, for a simplicial complex $K$, there exists a map $f \colon K \to \R^d$ such that any pairwise disjoint faces $\sigma_1, \dots, \sigma_r \subseteq K$ of dimensions $\dim(\sigma_1) \le d_1, \dots, \dim(\sigma_r) \le d_r$ satisfy $f(\sigma_1) \cap \dots \cap f(\sigma_r) = \emptyset$ if and only if there exists an $\Sym_r$-equivariant map $\Pi_{r}^{d_1, \dots, d_r}(K) \to S(W_r^{\oplus d})$.
\end{theorem} 

Now Theorem~\ref{thm:counterex-codim-3} follows by combining Theorem~\ref{thm:mw-codim-3} with Theorem~\ref{thm:equiv-map-exists} from the previous section.
Note that Mabillard and Wagner~\cite[Thm.~2]{mabillard2016eliminating} stated their theorem in the special case $d_1=\dots=d_r$, with the equivariant map defined on the whole deleted product.
The form needed in Theorem~\ref{thm:mw-codim-3}, where the equivariant map is given only on the subcomplex $\Pi_{r}^{d_1, \dots, d_r}(K)$ of the deleted product, is the case $E_0 = \emptyset$, $E_1 = \Pi_{r}^{d_1, \dots, d_r}(K)$ of~\cite[Thm.~1.4]{skopenkov2017eliminating}, applied to $\sk_{d_r}(K)$.

If $r$ is not a prime power, then the conclusion of Theorem~\ref{thm:counterex-codim-3} holds for every admissible tuple in this range, without any assumption on the balanced replacement.
Indeed, $\Pi_{N,r}^{d_1, \dots, d_r}$ is a free $\Sym_r$-complex, so it admits an $\Sym_r$-equivariant map to $S(W_r^{\oplus 2}) \subseteq S(W_r^{\oplus d})$ by Avvakumov, Karasev and Skopenkov~\cite{avvakumov2023stronger}, and Theorem~\ref{thm:mw-codim-3} applies.
Here the theorem of \"Ozaydin~\cite{ozaydin1987equivariant} is not sufficient, since the dimension $d_1 + \dots + d_r$ of $\Pi_{N,r}^{d_1, \dots, d_r}$ may exceed $(r-1)d$.
This proves Theorem~\ref{thm:main-counterexample} in case (a).

\section{Step 1 for improved counterexamples: the $r$-fold finger move}
\label{sec:finger-move}

In this section, we prove the $r$-fold finger move lemma (Lemma \ref{lem:r-finger-move}) by adapting the work of Mabillard and Wagner \cite[Lem.~43]{mabillard2014eliminating}, which was carried out in the case $d_1=\dots=d_r$. 
This is the first step toward obtaining the improved counterexamples to the topological AP-conjecture in Theorem~\ref{thm:main-counterexample}(b).

The assumptions of this section are that the $d_i$ satisfy $\lfloor  \frac{d}2  \rfloor \le d_1 \le \dots \le d_r \le d-2$ and $\sum_i d_i = (r-1)d$. We fix a $d_r$-dimensional simplicial complex $K$ on $N+1$ vertices, assume all of its faces are oriented, and recall (see Definition \ref{def:sym-prod-of-sk}):
\begin{equation*}
     \Pi_{r}^{d_1, \dots, d_r}(K) = \bigcup_{\sigma \in \Sym_r} \sk_{d_{\sigma(1)}}(K) \times_{\Delta} \dots \times_{\Delta} \sk_{d_{\sigma(r)}}(K) \subseteq \deletedProdNoBrackets{K}{r}.
\end{equation*}
Additionally, we will assume that $K$ contains $r$ pairwise disjoint faces of respective dimensions $d_1, \dots, d_r$, which means that $\Pi_{r}^{d_1, \dots, d_r}(K)$ is a regular $\Sym_r$-CW complex of dimension $\sum d_i = (r-1)d$.

Let $\Sym_r$ act on $W_r = \{ (x_1, \dots, x_r) \in \R^r \colon~ x_1+ \dots + x_r = 0\}$ by permuting the coordinates. This means that each transposition changes the orientation of $W_r$, so a permutation $\tau \in \Sym_r$ changes the orientation of $W_r$ by $\sign \tau$. 
If we now let $\Sym_r$ act diagonally on $W_r^{\oplus d}$, we have that $\tau \in \Sym_r$ changes the orientation of $W_r^{\oplus d}$ by $(\sign \tau)^d$. 
From now on, we fix an orientation on $W_r^{\oplus d}$, which is equivalent to choosing a generator of $\pi_{(r-1)d-1}(S(W_r^{\oplus d}))\cong H_{(r-1)d-1}(S(W_r^{\oplus d});\Z)$ or an isomorphism $\pi_{(r-1)d-1}(S(W_r^{\oplus d})) \cong \Z$. This $\Sym_r$-action defines an $\Sym_r$-module structure on $\pi_{(r-1)d-1}(S(W_r^{\oplus d})) \cong \Z$ given by
\begin{equation*}
    \Sym_r \longrightarrow \Aut(\Z), \qquad \tau \longmapsto (\sign \tau)^d \cdot \id_{\Z}.
\end{equation*}
From now on, we will denote this $\Sym_r$-module by $\pm \Z$.

On the other hand, the $\Sym_r$-action on $\Pi_{r}^{d_1, \dots, d_r}(K)$ induces an action on the group of cellular $m$-chains $C_m(\Pi_{r}^{d_1, \dots, d_r}(K))$. 
The action is generated by the action of the transpositions $(i,i+1) \in \Sym_r$:
\begin{equation*} \label{eq:transp-action}
    (i,i+1) \cdot (\mu_1 \times \dots \times \mu_i \times \mu_{i+1} \times \dots \times \mu_r) = (-1)^{\dim(\mu_i)\dim(\mu_{i+1})} (\mu_1 \times \dots \times \mu_{i+1} \times \mu_i \times \dots \times \mu_r).
\end{equation*}
Endowing $C_m(\Pi_{r}^{d_1, \dots, d_r}(K))$ with a structure of a $\Z[\Sym_r]$-module, we have that the equivariant cellular cochain groups are
\begin{align*}
    C^m_{\Sym_r}(\Pi_{r}^{d_1, \dots, d_r}(K); \pm\Z) &= \hom_{\Sym_r}(C_m(\Pi_{r}^{d_1, \dots, d_r}(K)), \pm\Z) \\
    &\subseteq \hom(C_m(\Pi_{r}^{d_1, \dots, d_r}(K)), \Z) = C^m(\Pi_{r}^{d_1, \dots, d_r}(K); \Z).
\end{align*}
The coboundary maps are given by
\begin{equation*}
    \delta \colon C^m_{\Sym_r}(\Pi_{r}^{d_1, \dots, d_r}(K); \pm\Z) \longrightarrow C^{m+1}_{\Sym_r}(\Pi_{r}^{d_1, \dots, d_r}(K); \pm\Z),\qquad c \longmapsto c \circ \partial,
\end{equation*}
where $\partial$ is the boundary operator on the cellular chains.
Then, the equivariant cohomology group $H^m_{\Sym_r}(\Pi_{r}^{d_1, \dots, d_r}(K); \pm\Z)$ is computed as the homology of this cochain complex \cite[Sec.~II.3]{tom1987transgroups}.
For an $m$-cell $\mu = \mu_1 \times \dots \times \mu_r$ of $\Pi_{r}^{d_1, \dots, d_r}(K)$ we set
\begin{equation*}
    c_{\mu} \in C^m_{\Sym_r}(\Pi_{r}^{d_1, \dots, d_r}(K); \pm\Z) = \hom_{\Z[\Sym_r]}(C_m(\Pi_{r}^{d_1, \dots, d_r}(K)), \pm\Z)
\end{equation*}
to be the associated equivariant cochain that maps $\mu$ to $1$, is extended equivariantly on the orbit $\Sym_r \cdot \mu \subseteq C_m(\Pi_{r}^{d_1, \dots, d_r}(K))$, and equals zero outside of this orbit.

For an integer $k \ge 2$ let $P_1, \dots, P_k \subseteq \R^n$ be polytopes of respective dimensions $m_i$ such that $\sum m_i = (k-1)n$. 
Assuming $P_i$ are in general position, their intersection $P_1 \cap \dots \cap P_k$ is either empty or a single point $x \in \R^n$; we will focus on the latter case. 
Suppose that $\R^n$ has the standard orientation, given by the standard basis of $\R^n$,  and that the $P_i$ are oriented. 
The \emph{$k$-signed intersection} of $(P_1, \dots, P_k)$ is a signed point $(\sign(x), x) \in \{\pm 1\} \times \R^n$ with $P_1\cap \dots\cap P_k=\{x\}$.
We write
\begin{equation} \label{eq:intersec-num}
    P_1 \cdot {\dots} \cdot P_k = \sign(x) = \pm 1 \in \Z
\end{equation}
and call $\sign(x)$ the \emph{$k$-intersection number} of $P_1, \dots, P_k$. 
Formally, it is defined as follows (see \cite[Def.~29]{mabillard2014eliminating}): for each $i$ let $v_i$ denote the positive basis of the orthogonal complement of the affine span of $P_i$ (that is, the basis of $P_i$ together with $v_i$ form a positive basis of $\R^n$) and let $\sign(x)$ be the sign of the basis $(v_1, \dots, v_k)$ of $\R^n$. 
For a general position PL-map $f \colon \Delta_N \to \R^n$ and pairwise disjoint faces $\sigma_1, \dots, \sigma_k$ of dimensions $m_i$ with $\sum m_i = (k-1)n$, we may also define the $k$-intersection number
\begin{equation*}
    f(\sigma_1) \cdot {\dots} \cdot f(\sigma_k) = \sum_{x} \sign(x) \in \Z,
\end{equation*}
where the sum is over all $k$-fold intersection points $x$ of $f(\sigma_1), \dots, f(\sigma_k)$. Indeed, by the PL general position $f(\sigma_1) \cap {\dots} \cap f(\sigma_k)$ is a union of points $x$, $f$ is an affine map on the preimage of each of them, and locally $\sign(x)$ is defined via \eqref{eq:intersec-num}.

For a general position PL-map $f \colon K \to \R^d$, the equivariant obstruction cocycle
\begin{equation*}
    \varphi_f \in C^{(r-1)d}_{\Sym_r}(\Pi_{r}^{d_1, \dots, d_r}(K); \pm \Z),
\end{equation*}
may be defined (see \cite[Lem.~41(b)]{mabillard2014eliminating}) by evaluating the 2-intersection number
\begin{equation} \label{eq:obstr-cochain}
    \varphi_f(\mu_1 \times \dots \times \mu_r) = \big(f(\mu_1) \times \dots \times f(\mu_r)\big) \cdot D_r(\R^d) \in \Z,
\end{equation}
where $D_r(\R^d) = \{(x_1, \dots, x_r) \in (\R^d)^r \colon x_1 = \dots = x_r\}$ is the diagonal and $\mu_1 \times \dots \times \mu_r$ is a maximal face of $\Pi_{r}^{d_1, \dots, d_r}(K)$. 
Alternatively (see also \cite[Lem.~41(b)]{mabillard2014eliminating}), this value can be expressed as the $r$-intersection number
\begin{equation} \label{eq:phi-and-intersec}
    \varphi_f(\mu_1 \times \dots \times \mu_r) = \varepsilon(d,\dim (\mu_1), \dots, \dim(\mu_r))~ f(\mu_1) \cdot {\dots} \cdot f(\mu_r) \in \Z,
\end{equation}
where $\varepsilon(d,\dim (\mu_1), \dots, \dim(\mu_r)) = \pm 1$ is a sign depending only on the dimensions $d$ and $\dim \mu_i$. Even though we will not need it, this sign has an explicit formula given in~\cite[Eq.~(13),~pg.~17]{mabillard2014eliminating}.

Let $(m_1, \dots, m_r)$ be equal to $(d_1, \dots, d_r)$ up to a permutation.
We will call a point $x \in \R^d$ an \emph{$(m_1, \dots, m_r)$-intersection point} of a map $f \colon K \to \R^d$ if $x \in f(\sigma_1) \cap \dots \cap f(\sigma_r)$, for pairwise disjoint faces $\sigma_1, \dots ,\sigma_r$ of $K$ of dimensions $\dim(\sigma_1) = m_1,\dots,\dim(\sigma_r) = m_r$.  If we do not want to specify the dimensions $m_i$, we will call such a point an \emph{$r$-fold intersection point}.
For a face $\tau$ of $K$ we denote by
    \[
        K_{\ge \tau} \coloneqq \bigcup_{\sigma \supseteq \tau} \relint(\sigma) \subseteq K
    \]
    the relatively open upper cone above $\tau$ and let
    \[
        K - \tau \coloneqq K\setminus K_{\ge \tau}
    \]
    be the largest subcomplex of $K$ not having $\tau$ as a face. Let
\begin{equation} \label{eq:self-intersec}
    \SI(f) = \{x \in K \colon |f^{-1}(f(x))| \ge 2\}
\end{equation}
be \emph{the self-intersection set} of $f$. 
If $f$ is a general position map, the codimension of $\SI(f)$ in $ K$ is at least the codimension of $K$ in $\R^d$. In the remainder of this section, our usual assumption $\dim(K) \le d-2$ will mean that $\SI(f)$ has codimension at least two in $K$.

As mentioned above, the proof of the following finger move lemma is a direct adaptation of the work of Mabillard and Wagner \cite[Lem.~43]{mabillard2014eliminating} to the setting of possibly nonequal dimensions $d_1,\dots ,d_r$.

\begin{lemma}[$r$-fold finger move] \label{lem:r-finger-move}
    Suppose that $r \ge 2$ and $\lfloor \frac{d}2 \rfloor \le d_1 \le \dots \le d_r \le d-2$ are integers such that $\sum_i d_i = (r-1)d$.
    Let $K$ be a $d_r$-dimensional simplicial complex and let $f \colon K \to \R^d$ be a general position PL-map. 
    Let $\varepsilon = \pm 1$ be a sign, and let $\mu$ be a codimension one face of $\Pi_{r}^{d_1, \dots, d_r}(K)$.
    Then, there exists a general position PL-map $g \colon K \to \R^d$ such that
    \begin{equation*} \label{eq:varphi-g-and-f}
        \varphi_g = \varphi_f + \varepsilon \delta c_{\mu} \in C^{(r-1)d}_{\Sym_r}(\Pi_{r}^{d_1, \dots, d_r}(K);\pm\Z).
    \end{equation*}
\end{lemma}

\begin{proof}
    Let $\mu = \mu_1 \times \dots \times \mu_r$ and denote by $m_i$ the dimensions $\dim(\mu_i)$ for $1\leq i\leq r$.
    Up to permutation, which only changes the cochain $c_\mu$ by a sign, we may assume that for some $0\le a\le r$, $[a] \subseteq [r]$ is the set of all indices $1 \le i \le r$ for which $\mu_i$ can be extended to a superface $\sigma_i$ of $\mu_i$ such that
    \begin{equation} \label{eq:is-max-face-of-Sigma}
        \mu_1 \times \dots \times \sigma_i \times \dots \times \mu_r \subseteq \Pi_{r}^{d_1, \dots, d_r}(K)
    \end{equation}
    is a face. If $a = 0$, then $\delta c_{\mu} = 0$ and we may take $g = f$, so we assume $a \ge 1$. For each maximal face of $\Pi_{r}^{d_1, \dots, d_r}(K)$ the dimensions of the $r$ faces that form it are $d_1, \dots, d_r$ (up to a permutation). 
    Thus, it follows that the dimensions $m_1, \dots, m_a$ are equal and we denote it by $m \coloneqq m_1=\dots=m_a$. Summing over all $\sigma_i$ satisfying~\eqref{eq:is-max-face-of-Sigma}, we have
    \begin{equation} \label{eq:coboundary}
        \delta c_{\mu} = \sum_{i = 1}^a (-1)^{(i-1)m} \sum_{\sigma_i} \sign(\sigma_i,\mu_i) c_{\mu_1 \times \dots \times \sigma_i \times \dots \times \mu_r} \in C^{(r-1)d}_{\Sym_r}(\Pi_{ r}^{d_1, \dots, d_r}(K); \pm\Z),
    \end{equation}
    where $\sign(\sigma_i,\mu_i) =\pm 1$ denotes the sign with which $\mu_i$ appears in the simplicial boundary $\partial \sigma_i$.
    
    We construct the map $g$ satisfying $\varphi_g = \varphi_f + \varepsilon \delta c_{\mu}$ in three steps. 
    In Step 1 we define auxiliary spheres $S_2, \dots, S_{r}$ of dimensions $\dim(S_j) = m_j$. They are utilized in Step 2, where we define the map $g$ by inductively modifying the map $f$. 
    Finally, in Step 3 we show that the equivariant cochains equality~$\varphi_g = \varphi_f + \varepsilon \delta c_{\mu}$ holds for such $g$, which finishes the proof.

\begin{figure}[htbp]
\centering
\begin{tikzpicture}[x=1.0cm,y=1.05cm,line width=0.7pt,
    line cap=round,line join=round]
  \definecolor{ballfill}{RGB}{220,237,240}
  \definecolor{ballblue}{RGB}{120,165,200}
  \definecolor{meetcolor}{RGB}{205,95,10}
  \def\R{1.65}
  \def\h{0.98}
  \def\diskdepth{0.38}
  \pgfmathsetmacro{\diskradius}{sqrt(\R*\R-\h*\h)}
  \pgfmathsetmacro{\ang}{asin(\h/\R)}
  \pgfmathsetmacro{\pole}{\R+\h}

  \draw[dash pattern=on 3pt off 3pt,rounded corners=14pt]
    (-3.5,-3.5) rectangle (3.5,3.5);
  \node at (3.04,-3.04) {$U$};

  \fill[ballfill] (0,0)
    ellipse[x radius=\diskradius cm,y radius=\diskdepth cm];

  \draw (\diskradius,0)
    arc[start angle=-\ang,end angle=180+\ang,radius=\R cm];
  \draw (-\diskradius,0)
    arc[start angle=180-\ang,end angle=360+\ang,radius=\R cm];

  \draw[ballblue,densely dotted] (\diskradius,0)
    arc[start angle=0,end angle=180,
      x radius=\diskradius cm,y radius=\diskdepth cm];
  \draw[ballblue] (-\diskradius,0)
    arc[start angle=180,end angle=360,
      x radius=\diskradius cm,y radius=\diskdepth cm];

  \draw[meetcolor] (0,3.32)--(0,\pole);
  \draw[meetcolor,dash pattern=on 3pt off 3pt]
    (0,\pole)--(0,-\pole);
  \draw[meetcolor] (0,-\pole)--(0,-3.1);

  \draw (-0.032,-0.032)--(0.032,0.032);
  \draw (-0.032,0.032)--(0.032,-0.032);

  \node[text=meetcolor,anchor=north west,inner sep=0pt] at (0.70,3.30)
    {$\relint(f(\mu_1))$};
  \draw[meetcolor,line width=0.55pt,-stealth]
    (0.64,3.07)--(0,2.94);

  \node at (1.86,1.95) {$S_j$};
  \node[anchor=east,inner sep=0pt] at (-0.15,0.035) {$x$};

  \node[text=ballblue] at (2.05,0.80) {$B$};
  \draw[ballblue,line width=0.55pt,-stealth]
    (1.89,0.66)--(0.88,0.10);
\end{tikzpicture}
    \caption{Ball $B$ intersects $\relint (f(\mu_1))$ transversely at $x$ in a neighborhood $U$.}
    \label{fig:intersec-Sj}
\end{figure}
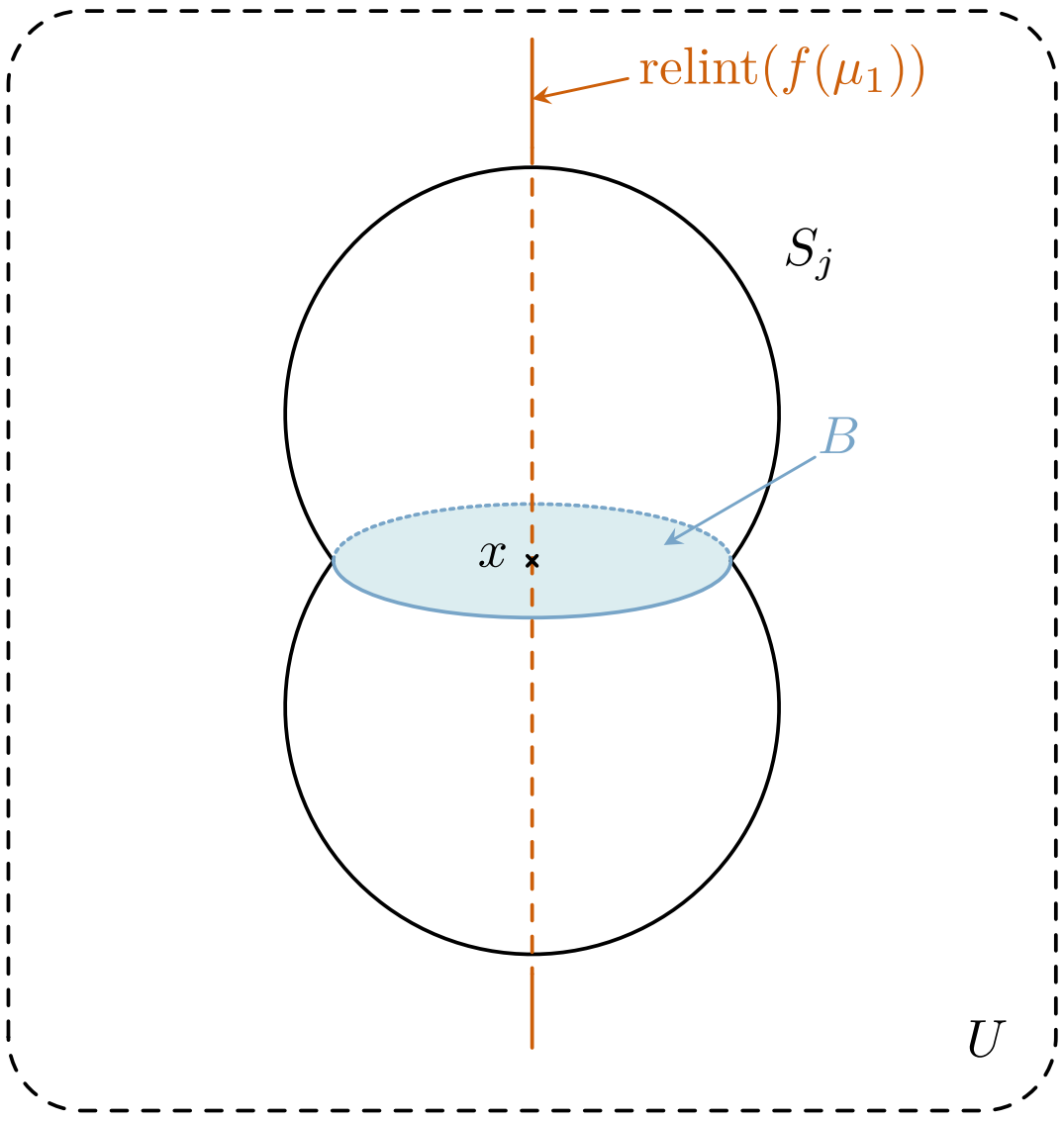

    \emph{Step 1.} Here we define the spheres $S_{2}, \dots, S_r$ and exhibit some intersection properties. 
    This is done in analogy with \cite[Proof~of~Lem.~43]{mabillard2014eliminating}, where the case $m_1=\dots=m_r$ is considered.
    Let $x \in \relint (f(\mu_1))$ be a generic point such that $f$ is linear on a neighborhood of $f^{-1}(x)$ inside $\relint (\mu_1)$ and which does not belong to $f(K-\mu_1)$; such a point exists for codimension reasons. 
    We fix a small regular neighborhood $U$ of $x$ in $\R^d$ that contains no $r$-fold intersection point of $f$. 
    Let $B \ni x$ be a disk of dimension $d-m_1$ inside $U$ which is transversal to $\relint (f(\mu_1))$ at $x$ and $S_{2}, \dots, S_r \subseteq U$ be general position PL spheres of dimensions $\dim(S_j) = m_j$ such that $\bigcap_{2 \le j \le r} S_j = \partial B$.
    Such spheres exist.
    A smooth model, which can be triangulated, is the following.
    With $c_j \coloneqq d - m_j$ we have $\sum_{j \ge 2} (c_j - 1) = m_1 - (r-2)$, so we may write $\R^d = \R^{d-m_1} \times \R^{r-2} \times \prod_{j \ge 2} \R^{c_j - 1}$ with coordinates $(u, w, v_2, \dots, v_r)$ in which $\partial B = \{|u| = 1,~ w = 0,~ v_2 = \dots = v_r = 0\}$.
    For affinely independent points $a_2, \dots, a_r \in \R^{r-2}$ let $S_j$ be the round $m_j$-sphere given by $v_j = 0$ and $|u|^2 + |w|^2 + \sum_{i \neq j} |v_i|^2 - 2\langle a_j, w \rangle = 1$.
    Each $S_j$ contains $\partial B$, and on $\bigcap_{2 \le j \le r} S_j$ all $v_j$ vanish and $\langle a_j - a_i, w \rangle = 0$ for all $i, j$, hence $w = 0$.
    See Figure \ref{fig:intersec-Sj} for an illustration.

    An orientation of $B$ may be chosen such that 
    \begin{equation*} \label{eq:orient-B}
        f(\mu_1) \cdot B = \varepsilon (-1)^{m+1} \varepsilon(d,m_1+1,m_2, \dots, m_r),
    \end{equation*}
    where $m=m_1=\dots=m_a$, $\varepsilon(d,m_1+1,m_2, \dots, m_r)$ is the sign from \eqref{eq:phi-and-intersec}, and the right hand side is a sign chosen to fit the calculations in Step 3.
 	Consequently, for each $(m_1+1)$-dimensional superface $\sigma_1$ of $\mu_1$ for which \eqref{eq:is-max-face-of-Sigma} holds, we have
\begin{align} \label{eq:intersec-num-long}
f(\sigma_1) \cdot \partial B &= (-1)^{m+1} \partial (f(\sigma_1)) \cdot B \notag \\
&= (-1)^{m+1} \sign(\sigma_1,\mu_1) f(\mu_1) \cdot B \notag\\
&= \varepsilon \sign(\sigma_1,\mu_1) \varepsilon(d,m_1+1, m_2, \dots, m_r).
\end{align}
	Here the first equality follows from the boundary formula $\partial(f(\sigma)) \cdot B = (-1)^{\dim f(\sigma)} f(\sigma) \cdot \partial B$ (see \cite[Lem.~28]{mabillard2014eliminating}), the second equality holds since $f(\mu_1)$ is the only summand of $\partial(f(\sigma_1))$ intersecting $B$ (and it appears with a sign $\sign(\sigma_1,\mu_1)$), and the third equality follows from the choice of the sign $f(\mu_1) \cdot B$.

Moreover, the orientations of $S_{2}, \dots, S_r$ can be chosen such that the induced orientation on the intersection $S_{2} \cap {\dots} \cap S_r$ agrees with that of $\partial B$ (see \cite[Def.~29~and~Lem.~27~(a)]{mabillard2014eliminating}). Therefore, we conclude from \eqref{eq:intersec-num-long} that
    \begin{align} \label{eq:intersec-f-sign}
        f(\sigma_1) \cdot S_{2} \cdot {\dots} \cdot S_r &= f(\sigma_1) \cdot \partial B = \varepsilon \sign(\sigma_1,\mu_1) \varepsilon(d,m_1+1, m_2, \dots, m_r).
    \end{align}

\emph{Step 2.} Here we define the general position PL-map $g \colon K \to \R^d$ together with a homotopy $H \colon I \times K \to \R^d$ between $f$ and $g$. Our construction of $g$ is done similarly as in \cite[proof~of~Lem.~43]{mabillard2014eliminating} where the case $m_1=\dots=m_r$ is treated; in addition to that, we keep track of the homotopy $H$.

As mentioned before, we define $g$ from $f$ inductively through a sequence of maps
\begin{equation*}
    f = f_1, f_{2}, \dots, f_r = g \colon K \longrightarrow \R^d
\end{equation*}
and a sequence of homotopies $f\circ \mathrm{proj}_2 = H_1, H_2, \dots, H_r \colon I \times K \to \R^d$
such that for each $1\leq j\leq  r$ the following properties hold:
\begin{compactenum}[\rm \quad (a)]
  \item assuming $j \ge 2$, $f_j = f_{j-1}$ on $K - \mu_j$, while $H_j(0,\cdot) = f_{j-1}$ and $H_j(1,\cdot) = f_{j}$,
    \item for each $t \in I$ we have that $(H_j(t, \cdot))^{-1}(U)$ is contained in $K_{\ge \mu_1} \sqcup \dots \sqcup K_{\ge \mu_j}$, and
    \item assuming $j \ge 2$, the set of \mbox{$r$-fold intersection} points of $H_j(t, \cdot)$ in $\R^d \setminus U$ remains constant as $t$ goes from 0 to 1.
\end{compactenum}
The final homotopy $H$ between $f$ and $g$ is then the concatenation of $H_1, \dots, H_r$.

\begin{figure}[h]
\centering
\begin{tikzpicture}[x=0.7cm,y=0.7cm,semithick,
    sphere/.style={green!60!black},
    pipe/.style={red!85!black},
    edge/.style={violet!70},
    page/.style={cyan!65!blue},
    rearentrance/.style={page,dash pattern=on 0.9pt off 0.9pt}]
  \coordinate (A) at (5.55,-2.38);
  \coordinate (C) at (7.95,-5.70);
  \coordinate (T1) at (7.30,-0.28);
  \coordinate (T2) at (9.80,-2.62);
  \coordinate (T3) at (10.05,-4.82);
  \coordinate (P) at (6.39,-3.542);
  \coordinate (O) at ([shift={(194:4.79)}]P);

  \draw[page,dashed] (A)--(intersection of A--T2 and T1--C);
  \draw[page,dashed] (A)--(intersection of A--T3 and T2--C);
  \draw[page] (intersection of A--T3 and T2--C)--(T3)--(C);
  \draw[page] (intersection of A--T2 and T1--C)--(T2)--(C);
  \draw[page] (A)--(T1)--(C);
  \draw[edge] (A)--(C);

  \coordinate (Etop) at (6.26375047,-3.36735482);
  \coordinate (Ebottom) at (6.51624953,-3.71664518);
  \begin{scope}[shift={(O)},rotate=14]
    \draw[sphere] (9.59:1.2)
      arc[start angle=9.59,end angle=350.41,radius=1.2];
    \coordinate (Stop) at (1.183,0.2);
    \coordinate (Sbottom) at (1.183,-0.2);
  \end{scope}
  \draw[pipe] (Stop)--(Etop) (Sbottom)--(Ebottom);

  \draw[rearentrance] plot[domain=0:180,samples=65,variable=\t]
    ({6.39000000+(-0.12624953)*cos(\t)+(0.44330000)*sin(\t)},
     {-3.54200000+(0.17464518)*cos(\t)+(0.11986000)*sin(\t)});
  \draw[rearentrance] plot[domain=0:180,samples=65,variable=\t]
    ({6.39000000+(-0.12624953)*cos(\t)+(0.47580000)*sin(\t)},
     {-3.54200000+(0.17464518)*cos(\t)+(-0.16614000)*sin(\t)});
  \begin{scope}
    \clip plot[domain=0:180,samples=65,variable=\t]
    ({6.39000000+(-0.12624953)*cos(\t)+(0.11830000)*sin(\t)},
     {-3.54200000+(0.17464518)*cos(\t)+(0.42406000)*sin(\t)}) --cycle;
    \draw[page,solid] plot[domain=0:180,samples=65,variable=\t]
    ({6.39000000+(-0.12624953)*cos(\t)+(0.44330000)*sin(\t)},
     {-3.54200000+(0.17464518)*cos(\t)+(0.11986000)*sin(\t)});
    \draw[page,solid] plot[domain=0:180,samples=65,variable=\t]
    ({6.39000000+(-0.12624953)*cos(\t)+(0.47580000)*sin(\t)},
     {-3.54200000+(0.17464518)*cos(\t)+(-0.16614000)*sin(\t)});
  \end{scope}
  \draw[page] plot[domain=0:180,samples=65,variable=\t]
    ({6.39000000+(-0.12624953)*cos(\t)+(0.11830000)*sin(\t)},
     {-3.54200000+(0.17464518)*cos(\t)+(0.42406000)*sin(\t)});

  \node[sphere] at (0.55,-5.95) {$S_j$};
  \node[pipe] at (4.6,-3.4) {$P_j$};
  \node[page,anchor=west] at (7.5,-0.7) {$f_{j-1}(\sigma_j')$};
  \node[page] at (9.75,-2.05) {$f_{j-1}(\sigma_j'')$};
  \node[page,anchor=west] at (9.7,-4.2) {$f_{j-1}(\sigma_j''')$};
  \node[edge] at (6.6,-6.0) {$f_{j-1}(\mu_j)$};
  \draw[edge,->] (6.75,-5.6) to[bend left=35] (7.2,-5.0);
\end{tikzpicture}
    \caption{Pipe $P_j$ connecting the sphere $S_j$ and the image $f_{j-1}(\mu_j)$ of a face $\mu_j$. Images of superfaces $\sigma_j', \sigma_j'', \sigma_j'''$ of $\mu_j$ are shown on the right.}
    \label{fig:piping}
\end{figure}
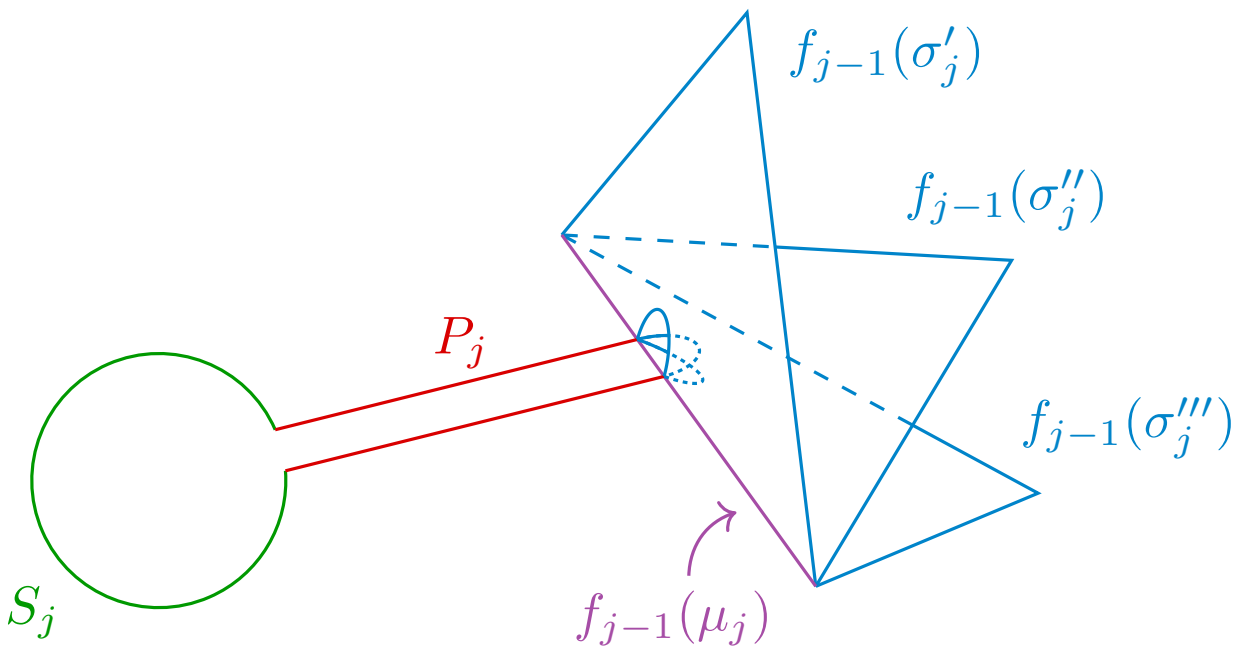

We define $f_j$ by induction on $1\leq j\leq r$. 
For the base case $j=1$, we note that item (b) holds for $f_1=f$ and $H_1= f\circ \mathrm{proj}_2$ by the definition of a small regular neighborhood $U$ of $x$. 
Suppose that $2 \le j \le r$ and that $f_{j-1}$ and $H_{j-1}$ have been defined satisfying items (a)--(c). 
Let $y \in \relint(\mu_j)$ be a point outside of the self-intersection set $\SI(f_{j-1})$ and let $z \in S_j \setminus \cup_{i \neq j} S_i$; the latter point exists by the general position and dimension assumptions on the spheres. For a general position PL path $\lambda$ from $z$ to $f_{j-1}(y)$, which avoids the polyhedron $f_{j-1}(K)$ and the spheres $S_i$ (they are all of codimension at least two) except at the end points, let $P_j \approx [0,1] \times S^{m_j-1}$ be the pipe induced by the path connecting $S_j$ and $f_{j-1}(\mu_j)$. 
Moreover, $P_j$ can be chosen such that it preserves orientation at both ends \cite[Sec.~3.2]{mabillard2014eliminating} and such that it avoids the closed polyhedron $f_{j-1}(K-\mu_j)$ of codimension at least two. 
We further assume that the pipe is attached to $S_j$ at a small $(m_j-1)$-sphere centered at $z$ and to $f_{j-1}(\mu_j)$ at a small sphere $f_{j-1}(\partial V_j)$ centered at $f_{j-1}(y)$, where $V_j \subseteq \relint(\mu_j)$ is a small $m_j$-ball around $y$. 
The extension
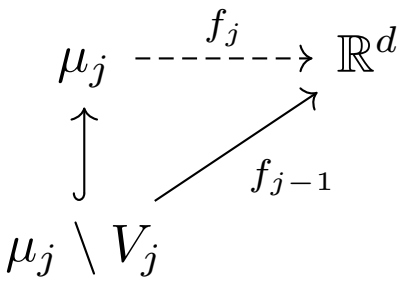
\begin{equation*}
    \begin{tikzcd}
        \mu_j \arrow[r, dashed, "f_j"] & \R^d\\
        \mu_j \setminus V_j \arrow[u, hook] \arrow[ur, "f_{j-1}"'] & 
    \end{tikzcd}
\end{equation*}
is defined such that the image $f_{j}(\mu_j)$ equals $S_j$ piped along $P_j$ to $f_{j-1}(\mu_j)$. 
See Figure \ref{fig:piping} for illustration. 
Let $O_j$ be a union of $U$ and a small regular neighborhood of the path $\lambda$ (such that it contains $f_{j-1}(V_j)$). 
Then, $O_j$ can be assumed to be PL homeomorphic to a $d$-ball in $\R^d$ such that $O_j\setminus U$ is disjoint from $f_{j-1}(K-\mu_j)$ since $P_j$ is. Thus, there is a homotopy $H_j \colon I \times \mu_j \to \R^d$ with $H_j(0, \cdot) = f_{j-1}$ and $H_j(1, \cdot) = f_{j}$ which is stagnant on $\mu_j \setminus V_j$ and that moves from $f_{j-1}|_{V_j}$ to $f_j|_{V_j}$ inside the ball $O_j$.
Let $W_j \subseteq f_{j-1}^{-1}(O_j) \cap K_{\ge \mu_j}$ be a small open set in $K_{\ge \mu_j}$ such that $W_j \cap \mu_j = V_j$ and such that $W_j \cap \relint(\tau)$ is an interior of a PL ball in $\relint(\tau)$, for every superface $\tau$ of $\mu_j$. ($W_j$ is represented by a union of small blue half discs in Figure~\ref{fig:piping}.)
Since $O_j$ is a $d$-ball there are no obstructions to the PL-extension problem
\begin{equation*}
    \begin{tikzcd}
        \overline{W}_j \arrow[r, dashed, "f_j"] & O_j\\
        (\partial W_j) \cup V_j \arrow[u, hook] \arrow[ur, "f_{j-1} \cup f_j"'] & 
    \end{tikzcd}
\end{equation*}
where $\overline{W}_j$ is the closure of $W_j$ in $K_{\ge \mu_j}$. Moreover, for the same reason, there are no obstructions for extending the homotopy $H_j$ from $I \times V_j$ to $H_j \colon I \times \overline{W}_j \to O_j$ that interpolates between $f_{j-1}$ and $f_j$.
Finally, gluing defines an extension of $f_j$ to the entire $K$
\begin{equation*}
    \begin{tikzcd}
        K \arrow[r, dashed, "f_j"] & \R^d\\
        K \setminus W_j \arrow[u, hook] \arrow[ur, "f_{j-1}"'] & 
    \end{tikzcd}
\end{equation*}
and the entire homotopy $H_j \colon I \times K \to \R^d$ between $f_{j-1}$ and $f_j$ that is stagnant outside of $W_j$.

To finish the inductive step, we verify that $f_j$ and $H_j$ satisfy (a)--(c). Since $f_{j-1}$ was changed on $W_j \subseteq K_{\ge \mu_j}$ via homotopy $H_j$ to define $f_j$, we see that property (a) holds. By inductive hypothesis, we have $f_{j-1}^{-1}(U) \subseteq K_{\ge \mu_1} \sqcup \dots \sqcup K_{\ge \mu_{j-1}}$. The fact that $H_j(t, \cdot) = H_j(0, \cdot)=f_{j-1}$ outside of $W_j$, for each $t \in I$, means that $(H_j(t, \cdot))^{-1}(U) \subseteq (H_j(0, \cdot))^{-1}(U) \cup K_{\ge \mu_j}$, which yields property (b). 
Finally, property (c) holds since by the construction of the pipe $P_j$ and the neighborhood $O_j$, we have that the $H_j(t, \cdot)$-preimage of $O_j\setminus U$ is contained in $K_{\ge \mu_j}$. Thus, since the $H_j(t, \cdot)$ does not have new image points outside of $O_j$ compared to $H_j(0, \cdot)=f_{j-1}$, property (c) holds.
This completes Step 2.

\emph{Step 3.} Here we verify the equality of equivariant cochains $\varphi_{g} = \varphi_f + \varepsilon \delta c_\mu$. We note that a map $h \colon K \to \R^d$ has a $(d_1, \dots, d_r)$-intersection point if and only if the image of the product $\Sym_r$-equivariant \emph{test map} 
\[
    h^{\times r} \colon \Pi_{r}^{d_1, \dots, d_r}(K) \longrightarrow (\R^d)^r, (x_1, \dots, x_r) \longmapsto (h(x_1), \dots, h(x_r))
\]
intersects the diagonal $D_r(\R^d)$, where $\Sym_r$ acts on the codomain by permuting the $r$ coordinates and the diagonal is its invariant subspace. Moreover, if $h$ is a generic PL map, like $f$ and $g$, then $h^{\times r}$ maps the codimension one skeleton of $\Pi_{r}^{d_1, \dots, d_r}(K)$ away from the diagonal.
The homotopy $H\colon f \simeq g$ induces the $\Sym_r$-equivariant product homotopy $H^{\times r} \colon I \times \Pi_{r}^{d_1, \dots, d_r}(K) \to (\R^d)^r$ between the associated test maps $f^{\times r}$ and $ g^{\times r}$. By the properties (a)--(c) of $H$ from Step 2, the product homotopy $H^{\times r}$ avoids the diagonal $D_r(\R^d) \subseteq (\R^d)^r$ on the codimension two skeleton of $\Pi_{r}^{d_1, \dots, d_r}(K)$. Indeed, by property (b) an $r$-fold intersection point of $H(t, \cdot)$ in $U$ comes from pairwise disjoint faces $\rho_1, \dots, \rho_r$ of $K$ with $\rho_i \supseteq \mu_{\pi(i)}$ for some permutation $\pi \in \Sym_r$, so that $\sum_i \dim(\rho_i) \ge (r-1)d-1$, while by property (c) the $r$-fold intersection points in $\R^d \setminus U$ are those of the general position map $f$. Therefore, by tom Dieck~\cite[Lem.~3.14]{tom1987transgroups} we have that $\varphi_f-\varphi_g=\delta d(f, H, g)$, where
\[
    d(f, H, g) \in C^{(r-1)d-1}_{\Sym_r}(\Pi_{r}^{d_1, \dots, d_r}(K);\pm\Z)
\]
is the \emph{difference cochain}\footnote{Following the notation from tom Dieck~\cite[Lem.~3.14]{tom1987transgroups} the precise notation for the difference cochain would be $d(f^{\times r}, H^{\times r}, g^{\times r})$; however, we will write $d(f, H, g)$ for simplicity.} of the $\Sym_r$-equivariant homotopy $H^{\times r}$. Using the $\Sym_r$-equivariant orthogonal splitting $W_r^{\oplus d} \oplus D_r(\R^d) \cong (\R^d)^r$, we can describe $d(f, H, g)$ as mapping a codimension one face $\tau\subseteq \Pi_{r}^{d_1, \dots, d_r}(K)$ by the rule
\begin{align} \label{eq:d(tau)}
    d(f,H,g)(\tau) &= \deg\left(\partial (I \times \tau\right) \overset{H^{\times r}}{\longrightarrow} (\R^d)^r \setminus D_r(\R^d) \overset{\simeq}{\longrightarrow} W_r^{\oplus d} \setminus \{0\} \overset{\simeq}{\longrightarrow} S(W_r^{\oplus d})) \notag \\
    &= H^{\times r}(I \times \tau) \cdot D_r(\R^d) \in \Z,
\end{align}
where the second equality follows from Mabillard and Wagner~\cite[Lem.~41(b)]{mabillard2014eliminating}, similar to the obstruction cochain formula~\eqref{eq:obstr-cochain}.
For more details on difference cochains, consult tom Dieck \cite[Sec.~III.3, pg.~117]{tom1987transgroups} or Fomenko and Fuchs~\cite[Ch.~2, Lec.~18, Lem.~2]{fomenko2016homotopical} for a nonequivariant version.

In conclusion, it is enough to prove the equivariant cochain equality $d(f, H, g) = -\varepsilon c_\mu$, which would yield the desired equality $\varphi_g-\varphi_f = -\delta d(f, H, g) = \varepsilon \delta c_\mu$. To this end, we recall that a basis of the free abelian group $C^{(r-1)d-1}_{\Sym_r}(\Pi_{r}^{d_1, \dots, d_r}(K);\pm\Z)$ is given by the indicator equivariant cochains $c_{\tau}$, where $\tau$ ranges over orbit representatives of codimension one faces of $\Pi_{r}^{d_1, \dots, d_r}(K)$. We first show that $d(f, H, g)$ is an integral multiple of a single basis element $ c_\mu$. Indeed, by the choice of the open set $U$ and the properties (b) and (c) from Step 2 it follows that the set of signed $r$-fold intersection points in $\R^d \setminus U$ of $H(t, \cdot)$ does not change as $t$ goes from 0 to 1. Additionally, for any $t \in I$, the $r$-intersection points in $U$ of a map $H(t,\cdot)$ have the $H(t,\cdot)$-preimage in $K_{\ge \mu_1} \cup \dots \cup K_{\ge \mu_r}$. Therefore, for a codimension one face $\tau \subseteq \Pi_{r}^{d_1, \dots, d_r}(K)$ not in the orbit $\Sym_r \mu$, we have that $d(f, H, g)(\tau) = 0 $. Thus, $d(f, H, g)$ does not have a $c_\tau$-summand in the basis expression, and is therefore a multiple of the basis element $c_\mu$. In particular, we have that $\varphi_g - \varphi_f = -\delta d(f, H, g) = b \delta c_\mu$, for some $b \in \Z$.

To see that $b=\varepsilon$ we evaluate $\varphi_g - \varphi_f$ at a top-dimensional superface $\sigma_1\times\mu_2\times \dots \times \mu_r \subseteq \Pi_{r}^{d_1, \dots, d_r}(K)$ of $\mu$. Indeed, by our construction of the map $g$, we have
    \begin{align} \label{eq:intersec-g-and-f}
        g(\sigma_1) \cdot g(\mu_2) \cdot  {\dots} \cdot g(\mu_r)
        &= f(\sigma_1) \cdot f(\mu_2) \cdot  {\dots} \cdot f(\mu_r) + f(\sigma_1) \cdot S_{2} \cdot {\dots} \cdot S_r\notag\\
        &= f(\sigma_1) \cdot f(\mu_2) \cdot  {\dots} \cdot f(\mu_r) +  \varepsilon \sign(\sigma_1,\mu_1) \varepsilon(d,m_1+1, m_2, \dots, m_r),
    \end{align}
    where the second equality follows from~\eqref{eq:intersec-f-sign}.
    We recall that relation \eqref{eq:phi-and-intersec} describes the value of the obstruction cocycle of a map $h \colon K \to \R^d$ as a signed $r$-intersection number 
    \[
        \varphi_h(\sigma_1 \times \mu_2 \times \dots \times \mu_r) = \varepsilon(d, m_1+1, m_2, \dots, m_r) h(\sigma_1) \cdot h(\mu_2) \cdot {\dots} \cdot h(\mu_r).
    \]
    Thus, multiplying \eqref{eq:intersec-g-and-f} with the sign $\varepsilon(d, m_1+1, m_2, \dots, m_r)$ we obtain that
    \begin{align*} \label{eq:phi=phi+eps}
        \varphi_{g}(\sigma_1 \times \mu_2 \times  \dots \times \mu_r) &= \varphi_f(\sigma_1 \times \mu_2 \times  \dots \times \mu_r) + \varepsilon \sign(\sigma_1,\mu_1) \notag \\
        &= \varphi_f(\sigma_1 \times \mu_2 \times  \dots \times \mu_r) + \varepsilon (\delta c_{\mu})(\sigma_1 \times \mu_2 \times  \dots \times \mu_r),
    \end{align*}
    where the second equality follows from the coboundary formula \eqref{eq:coboundary}. Thus, the desired equality of cochains $\varphi_{g} = \varphi_f + \varepsilon \delta c_\mu$ holds, which completes Step 3 and the proof.
\end{proof}

We have the following consequence of the previous Lemma \ref{lem:r-finger-move}, originally due to Mabillard and Wagner \cite[Cor.~44]{mabillard2014eliminating} for $d_1=\dots=d_r$.

\begin{corollary} \label{cor:class-to-cocycle}
    Suppose that $r \ge 2$ and $\lfloor \frac{d}2 \rfloor \le d_1 \le \dots \le d_r \le d-2$ are integers such that $\sum_i d_i = (r-1)d$.
    Let $K$ be a $d_r$-dimensional simplicial complex and let $f \colon K \to \R^d$ be a general position PL-map such that
    \[
        [\varphi_f] = 0 \in H^{(r-1)d}_{\Sym_r}(\Pi_{r}^{d_1, \dots, d_r}(K);\pm\Z).
    \]
    Then, there exists a general position PL-map $g \colon K \to \R^d$ with
    \[
        \varphi_g = 0 \in C^{(r-1)d}_{\Sym_r}(\Pi_{r}^{d_1, \dots, d_r}(K);\pm\Z).
    \]
\end{corollary}
\begin{proof}
    Write $\varphi_f = \sum_{\mu \in A} n_\mu \delta c_{\mu}$, where $n_\mu$ is a nonzero integer and the summation goes over some subset $A$ of orbit representatives of codimension one faces. The proof goes by induction on $n \coloneqq \sum_{\mu \in A} |n_{\mu}| \in \Z_{ \ge 0}$. If $n = 0$, we immediately have $\varphi_f = 0$. Otherwise, let $\mu \in A$ and $\varepsilon = -\sign(n_\mu) = \pm 1$. By Lemma \ref{lem:r-finger-move}, there exists a general position PL-map $g \colon K \to \R^d$ such that
    \[
        \varphi_g = \varphi_f + \varepsilon \delta c_{\mu},
    \]
    so the claim follows by inductive hypothesis.
\end{proof}

\section{Step 2 for improved counterexamples: local disjunction lemma}
\label{sec:local-disjunction}

In this section we carry out the second step for obtaining improved counterexamples to the topological AP-conjecture (see Theorem~\ref{thm:global-disj}). 
We do so by adapting the Global Disjunction theorem in codimension 2 of Avvakumov, Mabillard, Skopenkov, and Wagner \cite[Thm.~1.11(a)--(b)]{avvakumov2021eliminating}.
Originally, they proved the result for equal dimensions $d_1 = \dots = d_r \le d-2$, and we adapt their proof to the case where the $d_i$ are not necessarily equal. 
The codimension 3 case of Theorem~\ref{thm:global-disj} below was essentially obtained by Mabillard and Wagner \cite[Thm.~17]{mabillard2014eliminating}.

For a simplicial complex $K$ and its face $\tau$, as before, we denote by $K_{\ge \tau}$ the union of relative interiors of those faces that contain $\tau$ and by $K-\tau \coloneqq K\setminus K_{\ge\tau}$ the largest subcomplex of $K$ not having $\tau$ as a face. Suppose that the integers $r \ge 2$ and $d_1, \dots, d_r \le \dim(K) \le d$ are such that $\sum_i d_i = (r-1)d$. 
Then, for a general position PL-map $f \colon K \to \R^d$ the intersection $f(\sigma_1) \cap \dots \cap f(\sigma_r)$ of images of pairwise disjoint faces is empty or zero-dimensional, i.e., a finite set of points, whenever $\sigma_1,\dots,\sigma_r$ are faces of $K$ of dimensions $\dim(\sigma_1) = d_1,\dots,\dim(\sigma_r) = d_r$, respectively.
 If the intersection is nonempty, we will call a point $x \in f(\sigma_1) \cap \dots \cap f(\sigma_r)$ a \emph{$(d_1, \dots, d_r)$-intersection point} of $f$.
As before, let
\begin{equation*}
    \SI(f) = \{x \in K \colon |f^{-1}(f(x))| \ge 2\}
\end{equation*}
be \emph{the self-intersection set} of $f$. We recall that if $f$ is a general position map, the codimension of $\SI(f) \subseteq K$ is at least the codimension of $K \subseteq \R^d$. In the remainder of this section, our usual assumption $\dim(K) \le d-2$ yields that $\SI(f) \subseteq K$ has codimension at least two.

\begin{theorem}
\label{thm:global-disj}
    Let $r \ge 2$ and $d \ge 5$ be integers such that $\lfloor  \frac{d}2 \rfloor \le  d_1 \le \dots \le d_r \le d-2$, $d_r \ge 3$, and $\sum_i d_i = (r-1)d$. 
   Let $K$ be a $d_r$-dimensional simplicial complex and let
    \[
        f \colon K \longrightarrow \R^d
    \]
    be a general position PL-map. Suppose that, for some pairwise disjoint faces $\sigma_1, \dots, \sigma_r$ of $K$ of dimensions $\dim(\sigma_1) = d_1,\dots,\dim(\sigma_r) = d_r$ we have that
    \begin{equation*}
        x, y \in f(\sigma_1) \cap \dots \cap f(\sigma_r)
    \end{equation*}
    are two points with opposite $r$-intersection signs.
    Then, there exists a general position PL-map $f' \colon K \to \R^d$ such that $f' = f$ on $(K-\sigma_1) \cap \dots \cap (K-\sigma_r)$ and such that the signed $(d_1, \dots, d_r)$-intersection points of $f'$ are the same as those of $f$, except for $x$ and $y$.
\end{theorem}

We point out that the dimension assumption $\lfloor \frac{d}2 \rfloor \le  d_1 \le \dots \le d_r \le d-2$ and the fact that $\sigma_1, \dots, \sigma_r$ are pairwise disjoint faces mean that no two distinct $\sigma_i$ and $\sigma_j$ have a common superface. 
Thus, relatively open cones $K_{\ge \sigma_1}, \dots, K_{\ge \sigma_r}$ are pairwise disjoint, so the complement in $K$ of their (disjoint) union equals $(K-\sigma_1) \cap \dots \cap (K-\sigma_r)$.

Let $B^d$ denote a $d$-dimensional PL ball. 
A PL-map $f \colon M \to B^d$ from a compact PL manifold with boundary is called \emph{proper} if $f^{-1}(\partial B^d) = \partial M$. 
If $f$ is also an embedding, then $f(M) \subseteq B^d$ is called a \emph{proper PL submanifold}. 
We will sometimes drop PL from notation, but we will always work in that category. 
Towards the proof of Theorem \ref{thm:global-disj} we will need the following codimension 2 lemma on surgery of intersections by Avvakumov, Mabillard, Skopenkov, and Wagner {\cite[Lem.~2.1]{avvakumov2021eliminating}}.

\begin{lemma}
\label{lem:surgery-of-intersec}
    Let $p,q \le d-2$ be integers and let
    \[
        f \colon B^p \longrightarrow B^d \hspace{3mm} \text{and} \hspace{3mm} g \colon B^q \longrightarrow B^d
    \]
    be two PL-maps. Assume that $f$ and $g$ are proper embeddings in general position, and that $f(B^p) \cap g(B^q) \subseteq B^d$ is a proper submanifold. Then for any two interior points
    \[  
        x,y \in f(B^p) \cap g(B^q)
    \]
    (which may belong to different connected components of $f(B^p) \cap g(B^q)$), the following two statements hold:
    \begin{compactenum}[\rm \quad (i)]
        \item Assuming $p+q > d$, then there is a proper general position PL-map $f' \colon B^p \to B^d$ such that $f'=f$ on $\partial B^p$ and on a neighborhood of $\{f^{-1}(x), f^{-1}(y)\}$, and $x$ and $y$ are in the interior of a PL $(p+q-d)$-ball in $f'(B^p) \cap g(B^q)$.
        \item Assuming $p+q = d \ge q+3$, $f(B^p) \cap g(B^q) = \{x, y\}$, and that $x$ and $y$ have opposite 2-intersection signs, then there is a general position PL-map $f' \colon B^p \to B^d$ such that $f'=f$ on $\partial B^p$ and $f'(B^p) \cap g(B^q) = \emptyset$.
    \end{compactenum}
\end{lemma}

\begin{figure}[htbp]
\centering
\begin{tikzpicture}[x=0.72cm,y=0.72cm,line width=0.6pt,
  line cap=round,line join=round]
  \definecolor{surfacefront}{RGB}{220,237,240}
  \colorlet{surfaceunder}{surfacefront}
  \definecolor{surfaceedge}{RGB}{120,165,200}
  \definecolor{planefill}{RGB}{245,212,100}
  \definecolor{planelabel}{RGB}{225,170,0}
  \definecolor{meetcolor}{RGB}{205,95,10}
  \definecolor{flabel}{RGB}{80,160,140}
  \definecolor{tlabel}{RGB}{110,155,190}
  \def\wf{2.35}
  \def\wb{1.7}
  \def\depth{1.1}
  \def\extent{1.45}
  \def\hf{2.0}
  \pgfmathsetmacro{\hb}{\hf*\wb/\wf}
  \pgfmathsetmacro{\wx}{\wf-0.42*(\wf-\wb)/\depth}
  \tikzset{hidden/.style={dash pattern=on 2.5pt off 2.5pt},
    intersection/.style={draw=meetcolor,line width=0.9pt}}

  \def\clipwalls{%
    \pgfseteorule
    \clip (-5,-3) rectangle (5,5)
      plot[domain=1:\extent,samples=40]
        ({\wf*\x},{\hf*(\x*\x-1)})
      -- plot[domain=\extent:1,samples=40]
        ({\wb*\x},{\hb*(\x*\x-1)+\depth}) --cycle
      plot[domain=-\extent:-1,samples=40]
        ({\wf*\x},{\hf*(\x*\x-1)})
      -- plot[domain=-1:-\extent,samples=40]
        ({\wb*\x},{\hb*(\x*\x-1)+\depth}) --cycle;
  }
  \def\trough{%
    \draw[surfaceedge] plot[domain=-\extent:\extent,samples=81]
      ({\wf*\x},{\hf*(\x*\x-1)});
    \draw[surfaceedge] plot[domain=-\extent:\extent,samples=81]
      ({\wb*\x},{\hb*(\x*\x-1)+\depth});
    \foreach \s in {-1,1}{
      \draw[surfaceedge] ({\s*\wf*\extent},{\hf*(\extent*\extent-1)})
        --({\s*\wb*\extent},{\hb*(\extent*\extent-1)+\depth});
    }
  }
  \def\planeboundary{%
    \draw[planelabel] (-3.43,-0.45)--(3.43,-0.45)--(2.17,1.32)
      --(-2.17,1.32)--cycle;
  }
  \def\surfaces{%
    \fill[surfacefront]
      plot[domain=-\extent:\extent,samples=81]
        ({\wf*\x},{\hf*(\x*\x-1)})
      --plot[domain=\extent:-\extent,samples=81]
        ({\wb*\x},{\hb*(\x*\x-1)+\depth})--cycle;
    \fill[surfaceunder]
      plot[domain=1:\extent,samples=40]
        ({\wf*\x},{\hf*(\x*\x-1)})
      --plot[domain=\extent:1,samples=40]
        ({\wb*\x},{\hb*(\x*\x-1)+\depth})--cycle;
    \begin{scope}
      \clipwalls
      \fill[planefill,fill opacity=0.8]
        (-3.43,-0.45)--(3.43,-0.45)--(2.17,1.32)--(-2.17,1.32)--cycle;
    \end{scope}

    \begin{scope}[hidden] \trough \end{scope}
    \begin{scope}
      \pgfseteorule
      \clip (-5,-3) rectangle (5,5)
        ({-\wf-0.45*(\wf-\wb)/\depth},-0.45)
        --({\wf+0.45*(\wf-\wb)/\depth},-0.45)
        --({\wf-1.32*(\wf-\wb)/\depth},1.32)
        --({-\wf+1.32*(\wf-\wb)/\depth},1.32)--cycle;
      \trough
    \end{scope}
    \begin{scope}[hidden] \planeboundary \end{scope}
    \begin{scope} \clipwalls \planeboundary \end{scope}
  }

  \foreach \panel/\shift in {0/0,1/8.2}{
    \begin{scope}[shift={(\shift,0)}]
      \surfaces
      \draw[intersection] (-\wf,0)--(-\wb,\depth);
      \draw[intersection] (\wf,0)--(\wb,\depth);

      \ifnum\panel=1
        \def\uppercurve{%
          (-1.55,0.99)
          .. controls (-2.08,0.99) and (-1.75,-0.64) .. (0,-0.64)
          .. controls (1.75,-0.64) and (2.08,0.99) .. (1.80,0.99)
        }
        \def\lowercurve{%
          (-2.02,0.59)
          .. controls (-2.00,0.59) and (-1.90,-0.88) .. (0,-0.88)
          .. controls (1.90,-0.88) and (2.10,0.59) .. (2.00,0.59)
        }
        \def\lowerboundary{%
          \draw[surfaceedge,hidden] \uppercurve;
          \draw[surfaceedge] \lowercurve;
        }
        \begin{scope}[hidden]
          \lowerboundary
        \end{scope}
        \begin{scope}
          \clip (-4,-3) rectangle (4,-0.45);
          \fill[surfacefront]
            \uppercurve -- (2.02,0.59)
            .. controls (2.10,0.59) and (1.90,-0.88) .. (0,-0.88)
            .. controls (-1.90,-0.88) and (-2.10,0.59) .. (-2.02,0.59)
            --cycle;
          \lowerboundary
        \end{scope}
        \fill[surfacefront]
          (-1.80,0.99)--(1.80,0.99)
          .. controls (2.04,1.00) and (2.19,0.63) .. (2.02,0.59)
          --(-2.02,0.59)
          .. controls (-2.19,0.63) and (-2.04,1.00) .. (-1.80,0.99)
          --cycle;
        \draw[surfaceedge] (-1.80,0.99)--(1.80,0.99);
        \draw[intersection] (-2.02,0.59)--(2.02,0.59);
        \foreach \s in {-1,1}{
          \begin{scope}[xscale=\s]
            \draw[surfaceedge] (1.80,0.99)
              .. controls (2.04,1.00) and (2.09,0.63) .. (2.02,0.59);

          \end{scope}
        }

      \fi

      \foreach \s in {-1,1}{
        \fill ({\s*(\wx + 0.05)},0.32) circle[radius=1.3pt];
      }
      \node[left,inner sep=3pt] at (-\wx,0.45) {$x$};
      \node[right,inner sep=3pt] at (\wx,0.45) {$y$};

      \ifnum\panel=0
        \node[anchor=east,text=flabel] at (-1.2,3.15) {$f(B^p)$};
      \else
        \node[anchor=east,text=tlabel] at (-1.2,3.15) {$f'(B^p)$};
      \fi
      \draw[surfaceedge,-stealth] (-1.95,2.84)--(-2.8,1.85);
      \node[text=planelabel] at (1.6,3.15) {$g(B^q)$};
      \draw[planelabel,-stealth] (1.6,2.84)--(1.6,1.25);

      \ifnum\panel=0
        \node[text=meetcolor] at (-0.2,1.95) {$f(B^p)\cap g(B^q)$};
      \else
        \node[text=meetcolor] at (-0.2,1.95) {$f'(B^p)\cap g(B^q)$};
      \fi
      \draw[meetcolor,line width=0.55pt,-stealth]
        (-1.10,1.72)--(-1.72,1.066);
      \draw[meetcolor,line width=0.55pt,-stealth]
        (1.10,1.72)--(1.72,1.066);
      \ifnum\panel=1
        \draw[meetcolor,line width=0.55pt,-stealth]
          (0,1.72)--(0,0.59);
      \fi

    \end{scope}
  }
\end{tikzpicture}
    \caption{Illustration of Lemma \ref{lem:surgery-of-intersec}(i): $x$ and $y$ are in the same connected component of the modified intersection $f'(B^p) \cap g(B^q)$, so a regular neighborhood of a general position PL path between them is the required PL $(p+q-d)$-ball.}
    \label{fig:srgery-of-intersec}
\end{figure}
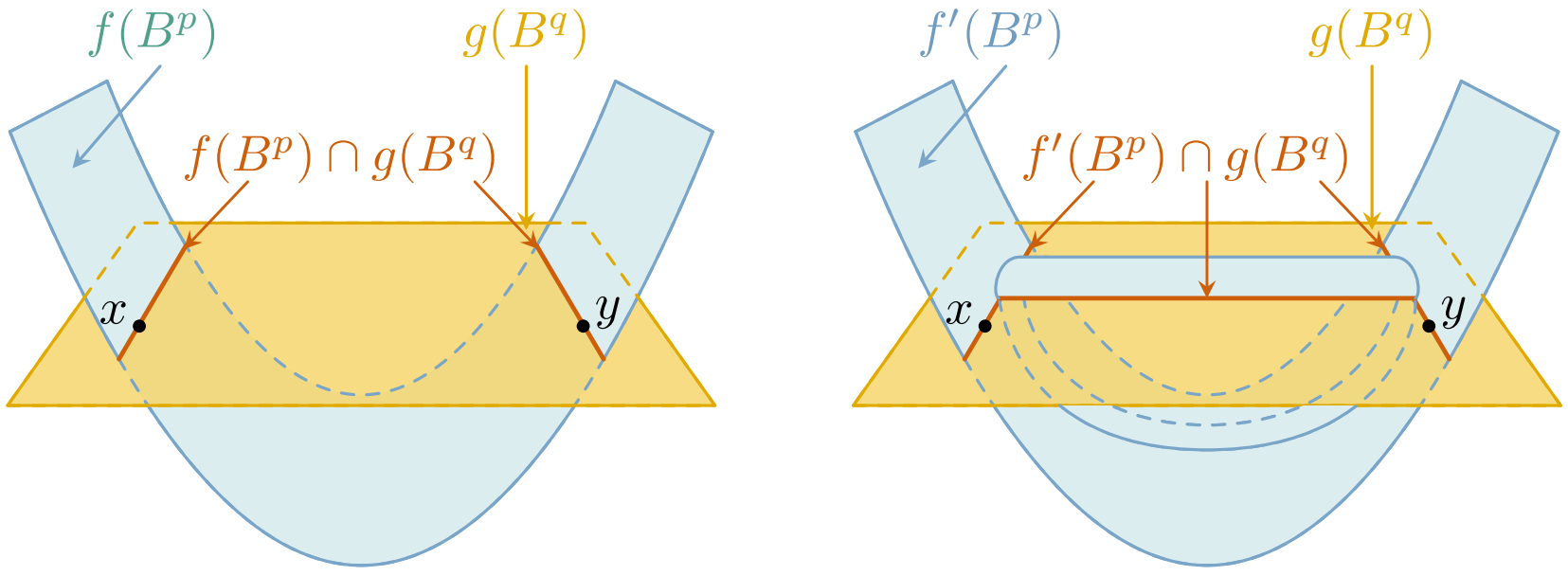

With this key lemma we may now prove the main result of this section.

\begin{proof}[Proof of Theorem \ref{thm:global-disj}]
    Let us show that we can deform $f$ into $f'$ by defining a sequence of general position PL-maps
    \[
        f=f_1, f_2, \dots, f_{r} = f' \colon K \longrightarrow \R^d
    \]
    such that for each $1\leq i\leq r-1$:
    \begin{compactenum}[\rm \quad (a)]
        \item $f_i = f_{i-1}$ on $K-\sigma_{i}$ (assuming $i \ge 2$),
        \item $f_i$ and $f_{i-1}$ have identical signed $r$-fold $(d_1, \dots, d_r)$-intersection points (assuming $i \ge 2$), and
        \item $x$ and $y$ are in the interior of a PL-ball of dimension $(\sum_{j = 1}^i d_j - (i-1)d)$: 
        \[
            B_i \subseteq f_i(\relint(\sigma_1)) \cap \dots \cap f_i(\relint(\sigma_i)).
        \]
    \end{compactenum}
    Lastly, the map $f_r$ will be defined so that
    \begin{compactenum}[\rm \quad (a)]
        \item $f_r = f_{r-1}$ on $K-\sigma_{r}$, and
        \item[(b')] signed $r$-fold $(d_1, \dots, d_r)$-intersection points of $f_r$ are those of $f_{r-1}$, except for $x$ and $y$.
    \end{compactenum}
    We note that the existence of such $f_i$ in the case where $d_1 = \dots = d_r$ was proved in \cite[Lem.~2.2]{avvakumov2021eliminating}, for $1 \le i < r$, and in \cite[proof~of~Thm.~1.11(a)--(b)]{avvakumov2021eliminating} for $i=r$.

    The rest of the proof is split into two steps. In Step 1 we construct $f_i$ inductively for $1 \le i \le r-1$ and in Step 2 we construct $f_r$.

    \emph{Step 1.} 
    For $i=1$ we have that $f=f_1$ satisfies property (c). 
    Indeed, since $\SI(f) \cap \relint(\sigma_1)$ has codimension at least 2 in $\relint(\sigma_1)$, there is a PL path connecting the points $f^{-1}(x) \cap \relint(\sigma_1)$ and $f^{-1}(y) \cap \relint(\sigma_1)$ lying in $\relint(\sigma_1) \setminus \SI(f)$ (except at the endpoints). 
    Then, the $f$-image of a regular neighborhood in $\relint(\sigma_1)$ of that path may be taken as the PL $d_1$-ball $B_1 \subseteq f(\sigma_1)$. 
    This completes the inductive base.
        
    Assume that $2 \le i \le r-1$ and that $f_{i-1}$ has already been defined satisfying properties (a)--(c). The goal is to define $f_i$ satisfying (a)--(c).
    
    Both preimages $f_{i-1}^{-1}(x)$ and $f_{i-1}^{-1}(y)$ consist of $r$ points, with one point in each of the relative interiors $\relint(\sigma_1), \dots, \relint(\sigma_r)$. 
    Moreover, for a small enough regular neighborhood $N_x$ of $x$ in $\R^d$, we have that $f^{-1}_{i-1}(N_x) \cap \relint(\sigma_j)$ is a small $d_j$-ball around $f_{i-1}^{-1}(x) \cap \relint(\sigma_j)$ on which $f_{i-1}$ is affine, for each $j=1, \dots, r$. 
    Since $f_{i-1}$ is a general position PL-map, it follows that $N_x \cap B_{i-1} \cap f_{i-1}(\sigma_i)$ is a PL $(d_1 + \dots + d_i - (i-1)d)$-ball and let $x' \neq x$ be a point in it. 
    Similarly, point $y' \neq y$ is defined to be in the analogous neighborhood $N_y \cap B_{i-1} \cap f_{i-1}(\sigma_i)$ of $y$.
    Next, we define two paths $\lambda_+$ and $\lambda_-$ from $x'$ to $y'$, as illustrated in Figure \ref{fig:inductive-step}:
    \begin{compactitem}[\quad --]
        \item Let first $\theta_+ \subseteq \relint(\sigma_i)$ be a path connecting points $f_{i-1}^{-1}(x') \cap \relint (\sigma_i)$ and $f_{i-1}^{-1}(y') \cap \relint (\sigma_i)$. Since $\SI(f_{i-1}) \cap \sigma_i \subseteq \sigma_i$ has codimension at least two, $\theta_+$ can be chosen to avoid that set except at the endpoints. Let $\lambda_+ \coloneqq f_{i-1}(\theta_+)$ be the image path from $x'$ to $y'$ in $f_{i-1}(\relint(\sigma_i))$. By construction, it follows that 
        \[
            f^{-1}_{i-1}(\lambda_+) = \theta_+ \cup f^{-1}_{i-1}(x') \cup f^{-1}_{i-1}(y').
        \]
        \item The second path from $x'$ to $y'$ is $\lambda_- \subseteq B_{i-1} \subseteq f_{i-1}(\relint(\sigma_1)) \cap \dots \cap f_{i-1}(\relint(\sigma_{i-1}))$. It can be chosen to avoid the set $f_{i-1}((K-\sigma_1) \cap \dots \cap (K-\sigma_{i-1})) \cap B_{i-1}$ as well as the $f_{i-1}$-images in $B_{i-1}$ of the sets $K_{\ge \sigma_j} \setminus \relint(\sigma_j)$ for $1 \le j \le i-1$, all of which have codimension at least 2 in $B_{i-1}$. In particular, it follows that $f_{i-1}^{-1}(\lambda_-) \subseteq K$ is a disjoint union of paths $f_{i-1}^{-1}(\lambda_-) \cap \relint(\sigma_j)$ connecting points $f_{i-1}^{-1}(x') \cap \relint(\sigma_j)$ and $f_{i-1}^{-1}(y') \cap \relint(\sigma_j)$, for each $1\leq j\leq  i-1$.
    \end{compactitem}

\begin{figure}[htbp]
\centering
\begin{tikzpicture}[x=1.0cm,y=1.0cm,line width=0.65pt,
    line cap=round,line join=round]
  \definecolor{surfacefill}{RGB}{220,237,240}
  \definecolor{surfaceedge}{RGB}{120,165,200}
  \definecolor{planefill}{RGB}{245,212,100}
  \definecolor{planelabel}{RGB}{225,170,0}
  \definecolor{meetcolor}{RGB}{205,95,10}
  \definecolor{flabel}{RGB}{80,160,140}
  \definecolor{pathgreen}{RGB}{30,145,65}
  \def\wf{2.35}
  \def\wb{1.7}
  \def\depth{1.1}
  \def\extent{1.45}
  \def\hf{2.0}
  \pgfmathsetmacro{\hb}{\hf*\wb/\wf}
  \pgfmathsetmacro{\hp}{0.2*\hf+0.8*\hb}
  \pgfmathsetmacro{\wp}{0.2*\wf+0.8*\wb}
  \pgfmathsetmacro{\wx}{(1-0.42/\depth)*\wf+0.42/\depth*\wb}
  \tikzset{hidden/.style={dash pattern=on 3pt off 2.5pt},
    ball/.style={solid,draw=black!60,line width=0.4pt}}

  \def\clipwalls{%
    \pgfseteorule
    \clip (-5,-2) rectangle (5,4)
      plot[domain=1:\extent,samples=40] ({\wf*\x},{\hf*(\x*\x-1)})
      -- plot[domain=\extent:1,samples=40]
        ({\wb*\x},{\hb*(\x*\x-1)+\depth}) --cycle
      plot[domain=-\extent:-1,samples=40] ({\wf*\x},{\hf*(\x*\x-1)})
      -- plot[domain=-1:-\extent,samples=40]
        ({\wb*\x},{\hb*(\x*\x-1)+\depth}) --cycle;
  }
  \fill[surfacefill]
    plot[domain=-\extent:\extent,samples=81]
      ({\wf*\x},{\hf*(\x*\x-1)})
    --plot[domain=\extent:-\extent,samples=81]
      ({\wb*\x},{\hb*(\x*\x-1)+\depth})--cycle;
  \begin{scope}
    \clipwalls
    \fill[planefill,fill opacity=0.8]
      (-3.43,-0.45)--(3.43,-0.45)--(2.17,1.32)--(-2.17,1.32)--cycle;
    \fill[black,fill opacity=0.09] (0,0.55)
      ellipse[x radius=2.65,y radius=0.64];
  \end{scope}

  \def\trough{%
    \draw[surfaceedge] plot[domain=-\extent:\extent,samples=81]
      ({\wf*\x},{\hf*(\x*\x-1)});
    \draw[surfaceedge] plot[domain=-\extent:\extent,samples=81]
      ({\wb*\x},{\hb*(\x*\x-1)+\depth});
    \foreach \s in {-1,1}{
      \draw[surfaceedge] ({\s*\wf*\extent},{\hf*(\extent*\extent-1)})
        --({\s*\wb*\extent},{\hb*(\extent*\extent-1)+\depth});
    }
    \draw[pathgreen,line width=0.95pt] plot[domain=-1:1,samples=65]
      ({\wp*\x},{\hp*(\x*\x-1)+0.8*\depth});
  }
  \begin{scope}[hidden] \trough \end{scope}
  \begin{scope}
    \pgfseteorule
    \clip (-5,-2) rectangle (5,4)
      ({-\wf-0.45*(\wf-\wb)/\depth},-0.45)
      --({\wf+0.45*(\wf-\wb)/\depth},-0.45)
      --({\wf-1.32*(\wf-\wb)/\depth},1.32)
      --({-\wf+1.32*(\wf-\wb)/\depth},1.32)--cycle;
    \trough
  \end{scope}

  \def\planeboundary{%
    \draw[planelabel] (-3.43,-0.45)--(3.43,-0.45)--(2.17,1.32)
      --(-2.17,1.32)--cycle;
  }
  \begin{scope}[hidden]
    \planeboundary
    \draw[black!60,line width=0.4pt] (0,0.55) ellipse[x radius=2.65,y radius=0.64];
  \end{scope}
  \begin{scope}
    \clipwalls
    \planeboundary
    \draw[ball] (0,0.55) ellipse[x radius=2.65,y radius=0.64];
  \end{scope}

  \draw[meetcolor,line width=0.9pt] (-\wf,0)--(-\wb,\depth);
  \draw[meetcolor,line width=0.9pt] (\wf,0)--(\wb,\depth);
  \draw[pathgreen,line width=0.95pt] (-\wp,0.88)--(\wp,0.88);
  \foreach \s in {-1,1}{
    \fill ({\s*\wx},0.42) circle[radius=1.3pt];
    \fill ({\s*\wp},0.88) circle[radius=1.3pt];
  }
  \node[left,inner sep=4pt] at (-\wx,0.42) {$x$};
  \node[above left,inner sep=3pt] at (-\wp,0.88) {$x'$};
  \node[right,inner sep=4pt] at (\wx,0.42) {$y$};
  \node[above right,inner sep=3pt] at (\wp,0.88) {$y'$};
  \node[text=pathgreen,below,inner sep=3pt] at (0,0.88) {$\lambda_-$};
  \node[text=pathgreen,below,inner sep=3pt] at (0,{0.8*\depth-\hp}) {$\lambda_+$};

  \node at (0.1,1.85) {$B_{i-1}$};
  \draw[black!60,-stealth] (0.1,1.64)--(0.6,1.03);
  \node[text=flabel,anchor=east] at (-1.7,3.25) {$f_{i-1}(\sigma_i)$};
  \draw[surfaceedge,-stealth] (-2.05,3.04)--(-2.8,1.85);
  \node[text=planelabel] at (1.1,3.25)
    {$f_{i-1}(\sigma_1)\cap\dots\cap f_{i-1}(\sigma_{i-1})$};
  \draw[planelabel,-stealth] (1.15,3.04)--(1.15,1.25);
\end{tikzpicture}
        \caption{Inductive step in the proof of Theorem \ref{thm:global-disj} for defining $f_i$ out of $f_{i-1}$.}
        \label{fig:inductive-step}
    \end{figure}
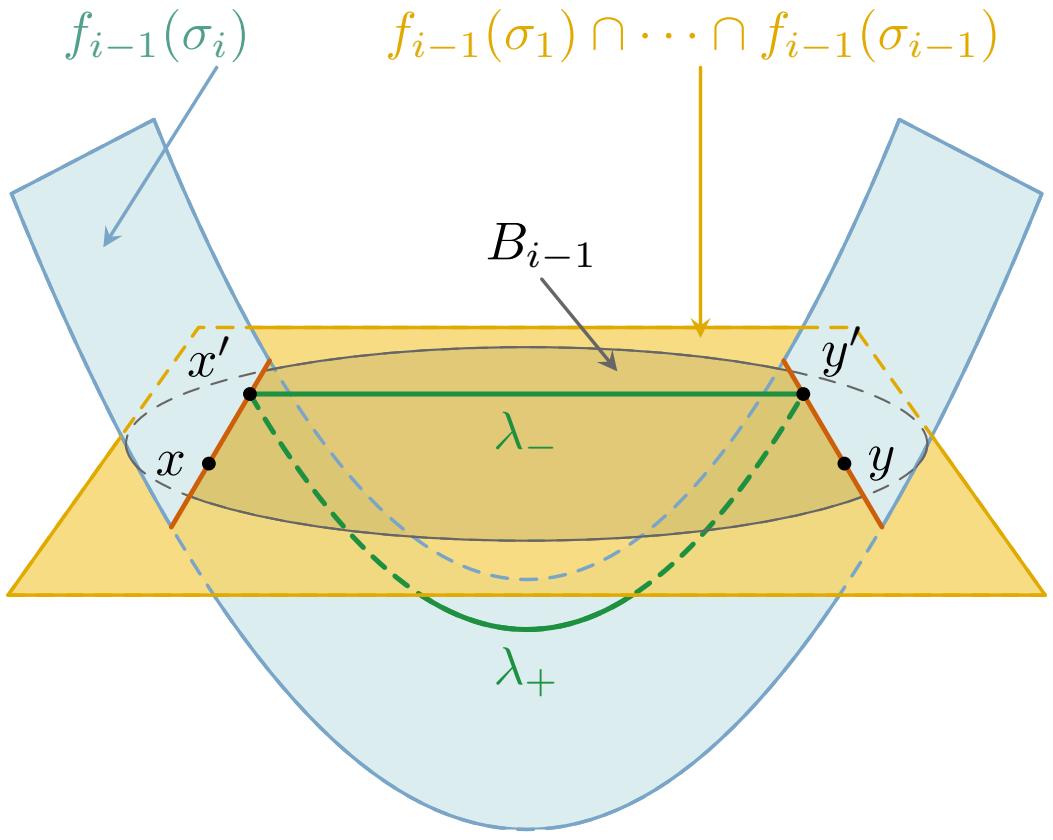
 
 Now, $\lambda_+ \cup \lambda_-$ determines a loop in $\R^d$ and since $\dim(K) = d_r \le d-2$ it follows that $\lambda_+ \cup \lambda_-$ can be filled with a general position PL 2-ball $D \subseteq \R^d$ such that
    \begin{equation*}
        D \cap f_{i-1}(K) = \lambda_+ \cup \lambda_- \cup \{f_{i-1}(p_1), \dots, f_{i-1}(p_m)\},
    \end{equation*}
    where the points $f_{i-1}(p_j)$ lie in the interior of $D$ and $m \ge 0$.
    We point out that if $d_r < d-2$, then necessarily $m=0$, as generically the interior of $D$ does not intersect $K$. 
    However, if $d_r = d-2$, this intersection might be a zero-dimensional set $\{f_{i-1}(p_1), \dots, f_{i-1}(p_m)\}$, for generic points $p_1, \dots, p_m \in K \setminus \SI(f_{i-1})$ which lie on top-dimensional faces of $K$. 
    In other words, each of the $p_j$ is in the relative interior of a face of $K$ of dimension $d_r = d-2$ and $f_{i-1}$ is injective around it. 
    Let $U(D)$ be a small regular neighborhood of $D$ in $\R^d$, which does not contain $x$ and $y$. 
    Then, we have that $f_{i-1}^{-1}(U(D))$ decomposes as a disjoint union of the following open sets:
    \begin{compactitem}
        \item $V_i \coloneqq f_{i-1}^{-1}(U(D)) \cap K_{\ge \sigma_i}$ such that $U_i \coloneqq f_{i-1}^{-1}(U(D)) \cap \relint(\sigma_i)$ is a small regular neighborhood (in $\relint(\sigma_i)$) of the path $\theta_+$.
        \item $f_{i-1}^{-1}(U(D)) \cap K_{\ge \sigma_j}$, for each $1\leq j\leq i-1$, where $f_{i-1}^{-1}(U(D)) \cap \relint(\sigma_j)$ is a small regular neighborhood (in $\relint(\sigma_j)$) of the path $f_{i-1}^{-1}(\lambda_-) \cap \relint(\sigma_j)$.
        \item A small regular $d_r$-ball around the point $p_j$ in the interior of the supporting maximal face of $K$, for each $1\leq j\leq  m$. These $d_r$-balls are disjoint from $\SI(f_{i-1})$ and their $f_{i-1}$-images are disjoint from the open sets from the previous two bullet points.
    \end{compactitem}
    We may now apply Lemma \ref{lem:surgery-of-intersec}(i) to points $x'$ and $y'$, and the maps
    \begin{equation*}
        f_{i-1}|_{U_i} \colon U_i = \sigma_i \cap f_{i-1}^{-1}(U(D)) \longrightarrow U(D) \qquad \text{and} \qquad \iota \colon B_{i-1} \cap U(D) \longhookrightarrow U(D),
    \end{equation*}
    since $B_{i-1} \cap U(D)$ is a regular $\dim(B_{i-1})$-dimensional neighborhood of $\lambda_-$ in $B_{i-1}$. Moreover,
    \begin{equation*}
        \im(f_{i-1}|_{U_i}) \cap \im(\iota) = f_{i-1}(\sigma_i) \cap B_{i-1} \cap U(D) \subseteq U(D)
    \end{equation*}
    is a proper submanifold. Therefore, by Lemma \ref{lem:surgery-of-intersec}(i), $f_{i-1}|_{U_i}$ can be redefined on $U_i \subseteq \relint(\sigma_i)$ into a general position PL-map $f_i \colon U_i \to U(D)$ which:
    \begin{compactenum}[\rm \quad (1)]
        \item agrees with $f_{i-1}$ on the boundary $\partial(U_i) \subseteq \sigma_i$ and on the neighborhoods of the points $\sigma_i \cap f_{i-1}^{-1}(x')$ and $\sigma_i \cap f_{i-1}^{-1}(y')$, and
        \item $x'$ and $y'$ are in the interior of a PL $(\sum_{j=1}^i d_j-(i-1)d)$-ball in $f_i(U_i) \cap B_{i-1} \cap U(D)$. 
    \end{compactenum}
    By item (1) the map $f_i$ can be extended by $f_{i-1}$ outside of $U_i$ to define a general position PL-map
    
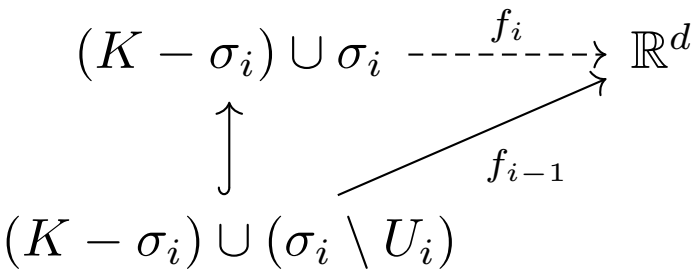
\begin{equation*}
        \begin{tikzcd}
            (K-\sigma_i) \cup \sigma_i \arrow[r, "f_i", dashed] & \R^d\\
            (K-\sigma_i) \cup (\sigma_i \setminus U_i) \arrow[u, hook] \arrow[ur, "f_{i-1}"'] &
        \end{tikzcd}
    \end{equation*}
    By item (2) it follows that $x'$ and $y'$ are in the same path component of $f_i(\sigma_i) \cap B_{i-1} \cap U(D)$, while by our assumptions $x$ and $x'$, and $y$ and $y'$ are in the same path component of $f_i(\sigma_i) \cap B_{i-1}$, so a PL regular neighborhood of a general position PL path connecting $x$ to $y$ through $x'$ and $y'$ is the required PL-ball of dimension $\sum_{j = 1}^i d_j - (i-1)d$: 
    \[
    B_i \subseteq f_i(\sigma_i) \cap B_{i-1} \subseteq f_i(\sigma_1) \cap \dots \cap f_i(\sigma_i)
    \] 
    	which is needed for property (c).
    As explained in the next paragraph, $f_i$ can be further extended to a general position PL-map $f_i \colon K \to \R^d$ which satisfies property (b), while (a) is satisfied by construction.
    
    Indeed, to see that $f_i \colon K \to \R^d$ can be defined so that the property (b) holds, recall first that $V_i =  f_{i-1}^{-1}(U(D)) \cap K_{\ge \sigma_i}$ is a neighborhood of $U_i$ in $K_{\ge \sigma_i}$. There are no obstructions to the PL extension problem
    \begin{equation*}
        \begin{tikzcd}
            \overline{V}_i \arrow[r, "f_i"] &  U(D)\\
            U_i \cup (\partial (V_i) \setminus U_i) \arrow[u, hook] \arrow[ur, "f_i \cup f_{i-1}"'] & 
        \end{tikzcd}
    \end{equation*}
    where $\overline{V}_i$ denotes the closure of $V_i \subseteq K_{\ge \sigma_i}$.
    Moreover, such $f_i \colon \overline{V}_i \to U(D)$ can be chosen to be in general position. The map $f_i \colon K \to \R^d$ is then defined on all of $K$ by extension
    \begin{equation*}
        \begin{tikzcd}
            K \arrow[r, "f_i"]  & \R^d\\
            K\setminus V_i \arrow[u, hook] \arrow[ur, "f_{i-1}"']  &
        \end{tikzcd}
    \end{equation*}
    and is therefore a PL general position map. Let us verify that such $f_i$ satisfies property (b). 
    We first note that $f_{i-1}$ and $f_i$ differ only on $f^{-1}_{i-1}(U(D))$ and the restriction of $f_i$ maps $f^{-1}_{i-1}(U(D)) \to U(D)$. 
    Therefore, since all of the $(d_1, \dots, d_r)$-intersection points of $f_{i-1}$ lie in $\R^d \setminus U(D)$, it follows that they are also $(d_1, \dots, d_r)$-intersection points of $f_{i}$. 
    On the other hand, $f_i$ also does not have any such points in $U(D)$. 
    By the dimension assumptions $\lfloor \frac{d}2 \rfloor \le d_1 \le \dots \le d_r \le d-2$ and the fact that $\sigma_1, \dots, \sigma_r$ are pairwise disjoint faces it follows that the relatively open cones $K_{\ge \sigma_1}, \dots, K_{\ge \sigma_r}$ are disjoint. 
    Due to the above description of $f_{i-1}^{-1}(U(D)) = f_{i}^{-1}(U(D))$ in three bullet points, we have two possibilities for the $f_i$-preimage of a point in $U(D)$. 
    The first one is that it is a subset of $K_{\ge \sigma_1} \sqcup \dots \sqcup K_{\ge \sigma_i}$, but then it does not contain $r$ points from $r$ pairwise disjoint faces of $K$ since $i \le r-1$. 
    The second one is that it is a subset of the union of $K_{\ge \sigma_i}$ and a small open $d_r$-ball around a point $p_j$, hence contains at most $2<r$ points from pairwise disjoint faces since $2 \le i \le r-1$. 
    Therefore, it follows that no point in $U(D)$ is a $(d_1, \dots, d_r)$-intersection point of $f_i$, which finishes the inductive step and Step 1.

    \emph{Step 2.} Suppose that $f=f_1, \dots, f_{r-1}$ with properties (a)--(c) have been defined. 
    We now construct $f_r$ by modifying $f_{r-1}$ such that it satisfies (a) and (b').

    To do this, we proceed as in the induction step of Step 1, with the difference that $x' \coloneqq x$ and $y' \coloneqq y$. 
    The 2-dimensional disk $D$ and its small regular neighborhood $U(D)$ are defined analogously. 
    Moreover, there are the analogous three bullet points describing $f_{r-1}^{-1}(U(D))$. Since $x$ and $y$ have opposite $r$-intersection signs as points in $f_{r-1}(\sigma_1) \cap \dots \cap f_{r-1}(\sigma_r)$, it follows that they also have opposite 2-intersection signs as points in $B_{r-1} \cap f_{r-1}(\sigma_r)$ (see \cite[Lem.~27~(c)--(d)]{mabillard2014eliminating}).
    We may now apply Lemma \ref{lem:surgery-of-intersec}(ii) to the points $x$ and $y$, and the maps
    \begin{equation*}
        f_{r-1}|_{U_r} \colon U_r = \sigma_r \cap f_{r-1}^{-1}(U(D)) \longrightarrow U(D) \qquad \text{and} \qquad \iota \colon B_{r-1} \cap U(D) \longhookrightarrow U(D).
    \end{equation*}
    We note that the codimension 3 condition in that lemma, $\dim(B_{r-1}) + 3 = d-d_r +3 \le d$, indeed holds due to our assumption $d_r  \ge 3$. 
    Therefore, by Lemma \ref{lem:surgery-of-intersec}(ii), $f_{r-1}|_{U_r}$ can be redefined on $U_r \subseteq \relint(\sigma_r)$ into a general position PL-map $f_r \colon U_r \to U(D)$ which:
    \begin{compactenum}[\quad \rm (1)]
        \item agrees with $f_{r-1}$ on the boundary $\partial(U_r) \subseteq \relint(\sigma_r)$, and
        \item such that $f_r(U_r) \cap B_{r-1} \cap U(D) = \emptyset$.
       \end{compactenum}
    Finally, since $\sigma_r$ is a maximal face of $K$, $f_r$ may be extended by $f_{r-1}$ outside of $U_r$ to define a general position PL-map $f_r \colon K \to \R^d$. 
    By construction, $f_r$ satisfies property (a). 
    To see that it also satisfies property (b'), we first note that as in Step 1, all of the $(d_1, \dots, d_r)$-intersection points of $f_{r-1}$ that are outside of $U(D)$ are also those of $f_r$. 
    However, by construction, the only $(d_1, \dots, d_r)$-intersection points of $f_{r-1}$ in $U(D)$ are $x$ and $y$. 
    Therefore, it suffices to show that $f_r$ has no such points in $U(D)$. 
    Due to the description of $f_{r-1}^{-1}(U(D)) = f_r^{-1}(U(D))$ in three bullet points, we have two possibilities for the $f_r$-preimage of a point $z \in U(D)$. 
    If $z \in B_{r-1}$, then by construction it follows that $f_r^{-1}(z) \cap U_r = \emptyset$. 
    Therefore, such $z$ has $f_r^{-1} (z) \subseteq K_{\ge \sigma_1} \sqcup \dots \sqcup K_{\ge \sigma_{r-1}}$, so the preimage contains at most $r-1$ points from pairwise disjoint faces. 
    On the other hand, if $z \in U(D) \setminus B_{r-1}$, it follows that $f_r^{-1}(z)$ is a subset of the union of $U_r = f_r^{-1}(U(D)) \cap \sigma_r$, the sets $f_r^{-1}(U(D)) \cap K_{\ge \sigma_i}$ for $i=1, \dots, r-1$ where for at least one $i$ the set is missing or contributes a point of a proper superface of $\sigma_i$, and a single $d_r$-ball around some point $p_j$ in a maximal face of $K$. If a point of a proper superface of some $\sigma_i$ contributes, then the dimensions of the faces involved sum to more than $(r-1)d$, so $z$ is not a $(d_1, \dots, d_r)$-intersection point. Otherwise, if the ball around $p_j$ does not contribute to the preimage, then the size of the preimage is at most $r-1$, which is not possible. On the other hand, by the third bullet point, the image of the ball around $p_j$ is disjoint from $f_{r-1}(\sigma_i)$, for $i=1, \dots, r-1$, so it can contribute to the preimage of $z$ only when $r=2$. 
    We recall that the points $p_j$ could exist only in the case $d_r = d-2$, so if such $z$ is a $(d_1, \dots, d_r)$-intersection point of $f_r$, then $r=2$ and $d_1 = d_2 = d-2$. 
    However, this contradicts our assumptions $d \ge 5$ and $d = d_1 + d_2$. 
    In conclusion, $f_r$ has no $(d_1, \dots, d_r)$-intersection points in $U(D)$, which completes the induction, Step 2, and the proof of the theorem.
\end{proof}

\section{Improved counterexamples}
\label{sec:counterex}

In this section we obtain improved counterexamples to the topological AP-conjecture in the setting where $d_1+ \dots + d_r = (r-1)d$. 
We begin with the following sufficiency of the symmetrized deleted product criterion.

\begin{theorem} \label{thm:suff-of-scheme}
    Let $r, d \ge 2$ and $\lfloor \frac{d}2 \rfloor \le d_1 \le \dots \le d_r \le d-2$ be integers such that $d_r \ge 3$ and $\sum_i d_i = (r-1)d$. 
    Then, for a simplicial complex $K$ the following two statements are equivalent:
    \begin{compactenum}[\quad \rm (1)]
        \item There exists a map $f \colon K \to \R^d$ such that
            \(
                f(\sigma_1) \cap \dots \cap f(\sigma_r) = \emptyset
            \)
            for every $r$ pairwise disjoint faces $\sigma_1, \dots, \sigma_r$ of $K$ with $\dim(\sigma_1) = d_1, \dots, \dim(\sigma_r) = d_r$.
        \item There exists an $\Sym_r$-equivariant map $\Pi_{r}^{d_1,\dots, d_r}(K) \to S(W_r^{\oplus d})$.
    \end{compactenum}
\end{theorem}
\begin{proof}
    We may assume that $K$ is $d_r$-dimensional, since $\Pi_{r}^{d_1,\dots, d_r}(K) = \Pi_{r}^{d_1,\dots, d_r}(\sk_{d_r}(K))$, all faces in (1) lie in $\sk_{d_r}(K)$, and every map $\sk_{d_r}(K) \to \R^d$ extends to $K$.

    Let $f$ be a map as in (1).
    A small perturbation turns $f$ into a general position PL-map and keeps the open condition (1).
    Pairwise disjoint faces $\sigma_1, \dots, \sigma_r$ of $K$ with $\sigma_1 \times \dots \times \sigma_r \subseteq \Pi_{r}^{d_1,\dots, d_r}(K)$ either have dimensions $d_1, \dots, d_r$ up to a permutation, or their dimensions sum to less than $(r-1)d$, in which case $f(\sigma_1) \cap \dots \cap f(\sigma_r) = \emptyset$ by general position.
    Hence $f^{\times r}$ maps $\Pi_{r}^{d_1,\dots, d_r}(K)$ into $(\R^d)^r \setminus D_r(\R^d)$, and composing with the orthogonal projection to $W_r^{\oplus d}$ and the normalization yields (2).

    Conversely, assume that there is an $\Sym_r$-map $\Pi_{r}^{d_1,\dots, d_r}(K) \to S(W_r^{\oplus d})$ and let $f \colon K \to \R^d$ be a general position PL-map.
    By equivariant obstruction theory \cite[Thm.~II.3.10]{tom1987transgroups}, it follows that
    \[
        [\varphi_f] = 0 \in H^{(r-1)d}_{\Sym_r}(\Pi_{r}^{d_1,\dots, d_r}(K);\pm \Z).
    \]
    According to Corollary \ref{cor:class-to-cocycle} there exists a general position PL-map $g \colon K \to \R^d$ with
    \[
        \varphi_g = 0 \in C^{(r-1)d}_{\Sym_r}(\Pi_{r}^{d_1,\dots, d_r}(K);\pm \Z).
    \]
    As explained in \cite[Lem.~41~(b)]{mabillard2014eliminating}, this is equivalent to vanishing intersection numbers
    \begin{equation*}
        g(\sigma_1) \cdot {\dots} \cdot g(\sigma_r) = 0 \in \Z,
    \end{equation*}
    for any $r$ pairwise disjoint faces $\sigma_1, \dots, \sigma_r$ of $K$ with $\dim(\sigma_1) = d_1, \dots, \dim(\sigma_r) = d_r$. 
    Therefore, $r$-fold intersection points appear in pairs of opposite signs. Finally, the claim follows by applying Theorem \ref{thm:global-disj} successively to each such pair, thus changing the map $g$ until there are no more $r$-fold intersection points.
    The resulting map is a general position PL-map, so it satisfies $f(\sigma_1) \cap \dots \cap f(\sigma_r) = \emptyset$ also for pairwise disjoint faces with $\dim(\sigma_i) \le d_i$: if one of these inequalities is strict, the dimensions sum to less than $(r-1)d$.
\end{proof}

The assumption $\lfloor \frac{d}2 \rfloor \le d_1$ was used in Sections~\ref{sec:finger-move} and~\ref{sec:local-disjunction} only to ensure that two disjoint faces of dimensions $d_i$ and $d_j$ of a $d_r$-dimensional complex have no common superface.
This already follows from $d_r \le d-2$ and $\sum_i d_i = (r-1)d$, since
\begin{equation*}
    d_i + d_j = (r-1)d - \sum_{\ell \neq i,j} d_\ell \ge (r-1)d - (r-2)(d-2) = d+2r-4 \ge d > d_r - 1.
\end{equation*}
Moreover, these two conditions imply $d_1 \ge 2$ and $d_r \ge \lceil \frac{d}2 \rceil$, so that $d \ge 5$ is equivalent to $d_r \ge 3$.
Consequently, Theorem~\ref{thm:suff-of-scheme} holds without the assumption $\lfloor \frac{d}2 \rfloor \le d_1$, which is Theorem~\ref{thm:sufficiency}\,(b).

\begin{theorem}[Improved counterexamples]
    \label{thm:unbalanced-counterex}
    Let $r, d \ge 2$ and $\lfloor \frac{d}2 \rfloor \le d_1 \le \dots \le d_r \le d-2$ be integers such that $\sum_i d_i = (r-1)d$ and $d_r \ge 3$. 
    Assume that $(d_1,\dots,d_r)$ is not balanced, that is,  $d_1 +2 \le d_r$. 
    Then, for any simplicial complex $K$ there exists a map $f \colon K \to \R^d$ such that
    \[
        f(\sigma_1) \cap \dots \cap f(\sigma_r) = \emptyset
    \]
    for every $r$ pairwise disjoint faces $\sigma_1, \dots, \sigma_r \subseteq K$ with $\dim(\sigma_1) = d_1, \dots, \dim(\sigma_r) = d_r$.
\end{theorem}
\begin{proof}
    By Theorem \ref{thm:suff-of-scheme} it is enough to show the existence of an $\Sym_r$-map $\Pi_{r}^{d_1,\dots, d_r}(K) \to S(W_r^{\oplus d})$. From $\sum_i d_i = (r-1)d$ and the unbalanced condition $d_1 +2 \le d_r$ it follows that the balanced replacement of $(d_1,\dots,d_r)$ is not admissible, so the equivariant map exists by Theorem \ref{thm:equiv-map-exists}.
\end{proof}

If $r$ is not a prime power, then the conclusion of Theorem~\ref{thm:unbalanced-counterex} holds without the assumption that  $(d_1,\dots,d_r)$ is not balanced.
Indeed, in that case $\Pi_{r}^{d_1,\dots, d_r}(K)$ is a free $\Sym_r$-complex of dimension at most $(r-1)d$, so an $\Sym_r$-map $\Pi_{r}^{d_1,\dots, d_r}(K) \to S(W_r^{\oplus d})$ exists by the theorem of \"Ozaydin~\cite{ozaydin1987equivariant}, and Theorem~\ref{thm:suff-of-scheme} applies.
As noted at the end of the proof of Theorem~\ref{thm:suff-of-scheme}, the map $f$ obtained in either situation satisfies $f(\sigma_1) \cap \dots \cap f(\sigma_r) = \emptyset$ also for pairwise disjoint faces with $\dim(\sigma_i) \le d_i$.
For $K = \Delta_N$ this proves Theorem~\ref{thm:main-counterexample} in case (b).

\section{Balanced topological AP-conjecture}
\label{sec:balanced-ap}

In this section we treat the ``balanced'' case of the topological AP-conjecture, where, as before, the word ``balanced'' refers to the condition $\max_{i,j} |d_i - d_j| \le 1$ on the dimensions $d_1, \dots, d_r$. 
We give a simplified proof of the conjecture for $r$ a prime power (see Theorem \ref{thm:balanced}), which is a result originally due to Joji\'c, Vre\'cica, and \v Zivaljevi\'c~\cite{jojic2017symmetric}.

Joji\'c, Vre\'cica, and \v{Z}ivaljevi\'c~\cite{jojic2017symmetric} prove the balanced AP-conjecture when $r$ is a prime power using the classical approach by studying the symmetric multiple chessboard complexes $\Sigma_{N+1, r}^{d_1+1, \dots, d_r+1}$ (see Definition \ref{def:sym-join-of-sk}), which represent the ``join'' version of the appropriate configuration space. 
They exhibit shellability of the complexes $\Sigma_{N+1, r}^{d_1+1, \dots, d_r+1}$, under the balanced assumption on the $d_i$ and for a simplex $\Delta_N$ of dimension $N \ge 2r-1 + \sum_i d_i$~\cite[Thm.~4.2]{jojic2017symmetric}. 
In particular, from shellability it follows that these complexes are maximally connected, which the authors use to deduce the nonexistence of $\Sym_r$-equivariant maps
\begin{equation*}
    \Sigma_{N+1, r}^{d_1+1, \dots, d_r+1} \longrightarrow S(W_r^{\oplus d+1}),
\end{equation*}
for $r$ a prime power. 
Here $S(W_r^{\oplus d+1})$ is the unit sphere in $W_r^{\oplus d+1}$. 
As a consequence of the results in Section~\ref{sec:counterex} on counterexamples to the unbalanced topological AP-conjecture, we will show that the complexes $\Sigma_{N+1, r}^{d_1+1, \dots, d_r+1}$ are not shellable if the $d_i$ are unbalanced, that is, if $\max_{i,j} |d_i - d_j| \ge 2$. 
In particular, Tverberg-type intersection results and intersection patterns of convex hulls in Euclidean space may be used to find obstructions for shellability (and upper bounds for the connectivity) of certain symmetric simplicial complexes.

Our proof of the balanced AP-conjecture for $r$ a prime power has two ingredients. 
The first one is Lemma \ref{lem:constraint}, which can be seen as lifting the ``constraint method'' of Blagojevi\'c, Frick, and Ziegler~\cite{blagojevic2014tverberg} to the associated configuration space $\Sigma_{N+1, r}^{d_1+1, \dots, d_r+1}$. 
The second ingredient is a result of \"Ozaydin \cite{ozaydin1987equivariant} on the nonexistence of equivariant maps. 
Similar reasoning was employed by Sarkaria~\cite{sarkaria1990generalized, sarkaria1991generalized} in earlier papers.

In addition to providing a simplified approach to the balanced AP-conjecture, our proof shows that the ``indirect methods'' (cf. Joji\'c, Vre\'cica, and \v Zivaljevi\'c~\cite[Section 1.2]{jojic2017symmetric}) are sufficiently strong to prove the balanced case of the AP-conjecture, which settles a problem raised in~\cite{jojic2017symmetric}.
For many general Tverberg-type results that can be deduced from indirect methods see~\cite{frick2017intersection}.

\begin{theorem}[Balanced AP]
\label{thm:balanced}
	Let $r$ be a prime power and let $d_1, \dots, d_r$ be balanced integers, that is, $\max_{i,j} |d_i-d_j| \le 1$, with $\sum d_i = (r-1)d$. 
	Then $(d_1, \dots, d_r)$ is Tverberg prescribable, that is,
	every continuous map $\Delta_{(r-1)(d+2)} \longrightarrow \R^d$ identifies points from $r$ pairwise disjoint faces of respective dimensions at most
	$d_1, \dots, d_r$.
\end{theorem}

As explained above, the following lemma is the first ingredient towards the proof of the theorem. The proof of the following lemma fixes a gap in the proof of~\cite[Lem.~2.10]{frick2017affine}.

\begin{lemma}
\label{lem:constraint}
	Let $d_1, \dots, d_r$ be balanced with $\sum d_i = (r-1)d$ and $N = (r-1)(d+2)$. 
	Then there is an $\Sym_r$-equivariant map
    \begin{equation*}
        \Phi\colon(\Delta_N)^{*r}_\Delta \longrightarrow W_r
    \end{equation*}
	such that $\Phi^{-1}(0) = \Sigma_{N+1,r}^{d_1+1, \dots, d_r+1}$.
\end{lemma}
\begin{proof}
    Let $k = \lfloor \frac{r-1}{r}d \rfloor$ so that $d_1 = \dots = d_t = k$ and $d_{t+1} = \dots = d_r = k+1$, for $1 \le t \le r$. In particular, then $(r-1)d = \sum d_i =  r(k+1)-t$. Let $\Sigma \coloneqq \Sigma_{N+1,r}^{d_1+1, \dots, d_r+1}$.

	We define the map $\Phi$ as a composition
    \begin{equation*}
        \Phi \colon (\Delta_N)^{*r}_\Delta \overset{\Psi}{\longrightarrow} \R^r \longrightarrow W_r,
    \end{equation*}
    where the first map $\Psi$ is an affine map on the barycentric subdivision of~$(\Delta_N)^{*r}_\Delta$ and the second map is the orthogonal projection along the diagonal $D_r(\R) = \{(x_1, \dots, x_r) \in \R^r \colon x_1 = \dots = x_r\}$. We need to define $\Psi$ such that $\Psi^{-1}(D_r(\R)) = \Sigma$.

	Label the vertices of~$\Delta_N$ by $1, 2, \dots, N+1$ in some arbitrary fixed order and let $e_1, \dots, e_r \in \R^r$ denote the standard basis. For a face $\sigma = \sigma_1 * \dots * \sigma_r \subseteq (\Delta_N)^{*r}_\Delta$ we denote by $v_\sigma$ its barycenter considered as a vertex of the subdivision and define sets
    \begin{equation*}
        I(\sigma) \coloneqq \{i \in [r] \colon \dim(\sigma_i) \le k \} \qquad\text{and}\qquad J(\sigma) \coloneqq \{j \in [r] \colon \dim(\sigma_j) = k+1\},
    \end{equation*}
    where $\dim(\emptyset) = -1$, so that $I(\sigma)$ contains every index $i$ for which $\sigma_i$ is empty. We note that the disjoint union $I(\sigma) \sqcup J(\sigma) \subseteq [r]$ is never empty, for otherwise we would have $\dim(\sigma_1), \dots, \dim(\sigma_r) \ge k+2$, which would imply that $\Delta_N$ has at least $(k+3)r = (r-1)(d+2) + t +2$ vertices, which is impossible.
    We define $\Psi$ as
    \begin{equation*}
        \Psi(v_\sigma) \coloneqq \begin{cases}
            0, & \sigma \subseteq \Sigma \\
            \sum_{i \in I(\sigma)} e_i & \sigma \nsubseteq \Sigma ~\text{and}~I(\sigma) \neq \emptyset\\
            e_j & \sigma \nsubseteq \Sigma ~\text{and}~I(\sigma) = \emptyset,
        \end{cases}
    \end{equation*}
    where $j \in J(\sigma)$ is the unique index such that $\sigma_j$ has the vertex of smallest label among all faces $\sigma_{j'}$, where $j' \in J(\sigma)$. By definition $\Psi$ is $\Sym_r$-equivariant and is zero on $\Sigma$. It is left to check that for $x \in (\Delta_N)^{*r}_\Delta \setminus \Sigma$ we have that $\Psi(x) \notin D_r(\R)$.
	Let $x \in (\Delta_N)^{*r}_\Delta$ with $\Psi(x) \in D_r(\R)$. Then either $\Psi(x) = 0$ and $x \in \Sigma$ or otherwise $\Psi(x)$ has all strictly positive coordinates and $x$ is contained in a face of the barycentric subdivision of $(\Delta_N)^{*r}_\Delta$ that has vertices $v_{\sigma^{(1)}}, \dots, v_{\sigma^{(m)}}$. We seek a contradiction in the latter case, where $m \ge 1$ is an integer and $\sigma^{(1)} \subsetneq \dots \subsetneq \sigma^{(m)}$ is an ascending chain of faces of $(\Delta_N)^{*r}_\Delta$.
	Without loss of generality $\sigma^{(1)}, \dots, \sigma^{(m)} \nsubseteq \Sigma$. The idea of the proof is to track how the sets $I(\sigma^{(i)})$ and $J(\sigma^{(i)})$ progress as $i=1, \dots, m$ and to conclude that the simplex has to have too many vertices from the assumption that all coordinates of $\Psi(x)$ are positive.

    We first claim that $I(\sigma^{(1)}) \sqcup J(\sigma^{(1)}) = [r]$. Indeed, if $\ell \in [r] \setminus (I(\sigma^{(1)}) \sqcup J(\sigma^{(1)}))$ were to exist, then $\dim(\sigma^{(1)}_\ell) \ge k+2$, hence $\dim(\sigma^{(i)}_\ell) \ge k+2$ and so $\ell \notin I(\sigma^{(i)}) \sqcup J(\sigma^{(i)})$, for every $i=1,\dots, m$. Thus $\Psi(x)$, being a convex combination of $\Psi(v_{\sigma^{(1)}}), \dots, \Psi(v_{\sigma^{(m)}})$, would have the $e_\ell$-coordinate zero, which contradicts the fact that $\Psi(x)$ has strictly positive coordinates. Thus $I(\sigma^{(1)}) \sqcup J(\sigma^{(1)}) = [r]$.

    Our next claim is that $I(\sigma^{(m)}) = \emptyset$. Assuming otherwise $\emptyset \neq I(\sigma^{(m)}) \subseteq \dots \subseteq I(\sigma^{(1)})$, so by the definition of $\Psi$ we have that $\Psi(x) \in \linspan\{e_i \colon i \in I(\sigma^{(1)})\}$. Since $\Psi(x)$ is a diagonal vector with positive entries, this forces $I(\sigma^{(1)}) = [r]$, i.e., $\dim(\sigma^{(1)}_1), \dots, \dim(\sigma^{(1)}_r) \le k$. This contradicts $\sigma^{(1)} \nsubseteq \Sigma$. Therefore $I(\sigma^{(m)}) = \emptyset$.

    Let $p \in \{1, \dots, m\}$ be the smallest index such that $I(\sigma^{(p)}) = \emptyset$, so that
    \[
        I(\sigma^{(1)}) \supseteq \dots \supseteq I(\sigma^{(p-1)}) \neq \emptyset =  I(\sigma^{(p)}) = \dots = I(\sigma^{(m)}).
    \]
    Therefore $\Psi(v_{\sigma^{(1)}}), \dots, \Psi(v_{\sigma^{(p-1)}}) \in \linspan\{e_i \colon i \in I(\sigma^{(1)})\}$, while for $i=p, \dots, m$ we have $\Psi(v_{\sigma^{(i)}}) = e_{j(i)}$, where $j(i) \in J(\sigma^{(i)})$. Again, $\Psi(x)$ is a diagonal vector with positive coordinates that is a convex combination of $\Psi(v_{\sigma^{(1)}}), \dots, \Psi(v_{\sigma^{(m)}})$, so each basis vector of $\R^r$ needs to be present in the convex sum. Thus, $[r] \setminus I(\sigma^{(1)}) \subseteq \{j(p), \dots, j(m)\}$, so in particular
    \[
    m-p+1 \ge | \{j(p), \dots, j(m)\} | \ge r - |I(\sigma^{(1)})| \ge r-t+1,
    \]
    where the last inequality follows from $I(\sigma^{(1)}) \sqcup J(\sigma^{(1)}) = [r]$ and $\sigma^{(1)} \nsubseteq \Sigma$.

    Given that by the definition of $p$ we have $\dim(\sigma^{(p)}_1), \dots, \dim(\sigma^{(p)}_r) \ge k+1$, in particular we also have $\dim(\sigma^{(p)}) \ge r(k+2)-1$. Since the chain $\sigma^{(1)} \subsetneq \dots \subsetneq \sigma^{(m)}$ is strictly ascending in the deleted join $(\Delta_N)^{*r}_\Delta$, it follows that
    \[
        \dim(\sigma^{(m)}) \ge \dim(\sigma^{(p)}) + m-p \ge r(k+3)-t-1,
    \]
    so the simplex $\Delta_N$ has at least $r(k+3)-t$ vertices. This contradicts the assumption that $N+1 = (r-1)(d+2) + 1= r(k+3)-t-1$.
\end{proof}

As an example consider why $\Sigma_{15,3}^{4,4,5}$ is the zero set of an equivariant
map $(\Delta_{14})^{*3}_\Delta \to W_3$. 
A face $\sigma_1 * \sigma_2 * \sigma_3$ that is not contained in $\Sigma_{15,3}^{4,4,5}$ either contains $\sigma_i$ of dimension at least five or two $\sigma_i$ of dimension four. 
A point outside $\Sigma_{15,3}^{4,4,5}$ that is mapped to the diagonal lies in a face of the subdivision given by a chain of such faces.
If the smallest face of the chain has $\sigma_i$ of respective dimensions $(0,4,4)$, then it is mapped to $e_1$, and by the proof above the chain contains two further faces, mapped to $e_2$ and $e_3$, all of whose $\sigma_i$ have dimension at least four.
The larger of these two faces has at least dimensions $(4,4,5)$ up to a permutation.
Such a face involves $16$ vertices, but $\Delta_{14}$ has only $15$ vertices.

\begin{proof}[Proof of Theorem \ref{thm:balanced}]
	Let $N = (r-1)(d+2)$ and let $f\colon \Delta_N \to \R^d$ be continuous. 
	Suppose that for any $r$ pairwise disjoint faces $\sigma_1, \dots, \sigma_r$ of~$\Delta_N$ with dimensions $\dim (\sigma_1) \le d_1,\dots,\dim (\sigma_r) \le d_r$ we have that 
	$f(\sigma_1) \cap \dots \cap f(\sigma_r) = \emptyset$. Then the $\Sym_r$-equivariant map
    \begin{equation*}
        F\colon (\Delta_N)^{*r}_\Delta \longrightarrow (\R^{d+1})^r,\qquad \lambda_1x_1+ \dots + \lambda_rx_r \longmapsto (\lambda_1, \lambda_1f(x_1), \dots, \lambda_r, \lambda_rf(x_r))
    \end{equation*}
	avoids the diagonal $D_r(\R^{d+1}) = \{(y_1,\dots, y_r) \in (\R^{d+1})^r \: | \: y_1 = \dots = y_r\}$ on~$\Sigma_{N+1,r}^{d_1+1, \dots, d_r+1}$. 
	This is because a point $ \lambda_1x_1+ \dots + \lambda_rx_r \in \Sigma_{N+1,r}^{d_1+1, \dots, d_r+1}$ with $F(\lambda_1x_1+ \dots + \lambda_rx_r) \in D_r(\R^{d+1})$
	would imply $\lambda_1 = \dots = \lambda_r$ and thus $f(x_1) = \dots = f(x_r)$, where by definition of the complex $\Sigma_{N+1,r}^{d_1+1, \dots, d_r+1}$ the $x_i$ are contained in pairwise disjoint faces of dimensions at most $d_1, \dots, d_r$. 
	However, $f$ does not map $r$ points from pairwise disjoint faces of those dimensions to the same point. 
	Thus by orthogonal projection to $(D_r(\R^{d+1}))^\perp \subseteq (\R^{d+1})^r$ the map~$F$ induces an $\Sym_r$-map $\overline{F}\colon (\Delta_N)^{*r}_\Delta \to W_r^{\oplus (d+1)}$ avoiding the origin on~$\Sigma_{N+1,r}^{d_1+1, \dots, d_r+1}$. 
	Using the map $\Phi$ in Lemma~\ref{lem:constraint} we obtain an $\Sym_r$-map
    \begin{equation*}
        (\Delta_N)^{*r}_\Delta \longrightarrow W_r^{\oplus(d+2)},\qquad x \longmapsto (\overline{F}(x), \Phi(x))
    \end{equation*}
	that avoids the origin. 
	Radially projecting $W_r^{\oplus(d+2)} \setminus\{0\}$ to the unit sphere $S(W_r^{\oplus(d+2)})$ yields a contradiction with a result of \"Ozaydin \cite[Thm.~4.2]{ozaydin1987equivariant}, which claims that if $r$ is a prime power there is no $\Sym_r$-equivariant map $\deletedJoin{\Delta_N}{r} \to S(W_{r}^{\oplus d+2})$.
\end{proof}

For a balanced tuple with $\sum d_i > (r-1)d$ one first lowers entries, keeping the tuple balanced, until the sum equals $(r-1)d$.
Since $\widehat{d}_i \le d_i$, Theorem~\ref{thm:balanced} thus yields Theorem~\ref{thm:top-AP-known}(i).

The same argument proves the ``if'' part of Theorem~\ref{thm:hocolim-iff}.
Let $r$ be a prime power, let $N \ge r(d+2)$, and assume that $\dim(\hocolim(G)) = \widehat{d}_1+\dots+\widehat{d}_r \ge (r-1)d$.
Lowering entries of the balanced replacement we obtain a balanced tuple $(d_1',\dots,d_r')$ with $d_i' \le \widehat{d}_i$ and $\sum d_i' = (r-1)d$.
An $\Sym_r$-map $\hocolim(G) \to S(W_r^{\oplus d})$ would yield, by the proof of Theorem~\ref{thm:equiv-map-exists}, an $\Sym_r$-map $\Pi_{N,r}^{d_1, \dots, d_r} \to S(W_r^{\oplus d})$, and hence, by restriction and Lemma~\ref{lem:join}, an $\Sym_r$-map $\Sigma_{N'+1,r}^{d_1'+1, \dots, d_r'+1} \to S(W_r^{\oplus (d+1)})$ for $N' = (r-1)(d+2) \le N$.
Extending this map to an $\Sym_r$-map $(\Delta_{N'})^{*r}_\Delta \to W_r^{\oplus (d+1)}$, which is possible by extending it arbitrarily and averaging over $\Sym_r$, and using the extension in place of $\overline{F}$ in the proof of Theorem~\ref{thm:balanced}, we arrive at the same contradiction.

For every $r \ge 2$ there is at least one Tverberg admissible $r$-tuple that is Tverberg prescribable:

\begin{corollary}
	Let $r \ge d \ge 2$ be integers. 
	Then the $r$-tuple $(d-1, \dots, d-1, d, \dots, d)$ that contains $d$ times the entry $d-1$ is Tverberg prescribable.
\end{corollary}

\begin{proof}
	Let $q \ge r$ be a prime power. 
	According to Theorem~\ref{thm:balanced} the $q$-tuple $(d-1, \dots, d-1, d, \dots, d)$ that contains $d$  times the entry $d-1$ is Tverberg prescribable. 
	We can disregard the last $q-r$ faces.
\end{proof}

Finally, we use our results from previous sections on counterexamples to the topological AP-conjecture to show that in the unbalanced case the complexes $\Sigma_{N+1,r}^{d_1+1, \dots, d_r+1}$ are not shellable, which is in contrast to the balanced case \cite{jojic2017symmetric}.

\begin{theorem} \label{thm:non-shellability}
    Let $r \ge 2$ be a prime power, and let $d \ge 2$ and $\lfloor \frac{d}2 \rfloor \le d_1 \le \dots \le d_r \le d-2$ be integers such that $\sum_i d_i = (r-1)d$ and $d_r \ge 3$.
	Set $m=(r-1)(d+1)-1$ and suppose that $(d_1,\dots, d_r)$ is not balanced, i.e., $d_r \ge d_1 + 2$.
	Then for any $N \ge 1$ the complex $\Sigma_{N+1,r}^{d_1+1, \dots, d_r+1}$ is not $m$-connected.
    In particular, for $N \ge m+1$ the complex $\Sigma_{N+1,r}^{d_1+1, \dots, d_r+1}$ is pure $(m+1)$-dimensional and thus not shellable. 
\end{theorem}

\begin{proof}
    Given the unbalanced assumption, by Theorem \ref{thm:unbalanced-counterex} and the paragraph following it there exists a map $f \colon \Delta_N \to \R^d$ such that $f(\sigma_1) \cap \dots \cap f(\sigma_r) = \emptyset$ for any pairwise disjoint faces $\sigma_1, \dots, \sigma_r$ of $\Delta_N$ of dimensions $\dim(\sigma_1) \le d_1,\dots,\dim(\sigma_r) \le d_r$. 
    Therefore the $\Sym_r$-equivariant map
    \begin{equation*}
        \Sigma_{N+1,r}^{d_1+1, \dots, d_r+1} \longrightarrow (\R^{d+1})^r,\qquad t_1 x_1 + \dots + t_r x_r \longmapsto (t_1, t_1f(x_1), \dots, t_r, t_r f(x_r))
    \end{equation*}
    avoids the diagonal $D_r(\R^{d+1}) = \{(x_1, \dots, x_r) \in (\R^{d+1})^r \colon x_1= \dots = x_r\}$. 
    Thus by orthogonal projection to $D_r(\R^{d+1})^\perp$ and radial projection to the unit sphere this induces an $\Sym_r$-map
    \begin{equation} \label{eq:equiv-join-map}
        \Sigma_{N+1,r}^{d_1+1, \dots, d_r+1} \longrightarrow S(W_r^{\oplus (d+1)}).
    \end{equation}
	Let $p$ be a prime with $r =p^n$, then $(\Z/p)^n$ embeds into $\Sym_r$ via the regular embedding \cite[Ex.~III.2.7]{adem2013cohomology} such that the action of $(\Z/p)^n$ has no fixed points on~$S(W_r^{\oplus (d+1)})$. 
	Therefore, if $\Sigma_{N+1,r}^{d_1+1, \dots, d_r+1}$ were $m$-connected, by the result of Volovikov \cite{volovikov1996topological} there would not exist a $(\Z/p)^n$-map \eqref{eq:equiv-join-map}. 
	Hence, the symmetric multiple chessboard complex
	$\Sigma_{N+1,r}^{d_1+1, \dots, d_r+1}$ is not $m$-connected.

    If $N \ge m+1$, then $\Sigma_{N+1,r}^{d_1+1, \dots, d_r+1}$ is pure and $(m+1)$-dimensional. If it were shellable, it would necessarily be homotopy equivalent to a wedge of $(m+1)$-spheres or contractible~\cite[Thm.~12.3.(2)]{kozlov2008combinatorial}; in particular, it would be $m$-connected, which is not the case.
\end{proof}

\section{Affine AP-conjecture}
\label{sec:affine-AP}

The affine AP-conjecture (Conjecture \ref{conj:affine-AP}) was implicitly treated by Bukh, Loh, and Nivasch~\cite{bukh2017classifying} and P\'or \cite{por2018universality}. 
As a consequence of their work we will show that the affine AP-conjecture holds (see Theorem~\ref{thm:affine-ap}), in contrast to the topological generalization.

The conditions that make an $r$-tuple $(d_1, \dots, d_r)$ Tverberg admissible are found by placing points on the moment curve $\gamma(t) = (t, t^2, \dots, t^d) \in \R^d$.
In order to extend this argument we need a complete understanding of $r$-fold intersections of convex hulls of point sets on the moment curve. The intersection combinatorics of point sets on the stretched moment curve are completely understood; see Bukh, Loh, and Nivasch~\cite{bukh2017classifying} (according to the authors of~\cite{bukh2017classifying} this was independently observed by B\'ar\'any and P\'or as well as Mabillard and Wagner, see also \cite{perles2017tverberg}): the Tverberg partitions that occur on the stretched moment curve are precisely the colorful ones. Here a partition of $\{1,2, \dots, (r-1)(d+1)+1\}$ into $r$ parts $X_1, \dots, X_r$ is called
\emph{colorful} if for each $1 \le k \le d+1$ the set $Y_k = \{(r-1)(k-1)+1, \dots, (r-1)k+1\}$ satisfies $|Y_k \cap X_i| = 1$ for all~$i$.
We say that a partition $X_1 \sqcup \dots \sqcup X_r$ of $\{1,2, \dots, (r-1)(d+1)+1\}$ \emph{occurs} as a Tverberg partition in
a sequence $x_1, \dots, x_N$ of points in~$\R^d$ if there is a subsequence $x_{i_1}, \dots, x_{i_n}$ of length $n = (r-1)(d+1)+1$
such that the sets $\conv(\{x_{i_k} \: | \: k \in X_j\})$ all share a common point.
Bukh, Loh, and Nivasch~{\cite[Conj.~1.3]{bukh2017classifying}} conjectured that asymptotically only colorful Tverberg partitions must occur. 
They also proved the conjecture for $d \le 2$ and all~$r$ and some special cases for $d = 3$, while P\'or \cite[Thm.~1.6]{por2018universality} proved the whole conjecture:

\begin{theorem} 
\label{thm:por}
	Any colorful partition of the index set 
    $
        \{1,\dots, {(r-1)(d+1)+1}\}
    $
    into $r$ parts occurs as a Tverberg partition in any sufficiently long sequence of generic points in~$\R^d$. 
	For all other partitions there are arbitrarily large point sets where the partition does not occur as a Tverberg partition.
\end{theorem}

Our main result (Theorem \ref{thm:top-AP-known}) implies that the topological generalization of this result fails.
Here a point set is \emph{generic} if it is not in the zero set of a finite family of polynomials that express certain geometric predicates; see~\cite{bukh2017classifying} for details. 
It will only be important for us that these generic point sets are dense in the space of all point sets. 
Thus by a standard limiting argument it suffices to prove results for these generic point sets.

Next, we prove the affine AP-conjecture using Theorem \ref{thm:por}.

\begin{theorem}
\label{thm:affine-ap}
	Every Tverberg admissible $r$-tuple is affinely Tverberg prescribable, that is, if the $r$ integers $d_1,\dots,d_r$ with $\lfloor \frac{d}2 \rfloor \le d_i \le d$, $1\leq i\leq r$, satisfy $\sum_i d_i = (r-1)d$, then in any sufficiently large finite point set $X \subseteq \R^d$ there are pairwise disjoint subsets $X_1, \dots, X_r \subseteq X$ such that 
	\[ 
	\conv (X_1) \cap \dots \cap \conv (X_r) \ne \emptyset
	\qquad\text{and}\qquad |X_i| = d_i +1.
	\]
\end{theorem}
\begin{proof}
	For an admissible tuple with $\sum d_i > (r-1)d$ we first lower entries, keeping them at least $\lfloor \frac{d}2 \rfloor$, until the sum equals $(r-1)d$; this is possible since $r \lfloor \frac{d}2 \rfloor \le (r-1)d$.
	Given nonnegative integers $d_1, \dots, d_r$ with $\sum d_i = (r-1)d$ such that each $d_i$ is at least $\lfloor  \frac{d}2  \rfloor$ there is a colorful $r$-partition of $\{1,2, \dots, {(r-1)(d+1)+1}\}$ such that the $r$ parts have sizes~${d_i+1}$. 
	This implies the theorem given that this colorful partition must occur for sufficiently large point sets; this is guaranteed by Theorem~\ref{thm:por}.
	In order to show the existence of this colorful $r$-partition first note that $\{1, \dots, d\}$ can be split into $r$ (possibly empty) parts $A_1, \dots, A_r$ with $|A_i| = d-d_i$ and no $A_i$ contains two consecutive integers.
	Assume $d_1 \le \dots \le d_r$, so that $|A_1| \ge \dots \ge |A_r|$.
	Simply assign the odd integers in order to $A_1$ first, then $A_2$, and so on; continue with the even integers in the same fashion once all odd ones are assigned to some~$A_i$. 
	Only the set $A_1$ may have cardinality $\lceil \frac{d}2 \rceil$, while $A_i$ for $i \ge 2$ has cardinality at most $\lfloor \frac{d}2  \rfloor$. 
	This ensures that no $A_i$ will receive two consecutive integers by the procedure above: a set receiving $p \ge 1$ odd and $q \ge 1$ even integers has fewer than $\lceil \frac{d}2 \rceil$ elements, so its largest even integer $2q$ is smaller than its smallest odd integer minus one.
	
	The required colorful partition of $\{1,2, \dots, {(r-1)(d+1)+1}\}$ can now be constructed as follows: if $k \in A_i$ place $(r-1)k+1$ in~$X_i$. 
	Place one of the points $\{1, \dots, r-1\}$ in each $X_j$ with $r \notin X_j$.
	Place the $r-2$ points strictly between $(r-1)k+1$ and $(r-1)(k+1)+1$ each in one of the sets $X_j$ with $(r-1)k+1 \notin X_j$ and $(r-1)(k+1)+1 \notin X_j$. 
	The last $r-1$ points $\{(r-1)d+2, \dots, (r-1)(d+1)+1\}$ can be put one each into the sets $X_j$ with $(r-1)d+1 \notin X_j$. 
	By construction the resulting partition is colorful and $|X_j| = d_j+1$.
\end{proof}

We remark that while Theorem~\ref{thm:affine-ap} is asymptotic with bounds for the size of the required point set that are potentially far from optimal, Theorem~\ref{thm:balanced} gives that if $r$ is a prime power any balanced Tverberg admissible $r$-tuple is Tverberg prescribable already for point sets of size at least $(r-1)(d+2)+1$, and this number is known to be optimal.

\begin{problem} 
    \label{prob:aff-ap-optimal}
	Let $(d_1, \dots, d_r)$ be a Tverberg admissible $r$-tuple. 
	Is it true that for any point set of size ${(r-1)(d+2)+1}$ there are pairwise disjoint subsets $X_1, \dots, X_r$ with $|X_i| = d_i+1$ such that $\conv (X_1) \cap \dots \cap \conv (X_r) \ne \emptyset$?
	If not, what are good upper bounds for the required number of points?
\end{problem}

Note that the problem above is open even for $d_1 = \dots = d_r$ and $r$ with at least two distinct prime divisors, but our results from the previous sections yield a complete answer to the topological analogue of the problem up to codimension assumptions on the $d_i$. In the remainder of this section, we exhibit further affine--continuous divides on the problem of orbit collapsing.

\subsection{Bourgin--Yang orbit collapsing: affine vs. continuous}
\label{sec:bourgin-yang}

We present a simple construction that exhibits a Tverberg-type result that holds in the affine setting for any intersection multiplicity
and has a continuous relaxation if the intersection multiplicity is a prime, but in general not if it is composite. 
The affine version is an extension of a result
of Sober\'on~\cite{soberon2015}. To state Sober\'on's result we need the following definition: a point $x \in [r]^{*n}$ can be written as 
$x = \lambda_1x_1 + \dots + \lambda_nx_n$ with $x_i \in [r]$, $\lambda_i \ge 0$, and $\sum \lambda_i = 1$; given a second point
$y = \lambda_1y_1 + \dots + \lambda_ny_n$ with the same coefficients but perhaps different $y_i \in [r]$, we say that $x$ and $y$ have \emph{equal barycentric coordinates}.

\begin{theorem}[Sober\'on~\cite{soberon2015}]
\label{thm:barycentric}
	Let $r\geq 2$, $d\geq 1$ and $n \ge (r-1)d$ be integers, and let $f\colon [r]^{*(n+1)} \to \R^d$ be an affine map. 
	Then there are $x_1, \dots, x_r \in [r]^{*(n+1)}$ with equal barycentric coordinates in pairwise disjoint faces of $[r]^{*(n+1)}$ such that $f(x_1) = \dots = f(x_r)$.
\end{theorem}

We have the following isomorphisms of simplicial complexes
\begin{equation*}
    [r]^{*(n+1)} \cong (\pt^{*r}_\Delta)^{*(n+1)} \cong (\pt^{*(n+1)})^{*r}_\Delta
\cong (\Delta_n)^{*r}_\Delta
\end{equation*}
and thus $[r]^{*(n+1)}$ is the configuration space for Tverberg's theorem.
Sober\'on asked whether there is a topological relaxation of his result. 
Such a continuous generalization for $r$ a power of a prime was proven in~\cite{blagojevic2014tverberg}. 
Moreover the proof method in the same way yields a new proof of Theorem~\ref{thm:barycentric}
by reducing it to Tverberg's theorem. 
Here we first extend Theorem~\ref{thm:barycentric} and then show that this extension has a topological generalization if the intersection multiplicity $r$ is a prime, whereas it fails for composite $r$ when $d \ge 3$ and $n = (r-1)d$. 
We interpret Theorem~\ref{thm:barycentric} as an approximation of an affine version of Bourgin--Yang orbit collapsing results; for rather general such theorems see Fadell and
Husseini~\cite{fadell1988ideal}. 
In particular, our topological generalization, Theorem~\ref{thm:top-orbit}, also readily follows from the methods developed there.
Our affine version is an orbit collapsing result that can be deduced from Sarkaria's linear Borsuk--Ulam theorem~\cite{sarkaria2000}, which itself is a corollary of B\'ar\'any's
colorful Carath\'eodory theorem~\cite{barany1982}. 
Instead, for ease of exposition, we will directly deduce the affine version from the colorful
Carath\'eodory theorem, which states that if $X_0, \dots, X_d \subseteq \R^d$ satisfy $0 \in \bigcap_i \conv (X_i)$ then there are $x_0 \in X_0, \dots, x_d \in X_d$ such that $0 \in \conv (\{x_0, \dots, x_d\})$. 
The group~$\Z/r$ naturally acts on~$[r]$ by shifts,
that is, we can think of~$[r]$ as the group~$\Z/r$ which naturally acts on itself. 
So $\Z/r$ acts diagonally on the vertex set of $[r]^{*(n+1)}$ and thus on the complex $[r]^{*(n+1)}$ itself by extending affinely. 
If $x$ and $y$ are two points from the same $\Z/r$-orbit in~$[r]^{*(n+1)}$ then they have equal barycentric coordinates. 
Moreover, two distinct points from the same $\Z/r$-orbit are necessarily in disjoint faces. 
Our proof of the following theorem answers a question of Sober\'on~\cite[Section~4]{soberon2015}, whether there is an orbit-collapsing proof of his result.

\begin{theorem}
\label{thm:aff-orbit}
	Let $r \ge 2$ and $d \ge 1$ be integers. 
	For any integer $n \ge (r-1)d$ and any affine map $f\colon [r]^{*(n+1)} \longrightarrow \R^d$ there is a $\Z/r$-orbit in $[r]^{*(n+1)}$ that $f$ collapses to one point.
\end{theorem}
\begin{proof}
	Let $t \in \Z/r$ be a generator. 
	Define
    \begin{equation*}
        F\colon [r]^{*(n+1)} \longrightarrow (\R^d)^r,\qquad  F(x) = {(f(x), f(t\cdot x), \dots, f(t^{r-1}\cdot x)}).
    \end{equation*}
    We need to show that the image of~$F$ intersects the diagonal
    \[
        D_r(\R^d) = \{(y_1, \dots, y_r) \in (\R^d)^r \: | \: {y_1 = y_2 = \dots = y_r}\}.
    \]
	Let $\pi\colon (\R^d)^r \to D_r(\R^d)^\perp$ be the orthogonal projection. 
	For any vertex $v$ of $[r]^{*(n+1)}$ the barycenter of the set $\{F(v), F(t\cdot v), \dots, F(t^{r-1}\cdot v)\}$ is contained in the diagonal~$D_r(\R^d)$ and thus 
	\[
	0 \in {\conv\{\pi(F(v)), \pi(F(t\cdot v)), \dots, \pi(F(t^{r-1}\cdot v))\}}
	\]
	for each vertex~$v$. 
	There are $n+1 \ge (r-1)d+1$ of these vertex orbits and $D_r(\R^d)^\perp$ has 
	dimension~$(r-1)d$. 
	Thus by the colorful Carath\'eodory theorem there is a choice of one vertex per orbit such that the convex hull of these vertices captures the origin. 
	But a choice of one vertex per orbit determines a face of~$[r]^{*(n+1)}$, so this proves our claim.
\end{proof}

This extension of Theorem~\ref{thm:barycentric} has a topological generalization if $r$ is a prime (Theorem~\ref{thm:top-orbit}), and it fails for composite $r$ when $d \ge 3$ and $n = (r-1)d$ (Theorem~\ref{thm:top-orbit-fails}).
The proof that Theorem~\ref{thm:aff-orbit} holds if $f$ is merely continuous and $r$ is a prime is essentially the same, only now the following theorem of Dold~\cite{dold1983} is used in place  of the colorful Carath\'eodory theorem.

\begin{lemma}[Dold's theorem]
\label{lem:dold}
	Let a nontrivial finite group $G$ act on an $n$-connected CW-complex~$K$ and act linearly on an 
	$(n+1)$-dimensional real vector space~$V$. Suppose that the action of $G$ on $V \setminus \{0\}$ is free.
	Then any $G$-equivariant map $K \to V$ has a zero.
\end{lemma}

Indeed, we have the following claim.

\begin{theorem}
\label{thm:top-orbit}
	Let $r$ be a prime and $d \ge 1$ an integer. For any integer $n \ge (r-1)d$ and any continuous map $f\colon [r]^{*(n+1)} \to \R^d$ there is a $\Z/r$-orbit in $[r]^{*(n+1)}$ that $f$ collapses to one point.
\end{theorem}
\begin{proof}
	The complex $[r]^{*(n+1)}$ is $(n-1)$-connected. 
	We repeat the proof of Theorem~\ref{thm:aff-orbit}.
	The map $\pi\circ F$ is $\Z/r$-equivariant and for $r$ a prime the action on $D^\perp$ is free away from the origin. 
	Thus an application of Lemma~\ref{lem:dold} instead of the colorful Carath\'eodory theorem completes the proof.
\end{proof}

If $r$ is assumed to be a prime power $p^\alpha$ and the elementary abelian group $(\Z/p)^\alpha$ acts on $[r]^{*(n+1)}$ by permutation one can prove a similar result for $(\Z/p)^\alpha$-orbits. The same proof, where Dold's theorem is replaced with Volovikov's theorem~\cite{volovikov1996topological} for elementary abelian group actions with fixed-point-free codomains, shows that any continuous map $f\colon [r]^{*(n+1)} \to \R^d$ collapses a $(\Z/p)^\alpha$-orbit to one point for $n \ge (r-1)d$.

In fact, one can prove other strengthenings of Theorem~\ref{thm:top-orbit}. 
Let $C_{2r}$ be a circle on $2r$ vertices, and let $t$ be a generator of~$\Z/r$. 
Define a $\Z/r$-action on $C_{2r}$ by $t$ rotating the circle by two vertices, so that there are two disjoint orbits of vertices. 
Then $C_{2r}$ equivariantly embeds into~$[r]^{*2}$. 
Now suppose that $n \ge (r-1)d$ for some prime~$r$ and that $n+1$ is even, say ${n+1=2k}$.
Then $C_{2r}^{*k}$ is a subcomplex of $[r]^{*(n+1)}$, which is a proper subcomplex for $r\ge 3$. 
Now since $C_{2r}^{*k}$ is homeomorphic to $S^{2k-1}$ it is $(n-1)$-connected, and thus, as before, for any continuous map $f\colon C_{2r}^{*k} \to \R^d$ there is a $\Z/r$-orbit in $C_{2r}^{*k}$ that $f$ collapses to one point. 
The affine analog of this result for multiplicities $r$ with at least two distinct prime divisors is an open problem.

That Theorem~\ref{thm:top-orbit} does not hold for composite numbers~$r$ is a simple consequence of the existence of relevant equivariant maps --- first constructed by \"Ozaydin~\cite[Thm.~4.2]{ozaydin1987equivariant}. 
He showed that for composite~$r \ge 4$, $d \ge 3$, and $n \le (r-1)d$ there exists a $\Z/r$-equivariant map $(\Delta_n)^{*r}_\Delta \cong  [r]^{*(n+1)} \to S(W_r^{\oplus d})$.
This was extended to arbitrary $n$ by Basu and Ghosh~\cite{basu2017equivariant} provided that $r$ is not a power of a prime. Moreover, Avvakumov, Karasev, and Skopenkov \cite{avvakumov2023stronger} proved that for $r$ not a prime power and $X$ a free $\Sym_r$-simplicial complex there always exists an $\Sym_r$-equivariant map $X \to S(W_r^{\oplus 2})$.

\begin{theorem}
\label{thm:top-orbit-fails}
	Let $r \ge 4$ be a composite number and let $d \ge 3$ be an integer. 
	For $n = (r-1)d$ there exists a continuous map $f\colon [r]^{*(n+1)} \to \R^d$ that does not collapse any $\Z/r$-orbit in $[r]^{*(n+1)}$ to one point.
\end{theorem}
\begin{proof}
	The representation $W_r^{\oplus d}$ embeds into $(\R^d)^r$ as the orthogonal complement $D^\perp$
	of the diagonal~$D$. Thus \"Ozaydin's construction yields a $\Z/r$-equivariant map 
	$[r]^{*(n+1)} \to (\R^d)^r$ that avoids the diagonal. The projection of this map onto the 
	first $\R^d$-factor is the map~$f$.
\end{proof}

If we require $r$ to have at least two distinct prime divisors then the result of Basu and Ghosh~\cite{basu2017equivariant} shows the existence of an $f\colon [r]^{*(n+1)} \to \R^d$ as in the theorem above for any~$n$.
Thus the theorem above also holds in those situations.


%

%

%

%

%

\bibliographystyle{plain}
\bibliography{references.bib}

\end{document}